\documentclass[10pt,reqno]{amsart}
\usepackage[margin=1in]{geometry}

\usepackage{amsmath,amssymb,amsthm,bm,booktabs,caption,enumerate,graphicx,mathrsfs,mathtools,tabularx,tikz}
\usepackage[dvipsnames]{xcolor}
\usepackage{cite}
\usepackage[bookmarks=true,unicode,hidelinks]{hyperref}

\numberwithin{equation}{section}

\newtheorem{thm}{Theorem}[section]
\newtheorem{lm}[thm]{Lemma}
\newtheorem{defn}[thm]{Definition}
\newtheorem{prop}[thm]{Proposition}
\newtheorem{rmk}[thm]{Remark}
\newtheorem{cor}[thm]{Corollary}

\definecolor{ProvedBlue}{RGB}{28,99,138}
\definecolor{ProvedFill}{RGB}{222,239,246}
\definecolor{FermionOrange}{RGB}{185,91,30}
\definecolor{ProbeOrange}{RGB}{190,87,28}
\definecolor{PathGray}{RGB}{126,134,140}

\newcommand{\bbC}{\mathbb{C}}
\newcommand{\bbE}{\mathbb{E}}
\newcommand{\bbR}{\mathbb{R}}
\newcommand{\bbZ}{\mathbb{Z}}
\newcommand{\prob}{\mathbb{P}}
\newcommand{\bfone}{\mathbf{1}}
\newcommand{\rd}{\mathrm{d}}
\newcommand{\cA}{\mathcal{A}}
\newcommand{\cF}{\mathcal{F}}

\newcommand{\Cloc}{C_{\mathrm{loc}}(\bbR)}
\newcommand{\Rb}{\overline{R}_N}
\newcommand{\sM}{\mathsf{M}}
\newcommand{\sS}{\mathsf{S}}
\newcommand{\sE}{\mathsf{E}}
\newcommand{\sH}{\mathsf{H}}
\newcommand{\sK}{\mathsf{K}}
\newcommand{\gp}{\gamma_+}
\newcommand{\gm}{\gamma_-}
\newcommand{\Ee}{\mathcal{E}}
\newcommand{\Dd}{\mathcal{D}}
\newcommand{\Qq}{\mathbb{Q}}

\DeclareMathOperator{\ct}{ct}
\DeclareMathOperator{\Acc}{Acc}
\DeclareMathOperator{\Var}{Var}
\DeclareMathOperator{\Cov}{Cov}
\DeclareMathOperator{\supp}{supp}
\renewcommand{\Re}{\operatorname{Re}}

\title{Arctic edge fluctuations of the domain-wall six-vertex model}

\author{Yuchen Liao}
\address{School of Mathematical Sciences, University of Science and Technology of China, Hefei, Anhui 230026, P.R. China}
\email{ycliao@ustc.edu.cn}

\author{Jianan Zhang}
\address{School of the Gifted Young, University of Science and Technology of China, Hefei, Anhui 230026, P.R. China}
\email{jnzhang@mail.ustc.edu.cn}

\date{December 6, 2026}

\begin{document}

\begin{abstract}
We study the six-vertex model on the $N\times N$ square with domain-wall boundary conditions and weights $0<a,b\le c$. Combining a probabilistic version of the tangent method of Colomo--Sportiello, based on a new observable that we call the rejection threshold, with Gibbs resampling and the Aggarwal--Huang characterization of the Airy line ensemble, we rigorously identify the four outer arctic arcs, establish a one-point upper-tail large deviation principle for the outermost path, and prove that near any point of these arcs away from the tangency points, the outermost paths, rescaled by $N^{1/3}$ transversally and $N^{2/3}$ tangentially, converge to the parabolic Airy line ensemble. 
\end{abstract}

\maketitle

\tableofcontents

\section{Introduction and main results}
\label{sec:intro}

The six-vertex model is a classical exactly solvable model in two-dimensional statistical physics, originally proposed by Pauling~\cite{pauling1935} to study the residual entropy of ice. Under periodic boundary conditions, Lieb~\cite{lieb1967} solved the model at equal vertex weights using the Bethe ansatz. Sutherland~\cite{sutherland1967} extended the solution to more general six-vertex weights. Korepin~\cite{korepin1982} introduced domain-wall boundary conditions (DWBC), under which Izergin~\cite{izergin1987} expressed the inhomogeneous partition function as a determinant. The domain-wall six-vertex configurations are in bijection with alternating sign matrices (ASMs), and Kuperberg used the Izergin--Korepin determinant to give a second proof of the ASM enumeration conjecture shortly after Zeilberger's original proof~\cite{zeilberger1996asm,kuperberg1996}. In the homogeneous limit, the partition function reduces to a Hankel determinant, which gives access to the asymptotic free energy through orthogonal polynomials~\cite{korepinzinnjustin2000,zinnjustin2000,bleherfokin2006,bleherliechty2009ferro,bleherliechty2009,bleherliechty2010,bleherliechty2014}.

A key feature of the domain-wall boundary conditions is the phase separation
phenomenon. At the symmetric free-fermion point, the model is related to
uniformly random domino tilings of the Aztec diamond~\cite{elkies1992,ferrari2006},
where the arctic circle separates four frozen corners from a fluctuating
interior~\cite{jockusch1998,cohn1996}. Korepin and
Zinn-Justin~\cite{korepinzinnjustin2000} suggested that this separation
should persist beyond the free-fermion point, and Sylju{\aa}sen and
Zvonarev~\cite{syljuasenzvonarev2004} observed the frozen corners in
simulations. In the antiferroelectric regime, Sylju{\aa}sen and
Zvonarev~\cite{syljuasenzvonarev2004} observed stronger staggered
polarization near the center for odd $N$ than for even $N$.
Subsequent simulations by Allison and Reshetikhin~\cite{allison2005}
suggested a central antiferroelectric region bounded by a curve with
four cusps.

The interfaces between the frozen corners and the adjacent fluctuating
region form the four outer \emph{arctic arcs}. By analyzing the emptiness
formation probability under the assumption that almost all saddle-point
roots condense at a single point, Colomo and
Pronko~\cite{colomo2009,colomopronko2010siam} obtained explicit predictions
for these arcs in the disordered regime. 
The calculation and prediction were extended to the antiferroelectric regime in~\cite{colomo2010}.
Colomo and Sportiello~\cite{colomosportiello2016} later introduced the geometric \emph{tangent method}, which recovered the
predicted curves and extends to other models.
Aggarwal~\cite{aggarwal2022} gave a rigorous justification of this method
at the ice point on the more general three-bundle domains; for the square, this corresponds to uniform ASMs. For
doubly refined versions of the tangent method,
see~\cite{sportiello2019,debinruelle2021,ruelle2022}. Related work on free
energies, limit shapes, and height functions
can be found in~\cite{palamarchuk2010,kenyonprause2022,duminilcopin2022,delocalization,bufetov2026,bufetovobukhov2026}.

Near a non-tangential point with nonzero curvature on an outer arctic arc, Kardar--Parisi--Zhang universality predicts that
the outermost paths fluctuate on the scale $N^{1/3}$ in the transverse
direction and have correlation length of order $N^{2/3}$ in the
tangential direction. After centering and rescaling, the paths are
expected to converge jointly to the Airy line
ensemble~\cite{prahofer2002,corwin2013}. At free-fermion weights, the
correspondence with domino tilings gives a determinantal point process structure~\cite{ferrari2006}. Using these tools, Johansson~\cite{johansson2005} proved
the Airy process limit at the arctic circle, and Dauvergne, Nica, and
Vir\'ag~\cite{dauvergne2023} established Airy line ensemble convergence
for related ensembles of non-intersecting paths.

At the points where the arctic curve meets the sides of the square,
boundary fluctuations occur on the $N^{1/2}$ scale and are governed
by the GUE corners process. Gorin~\cite{gorin2014} proved this for
uniform ASMs, and Gorin and Liechty~\cite{gorin2023} extended it to
the regime $\Delta<1$. For uniform ASMs, Ayyer, Chhita, and
Johansson~\cite{ayyer2023} proved that the rescaled maximum of the top
path has the GOE Tracy--Widom limit. At the intersection of the frozen
boundary with the main diagonal, Li~\cite{Li2026} proved the determinant
identity conjectured by Colomo and Pronko~\cite{colomopronko2024,colomopronko2026}. Together with the asymptotics in~\cite{colomopronko2024}, it gives the
GUE Tracy--Widom limit. The first author~\cite{liao2026} proved
convergence to the Airy line ensemble near every interior point of the
north-west arctic arc by combining a Pfaffian formula for rectangular
frozen-corner probabilities with Gibbs resampling.

For $0<a,b\le c$, we prove that near every interior point of the
four outer arctic arcs, the rescaled paths converge to the parabolic Airy
line ensemble. This weight range includes the entire antiferroelectric
phase, the transition line $\Delta=-1$, and part of the disordered phase,
including the free-fermion line and the ice point. The same edge limit
thus persists even when a macroscopically ordered region forms at the
center of the square. We also prove the arctic curve theorem, establish
two-sided tail bounds on the $N^{1/3}$ fluctuation scale, and obtain a
speed-$N$ upper-tail large-deviation principle for the outermost path.
Its rate function has an explicit expression in terms of the two tangents
to the arctic curve through the observation point.

Our approach probes the six-vertex configuration from the south-east frozen
corner with an independent random walk, and records the first starting
offset at which the walk collides with the outermost path. The Laplace
transform of this threshold is an explicit ratio of partition functions,
whose asymptotics (obtained through orthogonal polynomial methods) control both positive and negative exponential moments
of the outermost path. These moment bounds yield upper- and (combined with Gibbs resampling) lower-tail
estimates for the outermost path on the $N^{1/3}$ scale, which propagate
through stochastic monotonicity to tightness of the rescaled path
ensemble. Gibbs resampling and the characterization of
Aggarwal and Huang~\cite{aggarwal2025} then identify the limit up to a
vertical shift, which Rains's identity~\cite{rains2000} removes. See
Section~\ref{sec:strategy} for details and Section~\ref{sec:future} for  
possible extensions to other integrable models in the KPZ universality class.

\subsection{The domain-wall six-vertex model}\label{sec:model}

Consider the $N\times N$ square grid $\{1,\dots,N\}^2$, with columns indexed from left to right and rows from bottom to top. A \emph{configuration} assigns an occupation number in $\{0,1\}$ to every edge incident to the grid so that at each vertex the occupation numbers $(w,s,e,n)$ of its west, south, east, and north edges obey the \emph{ice rule} $w+s=e+n$. The six allowed local vertex states carry weights $a,b,c>0$ as summarized below:
\begin{center}
\small
\begin{tabular}{@{}lccc@{}}
\toprule
state $(w,s,e,n)$ & $0000,\ 1111$ & $1010,\ 0101$ & $1001,\ 0110$\\
\midrule
weight & $a$ & $b$ & $c$\\
path picture & empty, or two paths touching & straight & turn\\
\bottomrule
\end{tabular}
\end{center}

\begin{defn}
Under \emph{domain-wall boundary conditions} (DWBC), all $N$ west and all $N$ north boundary edges are occupied, whereas all $N$ south and all $N$ east boundary edges are empty. The domain-wall probability measure $\prob_N=\prob_N^{a,b,c}$ assigns to each admissible configuration $\sigma$ a probability proportional to the product of its $N^2$ vertex weights.
\end{defn}

\begin{figure}[tbp]
 \centering
 {\setlength{\unitlength}{2.8cm}%
 \begin{picture}(2.35,2.5)(-0.15,-0.25)
  \put(0,0){\textcolor{ProvedFill}{\rule{2.8cm}{2.8cm}}}
  \put(0,1){\textcolor{gray!60}{\line(1,1){1.08}}}
  \put(1,0){\textcolor{gray!60}{\line(1,1){1.08}}}
  \put(0,1){\line(1,-1){1}}
  \put(0.33,0.40){\rotatebox{-45}{\small $\Delta=-1$}}
  \put(0,0){\textcolor{FermionOrange}{\qbezier[45](1,0)(1,0.414)(0.707,0.707)\qbezier[45](0.707,0.707)(0.414,1)(0,1)}}
  \linethickness{1.25pt}
  \put(0,1){\textcolor{ProvedBlue}{\line(1,0){1}}}
  \put(1,0){\textcolor{ProvedBlue}{\line(0,1){1}}}
  \linethickness{0.5pt}
  \put(-0.025,0){\vector(1,0){2.225}}\put(2.23,-0.03){\small $a/c$}
  \put(0,-0.025){\vector(0,1){2.225}}\put(-0.08,2.24){\small $b/c$}
  \put(1,-0.02){\line(0,1){0.04}}\put(0.97,-0.13){\small $1$}
  \put(-0.02,1){\line(1,0){0.04}}\put(-0.11,0.97){\small $1$}
  \put(-0.11,-0.13){\small $0$}
  \put(0.16,0.22){\small\textbf{AF}}
  \put(1.38,1.44){\small\textbf{D}}
  \put(0.18,1.62){\small\textbf{F}}\put(1.62,0.18){\small\textbf{F}}
  \put(1,1){\textcolor{ProvedBlue}{\circle*{0.04}}}
  \put(1.04,1.03){\small\textcolor{ProvedBlue}{$a=b=c$}}
  \put(1.21,0.64){\textcolor{FermionOrange}{\vector(-3,-1){0.32}}}
  \put(1.23,0.62){\small\textcolor{FermionOrange}{$\Delta=0$}}
 \end{picture}}
 \caption{The phase diagram in the coordinates $(a/c,b/c)$.  There are three phases: the antiferroelectric (AF), disordered (D), and ferroelectric (F) phases. The shaded square $(0,1]^2$ corresponds to the region~\eqref{eq:weights} in our main theorem. The solid diagonal is the critical line $\Delta=-1$, and the dashed arc is the free-fermion line $\Delta=0$.}
 \label{fig:phase}
\end{figure}
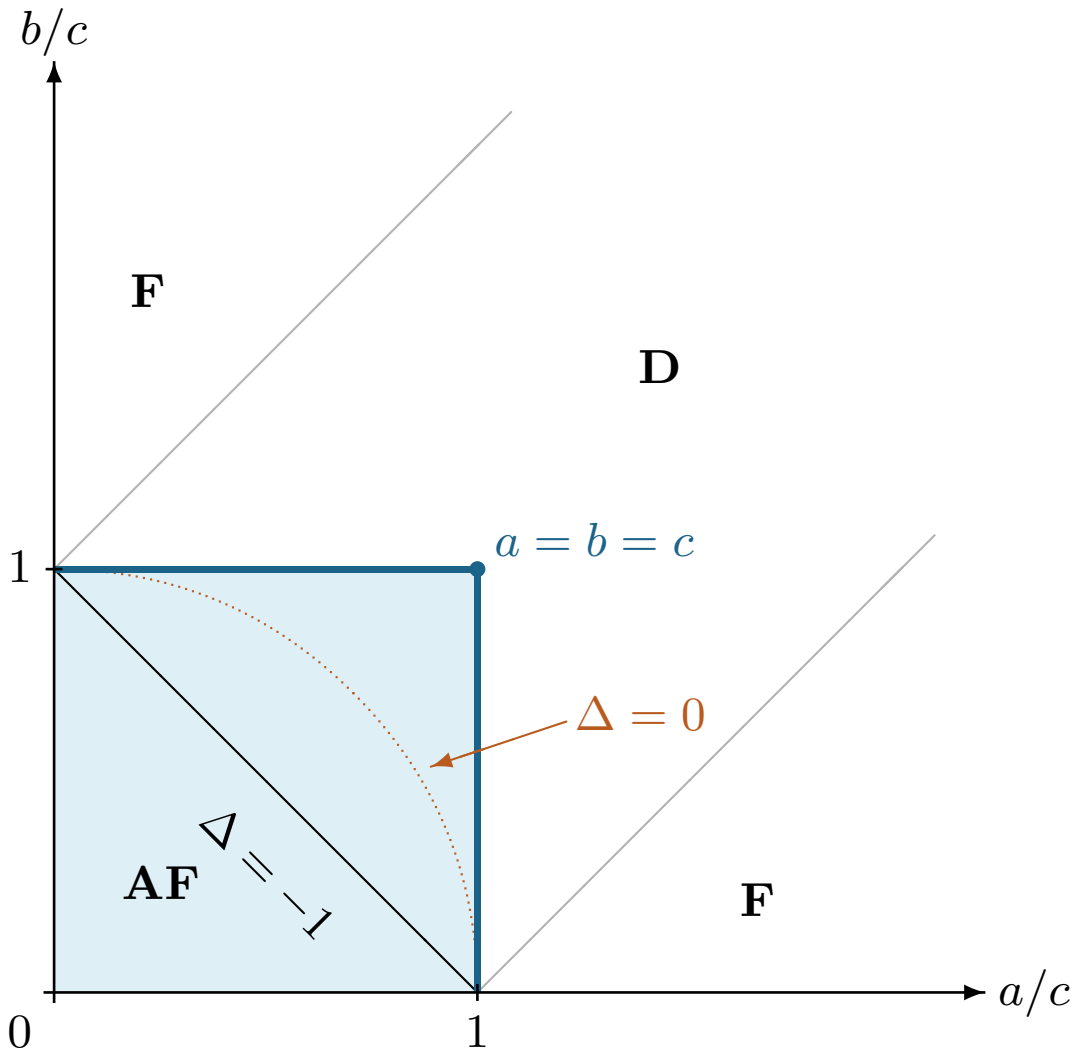

Since rescaling $(a,b,c)\mapsto(ta,tb,tc)$ leaves $\prob_N^{a,b,c}$ unchanged, the measure depends only on the ratios $(a/c,b/c)$. The phase diagram of the model is governed by the anisotropy parameter
\begin{equation*}
	\Delta=\frac{a^2+b^2-c^2}{2ab},
\end{equation*}
which separates the ferroelectric phase ($\Delta>1$), the disordered phase ($-1<\Delta<1$), and the antiferroelectric phase ($\Delta<-1$). Throughout the paper, we work under the standing assumption
\begin{equation}\label{eq:weights}
	a,b,c>0,\qquad c\ge\max\{a,b\}.
\end{equation}
As shown in Figure~\ref{fig:phase}, the square~\eqref{eq:weights} contains the entire antiferroelectric phase $a+b<c$, the critical line $a+b=c$ ($\Delta=-1$), and part of the disordered phase, including both the free-fermion line $a^2+b^2=c^2$ ($\Delta=0$) and the uniform ASM point $a=b=c$ ($\Delta=\frac12$). In particular, $\Delta\le\frac12$ throughout~\eqref{eq:weights}, with equality only at the uniform point.

We represent each six-vertex configuration by a family of paths tracing its occupied edges
north and east. At each full vertex (type $1111$), a path entering from
the west turns north, and a path entering from the south turns east.
The ice rule and DWBC then give $N$ noncrossing, edge-disjoint paths.
Adjacent paths may touch at full vertices. We number the paths from
south-east to north-west, so that path $j$ enters the west boundary in
row $j$ and exits the north boundary in column $N+1-j$.

\begin{figure}[tbp]
\centering
{\setlength{\unitlength}{0.85cm}%
\begin{picture}(6.0,6.0)(-0.5,-0.9)
  \put(0.29,0.29){\textcolor{ProvedFill!75}{\rule{3.5615cm}{0.204cm}}}
  \put(2.12,0.53){\textcolor{ProvedFill!75}{\rule{2.006cm}{0.4505cm}}}
  \put(2.65,1.06){\textcolor{ProvedFill!75}{\rule{1.5555cm}{0.4505cm}}}
  \put(3.18,1.59){\textcolor{ProvedFill!75}{\rule{1.105cm}{0.901cm}}}
  \put(3.71,2.65){\textcolor{ProvedFill!75}{\rule{0.6545cm}{0.4505cm}}}
  \put(4.24,3.18){\textcolor{ProvedFill!75}{\rule{0.204cm}{1.105cm}}}
  \linethickness{0.45pt}
  \put(0.29,0.29){\textcolor{black!35}{\framebox(4.19,4.19){}}}
  \put(0,0){\textcolor{black!55}{\vector(1,0){4.82}}}\put(4.90,-0.05){\scriptsize column}
  \put(0,0){\textcolor{black!55}{\vector(0,1){4.88}}}\put(-0.35,4.98){\scriptsize row}
  \multiput(-0.08,1.855)(0.22,0){22}{\textcolor{black!55}{\line(1,0){0.12}}}
  \put(-0.32,1.78){\small $s$}
  \put(3.32,0.85){\scriptsize\textcolor{ProvedBlue!85!black}{empty}}
  \linethickness{0.75pt}
  \put(0,0){\textcolor{PathGray!80}{%
    \put(0,4.24){\line(1,0){0.53}}\put(0.53,4.24){\vector(0,1){0.53}}
    \put(0,3.71){\line(1,0){0.53}}\put(0.53,3.71){\line(0,1){0.53}}\put(0.53,4.24){\line(1,0){0.53}}\put(1.06,4.24){\vector(0,1){0.53}}
    \put(0,3.18){\line(1,0){0.53}}\put(0.53,3.18){\line(0,1){0.53}}\put(0.53,3.71){\line(1,0){1.06}}\put(1.59,3.71){\vector(0,1){1.06}}
    \put(0,2.65){\line(1,0){1.06}}\put(1.06,2.65){\line(0,1){0.53}}\put(1.06,3.18){\line(1,0){0.53}}\put(1.59,3.18){\line(0,1){0.53}}\put(1.59,3.71){\line(1,0){0.53}}\put(2.12,3.71){\vector(0,1){1.06}}
    \put(0,2.12){\line(1,0){1.06}}\put(1.06,2.12){\line(0,1){0.53}}\put(1.06,2.65){\line(1,0){1.06}}\put(2.12,2.65){\line(0,1){1.06}}\put(2.12,3.71){\line(1,0){0.53}}\put(2.65,3.71){\vector(0,1){1.06}}
  }}
  \linethickness{1.15pt}
  \put(0,0){\textcolor{Plum}{%
    \put(0,1.59){\line(1,0){1.06}}\put(1.06,1.59){\line(0,1){0.53}}
    \put(1.06,2.12){\line(1,0){1.06}}\put(2.12,2.12){\line(0,1){0.53}}
    \put(2.12,2.65){\line(1,0){0.53}}\put(2.65,2.65){\line(0,1){0.53}}
    \put(2.65,3.18){\line(1,0){0.53}}\put(3.18,3.18){\vector(0,1){1.59}}}}
  \put(0,0){\textcolor{TealBlue}{%
    \put(0,1.06){\line(1,0){1.59}}\put(1.59,1.06){\line(0,1){0.53}}
    \put(1.59,1.59){\line(1,0){0.53}}\put(2.12,1.59){\line(0,1){0.53}}
    \put(2.12,2.12){\line(1,0){0.53}}\put(2.65,2.12){\line(0,1){0.53}}
    \put(2.65,2.65){\line(1,0){0.53}}\put(3.18,2.65){\line(0,1){0.53}}
    \put(3.18,3.18){\line(1,0){0.53}}\put(3.71,3.18){\vector(0,1){1.59}}}}
  \put(0,0){\textcolor{ProvedBlue}{%
    \put(0,0.53){\line(1,0){2.12}}\put(2.12,0.53){\line(0,1){0.53}}
    \put(2.12,1.06){\line(1,0){0.53}}\put(2.65,1.06){\line(0,1){0.53}}
    \put(2.65,1.59){\line(1,0){0.53}}\put(3.18,1.59){\line(0,1){1.06}}
    \put(3.18,2.65){\line(1,0){0.53}}\put(3.71,2.65){\line(0,1){0.53}}
    \put(3.71,3.18){\line(1,0){0.53}}\put(4.24,3.18){\vector(0,1){1.59}}}}
  \put(3.18,1.855){\textcolor{ProvedBlue}{\circle*{0.13}}}
  \put(2.12,1.855){\textcolor{TealBlue}{\circle*{0.13}}}
  \put(1.06,1.855){\textcolor{Plum}{\circle*{0.13}}}
  \put(0.05,-0.62){\textcolor{ProvedBlue}{\line(1,0){0.37}}}\put(0.49,-0.70){\small $R_{N,1}$}
  \put(1.72,-0.62){\textcolor{TealBlue}{\line(1,0){0.37}}}\put(2.16,-0.70){\small $R_{N,2}$}
  \put(3.39,-0.62){\textcolor{Plum}{\line(1,0){0.37}}}\put(3.83,-0.70){\small $R_{N,3}$}
\end{picture}}
\caption{A domain-wall configuration with $N=8$ in the path representation. The three outermost paths are colored, and the dots mark $R_{N,1}(s)>R_{N,2}(s)>R_{N,3}(s)$. The shaded region south-east of $R_{N,1}$ consists entirely of empty vertices.}
\label{fig:paths}
\end{figure}
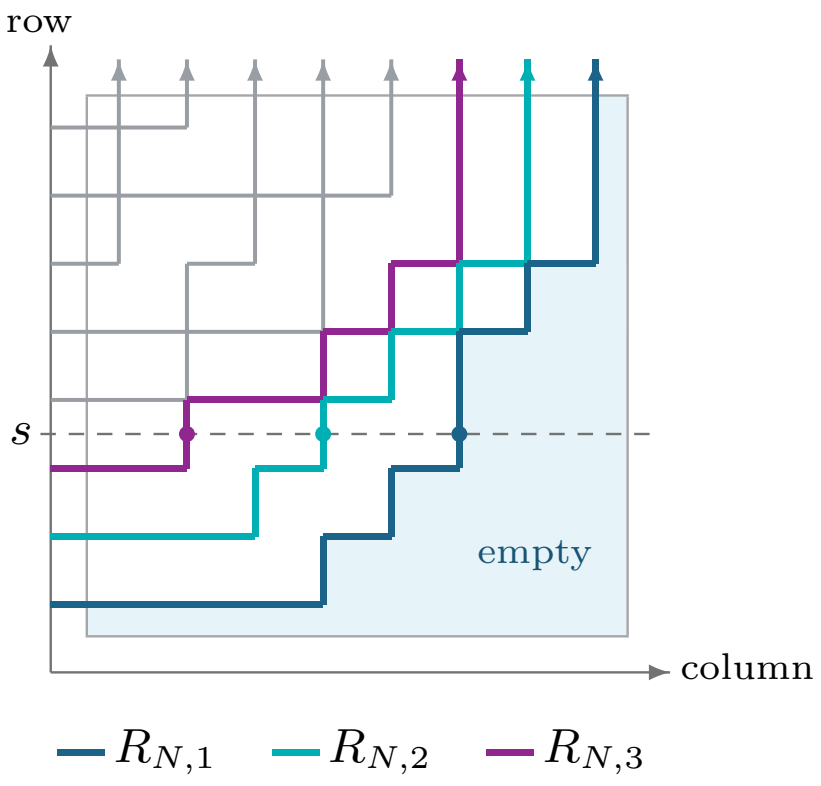

For $j\le s\le N$, let $R_{N,j}(s)$ denote the column of the north edge traversed by path $j$ in row $s$ (see Figure~\ref{fig:paths}). In row $s+1$, path $j$ then travels horizontally from column $R_{N,j}(s)$ to column $R_{N,j}(s+1)$, ending at $R_{N,j}(N)=N+1-j$. We extend each function $R_{N,j}$ to $\bbR$ by linear interpolation between consecutive integer rows and by constants outside $[j,N]$. Since paths cannot share vertical edges or cross, their north edges at each row $s$ are strictly ordered:
\[
 R_{N,1}(s)>R_{N,2}(s)>\cdots>R_{N,s}(s).
\]
We abbreviate the outermost path by $R_N:=R_{N,1}$. In the bottom row, $R_N$ turns north at column $R_N(1)$, leaving all vertices strictly to its south-east empty. Geometrically, $R_N$ traces the boundary of the south-east frozen corner, and the successive paths $R_{N,2},R_{N,3},\dots$ are the adjacent level lines of the height function.

The weight condition~\eqref{eq:weights} is used in both the probabilistic and
analytic arguments. In the path representation, $c\ge b$ gives
log-concavity of the single-path row weights, and $c\ge a$ guarantees that the contact factor
$\eta=(a/c)^2\le 1$. Together, these inequalities imply that
the bridge laws are stochastically monotone in their boundary data
(Lemma~\ref{lm:monotone}). On the other hand, the same condition implies the quadratic
density comparison in Lemma~\ref{lm:quadratic}, which we use to derive
the orthogonal polynomial asymptotics.

Because reflecting the grid across a vertical or horizontal axis while complementing the occupation numbers of all edges perpendicular to that axis preserves DWBC and possibly interchanges $a$ and $b$ (see Section~\ref{sec:symmetries}), the weight region~\eqref{eq:weights} is invariant under these reflections. Throughout the paper we therefore focus on the south-east corner; the corresponding statements at the other three corners follow immediately in reflected coordinates, with $a$ and $b$ swapped at the south-west and north-east corners.

\subsection{The arctic curve and the phase function}\label{sec:arctic}

The geometry of the south-east arctic arc is governed by two functions on $J:=(0,\infty)$, one associated with the free-path step distribution and the other associated with the bottom boundary. First, we define the \emph{row free energy} $\Lambda$, along with the drift $v$ and variance $\nu$, by
\begin{equation}\label{eq:Lambda}
	\Lambda(\lambda)=\log\Bigl(1+\frac{c^2}{b^2(e^\lambda-1)}\Bigr),
	\qquad
	v(\lambda)=-\Lambda'(\lambda),
	\qquad
	\nu(\lambda)=\Lambda''(\lambda).
\end{equation}
As we will see in Section~\ref{sec:probe}, for the free-path increment law $\pi_\lambda$ in~\eqref{eq:pi}, $e^{\Lambda(\lambda)}$ is the normalizing constant, $v(\lambda)$ is the mean, and $\nu(\lambda)>0$ is the variance. Explicitly,
\[
 v(\lambda)=\frac{c^2}{(1-e^{-\lambda})\bigl(b^2(e^\lambda-1)+c^2\bigr)}.
\]
Rewriting~\eqref{eq:Lambda} in the symmetric form
\begin{equation}\label{eq:Lambda-involution}
	(e^{\lambda}-1)(e^{\Lambda(\lambda)}-1)=c^2/b^2
\end{equation}
shows immediately that $\Lambda\colon J\to J$ is a strictly decreasing involution satisfying $\Lambda(\Lambda(\lambda))=\lambda$.

Second, we define the \emph{boundary free energy} as the limiting scaled cumulant generating function of the bottom-row turn column $R_N(1)$,
\begin{equation}\label{eq:F-def}
	F(\lambda)=\lim_{N\to\infty}\frac1N\log\bbE_N\bigl[e^{\lambda R_N(1)}\bigr],\qquad\lambda\in J.
\end{equation}
Theorem~\ref{thm:free-energy} evaluates $F$ explicitly and shows that it extends real-analytically across $\lambda=0$, where $F(0)=0$. We set $y_*:=1-F'(0)\in(0,1)$.

For a macroscopic point $(x,y)$, where $x$ is the column and $y$ is the row, we introduce the \emph{phase function}
\begin{equation}\label{eq:envelope}
	\Phi_{x,y}(u)=F(u)-xu-y\Lambda(u).
\end{equation}
Under an exponential boundary tilt proportional to $e^{uR_N(1)}$, the rescaled turn column $R_N(1)/N$ concentrates at $F'(u)$, while a free path leaving that point moves east by $v(u)$ columns per row on average. This yields the family of lines $x=\ell_u(y)$, where
\begin{equation}\label{eq:tangent-height}
	\ell_u(y):=F'(u)+v(u)\,y .
\end{equation}
Differentiating~\eqref{eq:envelope}, we see that
\begin{equation}\label{eq:Phi-prime}
	\Phi'_{x,y}(u)=\ell_u(y)-x.
\end{equation}
Thus critical points of $\Phi_{x,y}$ correspond precisely to lines of this family passing through $(x,y)$. Along the envelope of the family, both $\ell_\lambda(y)=x$ and $\partial_\lambda\ell_\lambda(y)=0$ hold, which takes the double-root form
\begin{equation}\label{eq:double-root}
	\Phi'_{x,y}(\lambda)=\Phi''_{x,y}(\lambda)=0 ,
\end{equation}
matching the condition used by Colomo and Pronko~\cite[\S\S6.2--6.3]{colomo2009}. Solving these two linear equations for $x$ and $y$ gives the parametric form of the south-east arctic arc:
\begin{equation}\label{eq:arc}
	y(\lambda)=\frac{F''(\lambda)}{\nu(\lambda)},\qquad x(\lambda)=F'(\lambda)+v(\lambda)\,y(\lambda),\qquad \lambda\in (0,\infty).
\end{equation}

\begin{figure}[tbp]
\centering
\begin{tikzpicture}[x=1.38cm,y=1.38cm]
  \def\icearc{plot[domain=0:60,samples=90,variable=\t]
    ({10*(cos(60-\t)-0.5)},{6*(1-cos(\t))})}
  \fill[ProvedFill] \icearc -- (5,0) -- cycle;
  \draw[->, black!50] (-0.35,0) -- (5.85,0) node[right,font=\scriptsize] {column};
  \draw[->, black!50] (-0.35,0) -- (-0.35,3.35) node[above,font=\scriptsize] {row};
  \draw[ProvedBlue,line width=1.15pt] \icearc;
  \draw[ProbeOrange,line width=0.85pt] (0.068355,-0.15) -- (5.612861,0.81)
    node[right,font=\small] {$u_-$};
  \draw[ProbeOrange,line width=0.85pt] (4.179013,-0.15) -- (5.195553,3.30)
    node[above,font=\small] {$u_+$};
  \draw[PathGray,dashed] (1.664769,-0.15) -- (5.464719,1.62)
    node[right,font=\small] {$u$};
  \fill[ProvedBlue] (1.732701,0.138172) circle (0.04) (4.902505,2.305433) circle (0.04);
  \draw[<->,thin] (3.274917,0.60) -- (4.400000,0.60);
  \fill (4.4,0.6) circle (0.045);
  \draw[thin,black!65] (4.43,0.62) -- (4.96,1.09) -- (5.21,1.09)
    node[right,black,font=\small] {$(x,y)$};
  \node[ProvedBlue,font=\small] at (2.1,2.2) {$x=g(y)$};
  \node[font=\small] at (1.2,1.3) {liquid};
\end{tikzpicture}
\caption{The arctic curve $x=g(y)$ and the two tangent lines passing through a point $(x,y)$ in the shaded frozen corner. For $u_-<u<u_+$, the line $x=\ell_u(y)$ lies strictly to the left of $(x,y)$ at height $y$, and the horizontal arrow marks the gap $-\Phi'_{x,y}(u)$.}
\label{fig:envelope}
\end{figure}
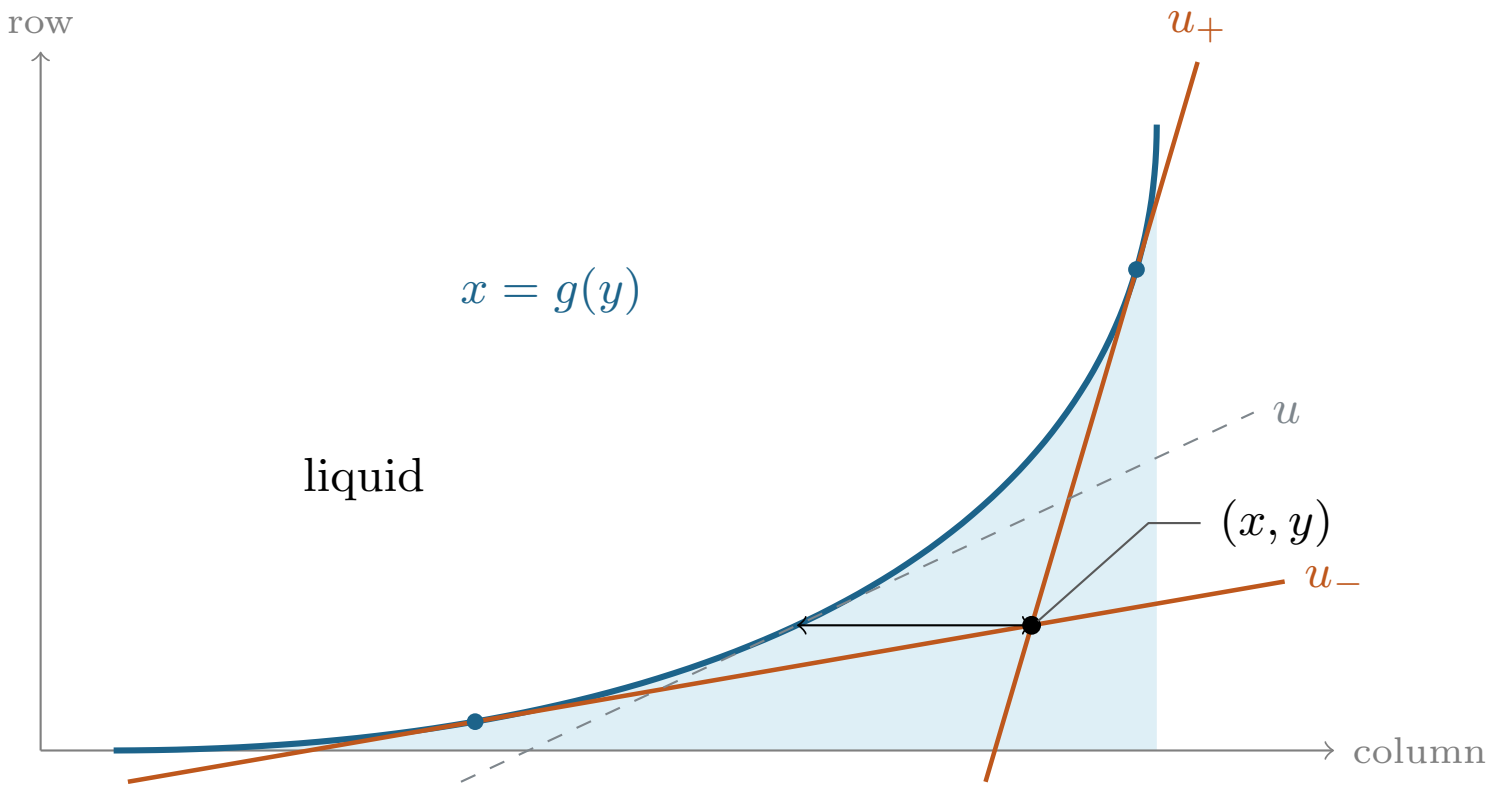

Proposition~\ref{prop:geometry} shows that 
 $\lambda\mapsto y(\lambda)$ is a strictly
increasing bijection from $J$ onto $(0,y_*)$, hence the south-east arctic arc~\eqref{eq:arc} can be represented as a graph $x=g(y)$ on $(0,y_*)$, which is strictly concave and has slope $g'(y(\lambda))=v(\lambda)$. Figure~\ref{fig:envelope} shows the curve together with the two tangents passing through a point in the frozen corner.

To capture the edge fluctuations near $(x(\lambda),y(\lambda))$, we introduce the scaling constants
\begin{equation}\label{eq:scales}
	\chi=\Bigl(\frac{\nu y'}{2}\Bigr)^{1/3},\qquad \tau=\frac{y'}{\chi}=\frac{2\chi^2}{\nu},
\end{equation}
where all functions are evaluated at $\lambda$. As verified in~\eqref{eq:scale-balance}, these are the unique constants for which a random walk of step variance $\nu$, rescaled by $\tau N^{2/3}$ in the row direction and $\chi N^{1/3}$ in the column direction, has limiting diffusivity $2$, while the arctic curve centered around its tangent converges to the parabola $-t^2$. At a point on the curve, Proposition~\ref{prop:cubic} shows that the centered phase function vanishes to third order:
\begin{equation}\label{eq:cubic-intro}
	\Phi_{x(\lambda),y(\lambda)}(\lambda+k)-\Phi_{x(\lambda),y(\lambda)}(\lambda)=\tfrac13\chi^3k^3+O(k^4).
\end{equation}

\subsection{Airy line ensemble limit}\label{sec:airy-result}

For $\lambda\in J$ and $1\le j\le N$, define the rescaled $j$-th path near $(x(\lambda),y(\lambda))$ by
\begin{equation}\label{eq:Y}
	Y^{\lambda}_{N,j}(t)=\frac{R_{N,j}\bigl(Ny+\tau N^{2/3}t\bigr)-Nx-v\tau N^{2/3}t}{\chi N^{1/3}},\qquad t\in\bbR,
\end{equation}
where $x,y,v,\chi,\tau$ are evaluated at $\lambda$, and we set $Y^{\lambda}_{N,j}\equiv0$ for $j>N$. We equip $C(\bbR\times\bbZ_{>0})$ with the topology of uniform convergence on compact sets of the form $[-T,T]\times\{1,\dots,m\}$.

Recall that the \emph{Airy line ensemble} $\cA=(\cA_j)_{j\ge1}$ is the unique in law
ensemble of strictly ordered continuous curves on $\bbR$ such that, for
every finite set of times $T\subset\bbR$, the point configuration
\[
\bigl\{(t,\cA_j(t)):t\in T,\ j\ge1\bigr\}
\]
is determinantal on $T\times\bbR$ with the extended Airy kernel
\cite{prahofer2002,corwin2013}. The ensemble is stationary in $t$.
Its top curve is the $\mathrm{Airy}_2$ process, with
$\prob(\cA_1(0)\le s)=F_2(s)$, the GUE Tracy--Widom distribution
function~\cite{tracywidom1994}.

The parabolically shifted ensemble $(\cA_j(t)-t^2)_{j\ge1}$ satisfies
the \emph{Brownian Gibbs property} with diffusivity~$2$
\cite[Theorem~3.1]{corwin2013}. Given the shifted ensemble outside
$(t_1,t_2)\times\{r,\ldots,m\}$, the conditional law of curves
$r,\ldots,m$ on $[t_1,t_2]$ is that of independent Brownian bridges
of diffusivity~$2$ between their respective endpoints, conditioned to
remain strictly ordered, above curve $m+1$, and, when $r>1$, below
curve $r-1$.

Our main theorem establishes convergence of the rescaled outermost paths to the parabolic Airy line ensemble along the south-east arctic arc, and by symmetry along all four outer arctic arcs.

\begin{thm}\label{thm:main}
Assume~\eqref{eq:weights}. Let $I\Subset J$ be a compact interval, and let $\lambda_N\in I$ be any deterministic sequence.
Then, as $N\to\infty$,
\begin{equation*}
	\bigl(Y^{\lambda_N}_{N,j}\bigr)_{j\ge1}\Longrightarrow\bigl(\cA_j(t)-t^2\bigr)_{j\ge1}
	\qquad\text{in }C(\bbR\times\bbZ_{>0}).
\end{equation*}
By the reflection symmetries of Section~\ref{sec:symmetries}, the analogous limit holds along each of the other three outer arctic arcs, with $a$ and $b$ interchanged at the south-west and north-east corners.
\end{thm}

Specializing to the top curve at $t=0$ yields GUE Tracy--Widom fluctuations at every interior point of the arctic arc, alongside the uniform law of large numbers for the outermost path.

\begin{cor}\label{cor:TW}
Let $x=g(y)$, $0<y<y_*$, be the south-east arctic arc from Section~\ref{sec:arctic}. Let $(s_N)$ be a sequence of integers such that $s_N/N$ stays in a compact subset of $(0,y_*)$, and set $\lambda_N=y^{-1}(s_N/N)$.
Then
\begin{equation*}
	\frac{R_N(s_N)-Ng(s_N/N)}{\chi(\lambda_N)N^{1/3}}\Longrightarrow\cA_1(0).
\end{equation*}
Moreover, $\sup_{u\in I_0}|R_N(Nu)/N-g(u)|\to0$ in probability for every compact interval $I_0\Subset(0,y_*)$.
\end{cor}

Both the arctic curve theorem and the tightness proof rely on the following quantitative finite-volume tail bounds for the outermost path.

\begin{thm}\label{thm:tails}
For every compact interval $I_0\Subset(0,y_*)$, there exist constants $C,c>0$ such that, for all $N\ge1$, all integers $s$ with $s/N\in I_0$, and all $M\ge0$,
\begin{equation*}
	\prob\bigl(|R_N(s)-Ng(s/N)|\ge MN^{1/3}\bigr)\le Ce^{-cM^{3/2}}.
\end{equation*}
Moreover, with $\chi=\chi(y^{-1}(s/N))$, there exists $\varepsilon>0$ such that for all $0<M\le\varepsilon N^{2/3}$,
\begin{equation*}
	\prob\bigl(R_N(s)-Ng(s/N)\ge \chi MN^{1/3}\bigr)\le\Bigl(1+C\tfrac{\sqrt M}{N^{1/3}}\Bigr)\exp\Bigl(-\tfrac43M^{3/2}+C\tfrac{M^{5/2}}{N^{2/3}}\Bigr).
\end{equation*}
\end{thm}

Note that the coefficient $\frac43$ matches the leading exponent in the right-tail asymptotics of the GUE Tracy--Widom law, $-\log(1-F_2(s))\sim\frac43s^{3/2}$.

\subsection{Upper-tail large deviations}\label{sec:ldp-result}

Our method also gives the upper-tail large deviations of the outermost path inside the frozen corner. Consider a point $(x,y)$ in the open south-east frozen corner, meaning $0<y<y_*$ and $g(y)<x<1$. By strict concavity of $g$, exactly two tangent lines to the arctic curve pass through $(x,y)$; letting $u_-<u_+$ be their parameters, so that $\ell_{u_-}(y)=\ell_{u_+}(y)=x$, we define the rate function
\begin{equation}\label{eq:rate}
 I_y(x)=\int_{u_-}^{u_+}\bigl(x-\ell_u(y)\bigr)\,\rd u .
\end{equation}

\begin{thm}\label{thm:ldp}
Assume~\eqref{eq:weights}, and fix $(x,y)$ with $0<y<y_*$ and $g(y)<x<1$. Then for all integer sequences $1\le s_N,r_N\le N$ with $s_N/N\to y$ and $r_N/N\to x$,
\begin{equation}\label{eq:ldp}
 \lim_{N\to\infty}\frac1N\log\prob\bigl(R_N(s_N)\ge r_N\bigr)=-I_y(x).
\end{equation}
The convergence holds uniformly on compact subsets of the open frozen corner, and the analogous limit holds at the other three corners in the reflected coordinates of Section~\ref{sec:symmetries}.
\end{thm}

As $(x,y)$ approaches the arctic curve at fixed $y$, the two tangent parameters $u_\pm$ coalesce, and the resulting edge expansion of $I_y(x)$ recovers the coefficient $4/3$ of the GUE Tracy--Widom upper tail (see Remark~\ref{rmk:edge}).

\subsection{Proof strategy and organization of the paper}\label{sec:strategy}

Our approach is a probabilistic version of the tangent method of Colomo and Sportiello. Unlike in the geometric tangent method, where one pulls the outermost path into the frozen corner by shifting its bottom turn macroscopically, we leave the configuration unchanged, send an independent random walk into the frozen corner and record where it first runs into the outermost path. The walk uses the same free-path weights as the paths themselves.

Here is the construction. Fix $\lambda>0$ and let $\Sigma_r$ be a random walk with independent increments $\omega_i\sim\pi_\lambda$ from~\eqref{eq:pi}. For each $m\ge0$, we start a probe path $\Gamma_m$ at column $N-m$ on the bottom boundary with the same walk $\Sigma_r$. Declare each vertex of the grid open independently with probability $\eta=(a/c)^2$. A probe is accepted if it exits through the right boundary without crossing or sharing an edge with the configuration, and every vertex where it touches $R_N$ is open; otherwise it is rejected.  The rejection threshold $D_{N,\lambda}$ (defined formally in Section~\ref{sec:probe-def}, after we introduce the Gibbs resampling property and free walk law in Sections~\ref{sec:rows}--\ref{sec:tangent}) is the smallest $m$ such that $\Gamma_m$ is rejected.
 Proposition~\ref{prop:threshold} shows that $D_{N,\lambda}$ lies within one of the first-contact offset $D_0$:
\[
D_0\le D_{N,\lambda}\le D_0+1,\qquad
N-D_0=\max_{0\le r<N}\{R_N(r+1)-\Sigma_r\}.
\]
We use the Laplace transform of $D_{N,\lambda}$ to control the maximum above. In Section~\ref{sec:spectral}, we introduce the standard spectral parametrization of the six-vertex weights and let $Z_{N+1}(\xi,\zeta)$ denote the partition function on the $(N+1)\times(N+1)$ square with inhomogeneous spectral parameters $\xi$ on the bottom row and $\zeta$ on the rightmost column (and homogeneous weights elsewhere). Following the path-deletion idea of Sportiello~\cite{sportiello2019}, we prove the identity (with $b(\cdot)$ and $\rho$ defined in Section~\ref{sec:spectral})
\[
\bbE\bigl[e^{-kD_{N,\lambda}}\bigr]
=\frac{Z_{N+1}(\xi,\zeta)}
{c[b(\xi)b(\zeta)]^N Z_N},
\qquad
\xi=\rho(\lambda+k),\quad
\zeta=\rho(\Lambda(\lambda)),\quad k>-\lambda.
\]

Section~\ref{sec:asymptotics} computes the asymptotics of this ratio from the Izergin--Korepin determinant and the associated orthogonal polynomials. Inspired by~\cite{bleherliechty2009ferro}, we compare the orthogonality weight $w$ with a reference weight $w^{\mathrm{ref}}$ for which the relevant quantities can be computed explicitly. The two weights satisfy $|w-w^{\mathrm{ref}}|\le C(w^{\mathrm{ref}})^2$. This bound gives the same leading-order asymptotics for both weights, and it also lets the difference of the two kernels continue analytically across the freezing line $\xi+\zeta=\gm$, so that both signs of $k$ can be treated. With $\Psi(\lambda,k)=F(\lambda+k)-F(\lambda)-k$, Theorem~\ref{thm:mean} shows that
\[
\bbE\bigl[e^{-kD_{N,\lambda}}\bigr]
=e^{N\Psi(\lambda,k)}\bigl(1+O(|k|)\bigr)
\]
for small $|k|$, uniformly in $N$ and locally uniformly in $\lambda$, and that the exponential growth rate is still $\Psi(\lambda,k)$ for every fixed $k>-\lambda$. The same computation gives an explicit formula for the boundary free energy $F$ (Theorem~\ref{thm:free-energy}). Section~\ref{sec:curve} uses this formula and the spectral measure $\mu$ to show that the arctic arc is strictly concave and symmetric about the anti-diagonal, to expand the phase function to third order, and to find the KPZ scaling constants.

The remaining sections turn these estimates into statements about the paths. Section~\ref{sec:ldp} treats fixed $k>0$. The exponential of the maximum defining $N-D_0$ and the sum of the corresponding exponentials over all rows differ by at most a factor of $N$, so they have the same exponential growth rate. This gives the joint scaled cumulant generating function of $(R_N(U_N+1)/N,U_N/N)$, where $U_N$ is an independent uniform row. A G\"artner--Ellis exponential tilting argument then produces the rate function, and monotonicity of $R_N$ lets us replace the random row by a fixed one, which proves Theorem~\ref{thm:ldp}.

Section~\ref{sec:tails} works at the fluctuation scale $|k|\asymp N^{-1/3}$. If the two probe parameters are placed symmetrically around $\lambda$, the even-order terms in the phase expansion cancel, and the cubic term gives the sharp constant $4/3$ in the upper tail of Theorem~\ref{thm:tails}. Repeating this along a mesh of nearby tangents gives a parabolic upper bound for $R_N$. For the lower tail, a negative tilt combined with the parabolic bound shows that $R_N$ is unlikely to stay far below its tangent over a window of order $\sqrt{M}\,N^{2/3}$ rows. We pick one high row on each side of the target row, resample the path between them, and compare it with a free random walk bridge. This gives the one-point lower tail and completes the proofs of Theorem~\ref{thm:tails} and of the arctic curve theorem.

Section~\ref{sec:tightness-bg} passes from the top path to the whole ensemble. Because the arctic arc curves downward and Gibbs resampling is stochastically monotone, the height bounds extend to any fixed number of paths. Resampling on a larger interval and comparing with wall-free bridges in its middle part gives tightness, and shows that the curves of every subsequential limit are almost surely strictly ordered. The discrete Gibbs property passes to the limit as the Brownian Gibbs property, and the strong characterization of Aggarwal and Huang~\cite{aggarwal2025} identifies every subsequential limit as the parabolic Airy line ensemble shifted by an independent random constant $C$.

To show that $C=0$, Section~\ref{sec:airy} returns to the probe identity with $k=r/(\chi N^{1/3})$ and takes its scaling limit. A shift by $C$ multiplies the limiting probe functional by $e^{rC}$, and for the unshifted Airy ensemble the value of this functional is given by Rains's exponential moment identity for the Baik--Rains distribution~\cite{rains2000}. Comparing the two gives $\bbE[e^{rC}]=1$ for all $r>0$, hence $C=0$ almost surely. Reflecting the square carries the result from the south-east arc to the other three outer arcs.

\subsection{Extensions and future directions}\label{sec:future}

The probabilistic framework developed here separates the integrable input cleanly from the probabilistic analysis: once a Gibbsian line ensemble admits a two-sided exponential moment identity and monotone (or weakly monotone) Gibbs resampling, the roadmap of this paper---tail bounds, tightness, and the Airy limit---should carry through. This suggests several natural directions for future work.

\emph{Other six-vertex regimes, domains, and lattice vertex models.}
Extending the Airy line ensemble limit to the remainder of the disordered phase ($-1<\Delta<1$ with $c<\max\{a,b\}$, where log-concavity fails) remains open. At least within suitable parameter regimes, the same framework is naturally suited to other six-vertex geometries---such as reflecting boundary conditions, symmetry classes of alternating sign matrices, and $L$-shaped or multi-bundle domains~\cite{aggarwal2022,colomosportiello2016,debinruelle2021}---as well as to other integrable vertex models with exact boundary-refined partition function formulas, notably the five-vertex~\cite{degierkenyonwatson2021,burenevpronko2021} and twenty-vertex~\cite{difrancescoguitter2020,debindifrancescoguitter2020} models.

\emph{Other integrable KPZ models.}
We expect a similar approach to apply to zero- and positive-temperature solvable directed polymers---such as exponential last-passage percolation, the log-gamma polymer, the O'Connell--Yor polymer, and the KPZ line ensemble~\cite{seppalainen2012,oconnellyor2001,cosz2014,corwinhammond2016}---where exact two-parameter exponential moment identities arising from Burke's property~\cite{rains2000,ejs2023} play the role of $\bbE[e^{-kD_{N,\lambda}}]$. This would lead to a unified treatment of the Airy line ensemble limit for these models without relying on heavy and model-specific algebraic or asymptotic machinery. Extending the method to the stochastic six-vertex model and ASEP~\cite{bbw2016,landonsosoe2023} would additionally require handling weak monotonicity of Hall--Littlewood Gibbs measures~\cite{corwindimitrov2018,aggarwalcorwinhegde2024} and a reverse variational comparison for negative tilts.

\emph{Inner arctic boundary and lower tails.}
In the antiferroelectric phase $\Delta<-1$, analyzing fluctuations along the inner arctic curve separating the disordered and central ordered regions remains an interesting open problem. Finally, while our negative-tilt probe yields the $e^{-cM^{3/2}}$ lower tail in Theorem~\ref{thm:tails}, recovering the sharp cubic lower tail $\exp(-\frac{1}{12}M^3)$ of the Tracy--Widom distribution and the corresponding speed-$N^2$ lower-tail large deviations remains open.

\medskip
\noindent\textit{Conventions.}
Throughout the paper, $I\Subset J$ denotes a compact subinterval of $J=(0,\infty)$. Positive constants $C,c$ may change from line to line and depend only on $(a,b,c)$ and the relevant compact parameter sets. We write $\prob=\prob_N$ and $\bbE=\bbE_N$ for the domain-wall measure, $\prob_W$ and $\bbE_W$ for the auxiliary randomness of the probe walk and open vertices, and again $\prob$ and $\bbE$ for their product measure whenever both are present. Unless otherwise specified, extrema involving the probe walk or its increments are over integer row indices, with $\min\varnothing=+\infty$ and $\max\varnothing=-\infty$. For convenience, Table~\ref{tab:notation} summarizes the main notation used in the paper.

\begin{table}[htbp]
\centering\small
\caption{Main notation.}\label{tab:notation}
\begin{tabularx}{\linewidth}{@{}lX@{}}
\toprule
$\sigma$; $R_{N,j}(s)$, $R_N$, $\Rb(r)$ & configuration; path coordinates; outermost path; $\Rb(r)=R_N(\min\{r+1,N\})$\\
$b_*=b/a$, $c_*=c/a$, $\eta=(a/c)^2$ & relative weights; contact factor\\
$\pi_\lambda$; $\Lambda,v,\nu$; $\psi(\lambda,k)$ & free-walk step law~\eqref{eq:pi}; \eqref{eq:Lambda}; $\psi=\Lambda(\lambda+k)-\Lambda(\lambda)$\\
$\Sigma_r$, $\Gamma_m$, $D_0$, $D=D_{N,\lambda}$ & walk; probe at offset $m$; first-contact offset~\eqref{eq:Dl}; rejection threshold~\eqref{eq:D-def}\\
$F$, $\Psi$, $\Phi_{x,y}$, $\Upsilon_\lambda$ & boundary free energy; $\Psi=F(\lambda+k)-F(\lambda)-k$; phase function; centered phase~\eqref{eq:Upsilon}\\
$x(\lambda),y(\lambda)$, $g$, $y_*$, $\chi,\tau$, $T_{N,\lambda}$ & arctic curve; $y_*=1-F'(0)$; scales~\eqref{eq:scales}; tangent line~\eqref{eq:tangent-line}\\
$\ell_u(y)$, $u_\pm$, $I_y(x)$ & tangent line~\eqref{eq:tangent-height}; tangent parameters~\eqref{eq:roots-intro}; rate function~\eqref{eq:rate}\\
$\gamma,\alpha$, $\gamma_\pm=\gamma\pm\alpha$, $s(\cdot)$ & spectral parameters (Section~\ref{sec:spectral})\\
$a(\xi),b(\xi)$, $\sM$, $\rho$, $\xi^*$ & weights $s(\gm-\xi),s(\gp+\xi)$; $\sM=c/(a(\cdot)b(\cdot))$; inverse of $\lambda(\xi)$; reflected $\xi^*=\gm-\xi$\\
$\mu$, $P_j$, $\mathfrak h_j$, $L_j$, $\sS_n,\sE_n$ & spectral measure; monic orthogonal polynomials; squared norms; Laplace transforms; kernels~\eqref{eq:KN}\\
$\sH,\Theta,\varphi,\sK_n,\Theta_n$, $\kappa$ & reference functions (Section~\ref{sec:reference}); $\kappa=\pi/(2\gamma)$\\
\bottomrule
\end{tabularx}
\end{table}

\clearpage
\section{The rejection threshold of a free path}
\label{sec:probe}

In this section, we translate the six-vertex weights into row transition weights for the lattice paths. These weights determine the Gibbs resampling property of the domain-wall path ensemble. Using an independent random walk with exponentially tilted row weights to probe the outermost path $R_N$ from the frozen side, we introduce the rejection threshold $D_{N,\lambda}$ and derive an exact formula for its Laplace transform as a ratio of partition functions by deleting the outermost path from an enlarged $(N+1)\times(N+1)$ grid.

\subsection{Row weights and Gibbs resampling}\label{sec:rows}

Dividing all vertex weights by $a$ leaves the measure $\prob_N$ unchanged. Under this normalization, empty and full vertices have weight $1$, straight vertices have weight $b_*:=b/a$, and turns have weight $c_*:=c/a$.

We view the six-vertex Gibbs weights as the product of the free path weights for each path $j$, multiplied by the interaction factors. Consider path $j$ as it crosses a row $s>j$. It enters the row from below at column $x=R_{N,j}(s-1)$ and exits to the north at column $x+d=R_{N,j}(s)$ for some $d\ge0$. When $d=0$, the path goes straight through a single vertex; when $d\ge1$, it makes two turns separated by $d-1$ straight horizontal vertices. Without interaction, path $j$ therefore accumulates the row weight
\begin{equation}\label{eq:wr}
	w(0)=b_*,\qquad w(d)=c_*^2\,b_*^{d-1}\quad(d\ge1),
\end{equation}
and we extend $w$ to all of $\bbZ$ by setting $w(d)=0$ for $d<0$.

\begin{figure}[!b]
\centering
{\setlength{\unitlength}{0.85cm}%
\begin{picture}(10.0,3.8)(-2.0,-0.85)
  \multiput(0.45,0)(0.25,0){21}{\textcolor{black!25}{\line(1,0){0.14}}}
  \multiput(0.45,2)(0.25,0){21}{\textcolor{black!25}{\line(1,0){0.14}}}
  \put(0.45,1){\textcolor{black!15}{\line(1,0){5.1}}}
  \linethickness{1.5pt}
  \put(0,0){\textcolor{PathGray}{\put(1,0){\line(0,1){1}}\put(1,1){\line(1,0){2}}\put(3,1){\vector(0,1){1.35}}}}
  \put(0,0){\textcolor{ProvedBlue}{\put(3,-0.35){\line(0,1){1.35}}\put(3,1){\line(1,0){2}}\put(5,1){\vector(0,1){1.35}}}}
  \put(3,1){\circle*{0.14}}
  \put(3,-0.62){\makebox(0,0){\small\textcolor{ProvedBlue}{$R_{N,j}(s-1)$}}}
  \put(3,2.70){\makebox(0,0){\small\textcolor{PathGray}{$R_{N,j+1}(s)$}}}
  \put(5.15,1.55){\small\textcolor{ProvedBlue}{path $j$}}
  \put(0.75,0.55){\makebox(0,0)[r]{\small\textcolor{PathGray}{path $j+1$}}}
  \put(-1.75,-0.08){\small above row $s-1$}
  \put(-1.45,1.92){\small above row $s$}
  \linethickness{0.6pt}
  \put(4.0,0.35){\textcolor{black!65}{\vector(-3,2){0.85}}}
  \put(4.1,0.28){\small contact, factor $\eta$}
\end{picture}}
\caption{At a contact, adjacent paths satisfy $R_{N,j}(s-1)=R_{N,j+1}(s)$. The two turns merge into a full vertex, multiplying the weight by $\eta=(a/c)^2$.}
\label{fig:contact}
\end{figure}
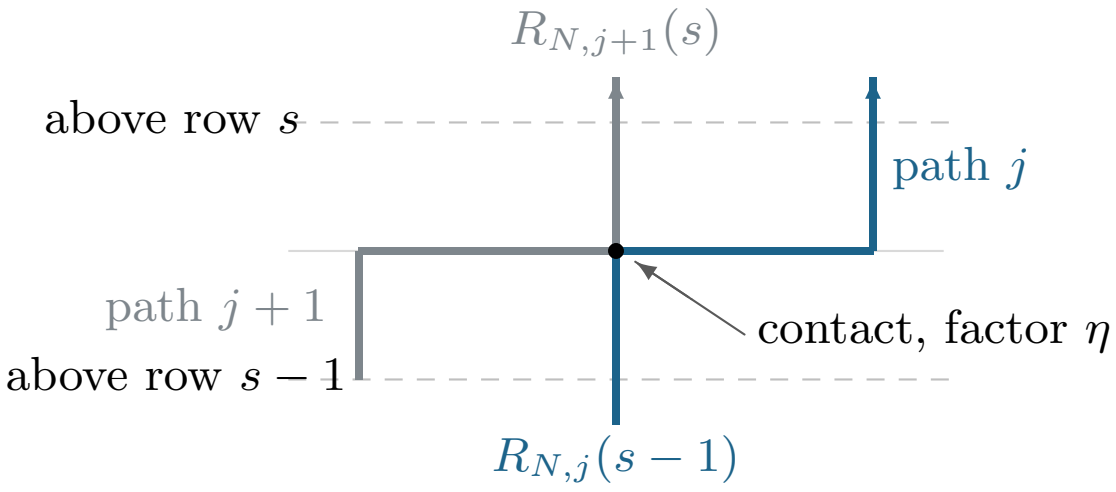

When multiple paths interact, two neighboring paths $j$ and $j+1$ cannot share a horizontal edge in any row $s\ge j+1$. Alongside the strict ordering $R_{N,j}(s)>R_{N,j+1}(s)$, this imposes the \emph{staggered constraint} $R_{N,j}(s-1)\ge R_{N,j+1}(s)$. Whenever equality holds, say $x=R_{N,j}(s-1)=R_{N,j+1}(s)$, path $j+1$ arrives at the vertex $(x,s)$ from the west and turns north, while path $j$ arrives from the south and turns east. At such a vertex, the two turns (which would together contribute $c_*^2$ in the product of isolated row weights) merge into a single full vertex of weight $1$, as illustrated in Figure~\ref{fig:contact}. Each such \emph{contact} therefore multiplies the product of single-path row weights by
\begin{equation}\label{eq:eta}
	\eta=c_*^{-2}=(a/c)^2\le1 .
\end{equation}

To compare conditional bridge laws across different boundary configurations, it is convenient to combine the staggered constraint and the contact weight into a single interaction kernel $\iota\colon\bbZ\cup\{+\infty\}\to[0,1]$, defined by $\iota(d)=0$ for $d<0$, $\iota(0)=\eta$, and $\iota(d)=1$ for $d>0$ (including $d=+\infty$). Given integer endpoints $u_0\le u_1$ and a length $n\ge1$, a \emph{free random walk bridge} on $\{0,\dots,n\}$ from $u_0$ to $u_1$ is the probability measure on integer paths $x=(x(0),\dots,x(n))$ with $x(0)=u_0$ and $x(n)=u_1$ whose weight is proportional to $\prod_{t=1}^n w(x(t)-x(t-1))$. Given a lower wall $f\colon\{0,\dots,n\}\to\bbZ\cup\{-\infty\}$ and an upper wall $g\colon\{0,\dots,n\}\to\bbZ\cup\{+\infty\}$, we define the interaction weight of $m$ trajectories $x=(x_1,\dots,x_m)$ on $\{0,\dots,n\}$ by
\begin{equation}\label{eq:Xi}
	\Xi_{f,g}(x)=\prod_{t=0}^n\bfone\bigl\{g(t)>x_1(t)>\cdots>x_m(t)>f(t)\bigr\}\prod_{t=1}^n\prod_{j=0}^m\iota\bigl(x_j(t-1)-x_{j+1}(t)\bigr),
\end{equation}
with the convention $x_0:=g$, $x_{m+1}:=f$, and $\bfone\{u>-\infty\}=\bfone\{u<+\infty\}=1$. Whenever reweighting $m$ independent free random walk bridges by $\Xi_{f,g}$ yields a strictly positive total weight, normalizing it defines an \emph{$m$-curve Gibbs bridge law} with lower wall $f$ and upper wall $g$. Taking $f\equiv-\infty$ or $g\equiv+\infty$ removes the corresponding wall; when both walls are absent ($f\equiv-\infty$ and $g\equiv+\infty$), we write $\Xi:=\Xi_{-\infty,+\infty}$ and speak simply of an \emph{$m$-curve Gibbs bridge}.

For path indices $1\le r\le m<N$ and rows $m+1\le s_1<s_2\le N$, let $\cF^{r,m}_{\mathrm{ext}}(s_1,s_2)$ denote the exterior $\sigma$-field generated by all paths with indices outside $\{r,\dots,m\}$ together with the paths $r,\dots,m$ outside the open row interval $(s_1,s_2)$. Following~\cite[Definition~2.4 and Lemma~2.5]{corwin2013}, we define a \emph{stopping domain} to be either empty or a random pair $(s_-,s_+)$ of rows $m+1\le s_-<s_+\le N$ such that $\{s_-=s_1,s_+=s_2\}\in\cF^{r,m}_{\mathrm{ext}}(s_1,s_2)$ for every $m+1\le s_1<s_2\le N$. Combining the row weights with the contact factors yields the following discrete Gibbs property for the domain-wall six-vertex path ensemble.

\begin{prop}\label{prop:gibbs}
Fix path indices $1\le r\le m<N$ and rows $m+1\le s_1<s_2\le N$. Conditionally on $\cF^{r,m}_{\mathrm{ext}}(s_1,s_2)$, the law of $(R_{N,j}(s))_{r\le j\le m,\ s_1\le s\le s_2}$ is the Gibbs bridge law on $\{s_1,\dots,s_2\}$ matching the prescribed boundary values at $s_1$ and $s_2$, with upper wall $R_{N,r-1}$ (or $+\infty$ if $r=1$) and lower wall $R_{N,m+1}$; explicitly, its weight is proportional to
\begin{equation}\label{eq:gibbs}
	\prod_{s=s_1+1}^{s_2}\Bigl(\eta^{\,\mathrm{cont}_s}\prod_{j=r}^m w\bigl(R_{N,j}(s)-R_{N,j}(s-1)\bigr)\Bigr),
\end{equation}
restricted to integer trajectories obeying $R_{N,j}(s)>R_{N,j+1}(s)$ and $R_{N,j}(s-1)\ge R_{N,j+1}(s)$ for all relevant indices $j$ and $s$, where $\mathrm{cont}_s$ counts the contacts in row $s$ involving at least one of the paths $r,\dots,m$. More generally, for every stopping domain $(s_-,s_+)$, on each event $\{s_-=s_1,s_+=s_2\}$ the conditional law inside $(s_-,s_+)$ given $\cF^{r,m}_{\mathrm{ext}}(s_1,s_2)$ is the same Gibbs bridge law.
\end{prop}

\begin{proof}
Because $s_1\ge m+1$, every path with index at most $m+1$---including the lower wall $R_{N,m+1}$---has already entered the grid from the west boundary by row $s_1$, so the strict ordering $R_{N,j}(s)>R_{N,j+1}(s)$ holds for all $r\le j\le m$ and all $s_1\le s\le s_2$. Under the normalized vertex weights $(1,b_*,c_*)$, the weight of a configuration factorizes over rows, and within the strip $(s_1,s_2]$ the contribution of the resampled paths together with their contacts against paths $r-1$ and $m+1$ equals~\eqref{eq:gibbs}, up to $\cF^{r,m}_{\mathrm{ext}}(s_1,s_2)$-measurable factors. Rewriting the staggered constraints and contact factors via $\iota$ identifies this measure with the stated Gibbs bridge law. Finally, for a stopping domain $(s_-,s_+)$, because $\{s_-=s_1,s_+=s_2\}\in\cF^{r,m}_{\mathrm{ext}}(s_1,s_2)$, restricting to this event leaves the conditional distribution inside $(s_1,s_2)$ unchanged.
\end{proof}

The stopping domains we will consider for a block $\{r,\dots,m\}$ ($1\le r\le m<N$) are of the following form: given a path $R_{N,j}$ with $r\le j\le m$, a deterministic threshold $h$, and two disjoint integer intervals $[a_-,b_-]\cap\bbZ$ and $[a_+,b_+]\cap\bbZ$ satisfying $m+1\le a_-\le b_-< a_+\le b_+\le N$, we set $s_-:=\min\{s\in [a_-,b_-]\cap\bbZ: R_{N,j}(s)\ge h(s)\}$ and $s_+:=\max\{s\in [a_+,b_+]\cap\bbZ: R_{N,j}(s)\ge h(s)\}$. Here we take $(s_-,s_+)$ to be empty if either set is empty.

Notice next that the ratios $w(d+1)/w(d)=b_*$ and $\iota(d+1)/\iota(d)=1$ are constant for $d\ge1$, while at $d=1$ we have
\begin{equation*}
	\frac{w(1)^2}{w(0)w(2)}=\frac{c^2}{b^2},\qquad \frac{\iota(1)^2}{\iota(0)\iota(2)}=\frac1\eta=\frac{c^2}{a^2}.
\end{equation*}
Hence $w$ is log-concave on $\bbZ$ if and only if $c\ge b$, and $\iota$ is log-concave on $\bbZ$ if and only if $c\ge a$. Our standing assumption~\eqref{eq:weights} is therefore precisely the condition under which both $w$ and $\iota$ are log-concave, which will yield stochastic monotonicity of Gibbs bridge laws in their boundary data. This is the level-line counterpart of the FKG inequality and boundary-condition monotonicity for the six-vertex height function (established for $a=b\le c$ by Duminil-Copin, Karrila, Manolescu, and Oulamara~\cite{delocalization}); for completeness we give a self-contained proof directly for Gibbs bridge laws across the full regime $0<a,b\le c$.

\begin{lm}\label{lm:monotone}
Let $\mathbf P_-$ and $\mathbf P_+$ be two $m$-curve Gibbs bridge laws on $\{0,\dots,n\}$ with starting points $u_j^-,u_j^+$, ending points $v_j^-,v_j^+$ ($1\le j\le m$), and lower walls $f_-,f_+$ and upper walls $g_-,g_+$, respectively. Assume that $u_j^-\le u_j^+$ and $v_j^-\le v_j^+$ for all $1\le j\le m$, and that $f_-\le f_+$ and $g_-\le g_+$ pointwise. Then $\mathbf P_+$ stochastically dominates $\mathbf P_-$ and there is a coupling $(x^-,x^+)$ of $(\mathbf P_-,\mathbf P_+)$ such that $x^-\le x^+$ coordinatewise almost surely.
\end{lm}

\begin{proof}
Set $k_-:=\min_j u^-_j$ and $k_+:=\max_j v^+_j$. Since admissible paths are nondecreasing, the supports of $\mathbf P_-$ and $\mathbf P_+$ lie in the finite distributive lattice $\Omega:=\{k_-,\dots,k_+\}^{\{1,\dots,m\}\times\{0,\dots,n\}}$, equipped with the coordinatewise order and coordinatewise min/max $(X\wedge Y)_j(t):=\min\{X_j(t),Y_j(t)\}$ and $(X\vee Y)_j(t):=\max\{X_j(t),Y_j(t)\}$. Let $W_-$ and $W_+$ be the unnormalized weights of $\mathbf P_-$ and $\mathbf P_+$, extended by zero to $\Omega$.

Observe that for any log-concave $h\colon\bbZ\to[0,\infty)$ with interval support and any integers $p_1,p_2,q_1,q_2$,
\[
 h(p_1-q_1)\,h(p_2-q_2)\le h\bigl((p_1\wedge p_2)-(q_1\wedge q_2)\bigr)\,h\bigl((p_1\vee p_2)-(q_1\vee q_2)\bigr).
\]
Indeed, the two sides coincide unless $(p_1,p_2)$ and $(q_1,q_2)$ are oppositely ordered, in which case the differences on the right lie strictly between $p_1-q_1$ and $p_2-q_2$ with the same sum, so the bound follows from the concavity of $\log h$. Applying this to $w$, $\iota$, and $\bfone\{d>0\}$---together with $u^-_j\le u^+_j$, $v^-_j\le v^+_j$, $f_-\le f_+$, $g_-\le g_+$, and the monotonicity of $\iota$ and $\bfone\{d>0\}$ when a wall takes the value $\pm\infty$---gives a factorwise inequality whose product is
\[
 W_-(X)W_+(Y)\le W_-(X\wedge Y)W_+(X\vee Y),\qquad X,Y\in\Omega.
\]
Applying the Ahlswede--Daykin four functions theorem~\cite{ahlswede1978} to the previous inequality then yields
\[
 \Bigl(\sum_{X\in A}W_-(X)\Bigr)\Bigl(\sum_{Y\in\Omega}W_+(Y)\Bigr)
 \le \Bigl(\sum_{X\in A\wedge\Omega}W_-(X)\Bigr)\Bigl(\sum_{Y\in A\vee \Omega}W_+(Y)\Bigr)\le \Bigl(\sum_{X\in \Omega}W_-(X)\Bigr)\Bigl(\sum_{Y\in A}W_+(Y)\Bigr),
\]
for any increasing $A\subset\Omega$, since for such $A$ we have $A\wedge\Omega\subset\Omega$ and $A\vee\Omega\subset A$. Dividing both sides by $Z_-Z_+>0$, where the normalizing constants are $Z_\pm:=\sum_{X\in\Omega}W_\pm(X)$, we get $\mathbf P_-(A)\le\mathbf P_+(A)$. Finally, by Strassen's theorem there is a coupling $(x^-,x^+)$ of $\mathbf P_-$ and $\mathbf P_+$ with $x^-\le x^+$ coordinatewise almost surely.
\end{proof}

\begin{rmk}\label{rmk:tilt-bridge}
Replacing $w(d)$ by an exponentially tilted weight $\widetilde w(d)=C\theta^d w(d)$ with $C,\theta>0$ multiplies the weight of any trajectory of length $n$ by $C^n\theta^{x(n)-x(0)}$. Since this factor depends only on the endpoints, $w$ and $\widetilde w$ induce the exact same Gibbs bridge laws. 
\end{rmk}

\subsection{Tangent method heuristics and exponential tilting}\label{sec:tangent}

To motivate our probe construction, in particular the choice of the random walk increment law, we briefly recall the tangent method of Colomo and Sportiello~\cite{colomosportiello2016}. The essential idea is to bias the bottom turn $R_N(1)$ eastward into the frozen corner. This pulls $R_N$ away from the bulk while the remaining paths stay close to the arctic boundary $x=g(y)$. The tangency assumption in~\cite{colomosportiello2016} argues that before rejoining the bulk, the detached segment of $R_N$ behaves as a free directed path along a straight line meeting $x=g(y)$ tangentially; thus if we vary the bias, we will obtain a family of tangent lines whose envelope is the arctic curve.

A convenient way to impose this bias is through an exponential tilt of $R_N(1)$: for $\lambda>0$, set
\begin{equation*}
	h_N(\lambda):=\bbE_N\bigl[e^{\lambda R_N(1)}\bigr],\qquad
	\prob_N^\lambda(\sigma):=\frac{e^{\lambda R_N(1)}}{h_N(\lambda)}\,\prob_N(\sigma),
\end{equation*}
with exponential growth rate $F(\lambda)=\lim_{N\to\infty}\frac1N\log h_N(\lambda)$ from~\eqref{eq:F-def}. One can show that under the tilted law, $R_N(1)/N$ concentrates around $F'(\lambda)$, which moves from the tangency point $F'(0)$ to $1$ as $\lambda$ varies from $0$ to $\infty$. This tilted ensemble is the grand-canonical counterpart of the entropic tangent method~\cite{sportiello2019,debinruelle2021}, with the Legendre transform of $F$ over positive tilts giving the upper-tail large-deviation rate function of $R_N(1)/N$ on $(F'(0),1)$. As shown in~\eqref{eq:one-row} and Theorem~\ref{thm:free-energy}, the tilt is realized by introducing a nonzero parameter $\xi$ on the bottom row, which allows us to evaluate $F$ explicitly.

Under the tangency heuristic that $R_N$ makes no contact with $R_{N,2}$ up to some row $s_*\in\{2,\dots,N\}$, conditionally on $(R_N(s))_{s\ge s_*}$, $(R_{N,j})_{j\ge2}$, and this non-contact event, the detached segment (read downward from the fixed point $(R_N(s_*),s_*)$) has the law of a random walk with independent increments
\begin{equation}\label{eq:pi}
	\pi_\lambda(d):=e^{-\Lambda(\lambda)}\begin{cases}1,&d=0,\\ (c/b)^2e^{-\lambda d},&d\ge1,\end{cases}
	\qquad\text{or equivalently}\qquad
	w(d)=b_*e^{\Lambda(\lambda)}\,(b_*e^{\lambda})^{d}\,\pi_\lambda(d),
\end{equation}
restricted to the same event inside $\{R_N(1)\ge1\}$. Indeed, writing $x_*=R_N(s_*)$ and $d_s=R_N(s)-R_N(s-1)$ for $2\le s\le s_*$, row $1$ contributes $c_*b_*^{R_N(1)-1}$ and there are no contacts in rows $2,\dots,s_*$. Substituting $R_N(1)=x_*-\sum_{s=2}^{s_*}d_s$ and~\eqref{eq:pi} rearranges the weight of the detached segment as
\begin{equation*}
	c_*b_*^{R_N(1)-1}e^{\lambda R_N(1)}\prod_{s=2}^{s_*}w(d_s)
	=\frac{c_*}{b_*}\,(b_*e^\lambda)^{x_*}\bigl(b_*e^{\Lambda(\lambda)}\bigr)^{s_*-1}\prod_{s=2}^{s_*}\pi_\lambda(d_s),
\end{equation*}
which is proportional to $\prod_{s=2}^{s_*}\pi_\lambda(d_s)$ once $(x_*,s_*)$ is fixed.

By Remark~\ref{rmk:tilt-bridge}, we may replace $w$ with $\pi_\lambda$ without changing the bridge law in~\eqref{eq:gibbs}.
\subsection{First contact and rejection}\label{sec:probe-def}

Rather than proving directly that tilting $R_N(1)$ under $\prob_N^\lambda$ leaves the bulk arctic boundary undisturbed, we keep $\sigma\sim\prob_N$ untilted and probe it from the south-east corner with an independent random walk of step law $\pi_\lambda$, launched from columns $N-m$ ($m=0,1,2,\dots$). For small $m$ the probe stays strictly south-east of $R_N$, whereas for larger $m$ it collides with $R_N$ and is rejected; the first rejected offset $D_{N,\lambda}$ therefore tracks where the line of slope $v(\lambda)$ first meets $R_N$ (macroscopically near $N-m\approx NF'(\lambda)$).

Now we give the formal definition of our main observable. Fix $N\ge1$ and $\lambda>0$. Under an auxiliary probability measure $\prob_W$, independent of $\sigma\sim\prob_N$, let $\omega_1,\omega_2,\dots$ be i.i.d.\ increments with law $\pi_\lambda$, set $\Sigma_0=0$ and $\Sigma_r=\omega_1+\dots+\omega_r$, and declare each vertex of $\{1,\dots,N\}^2$ independently \emph{open} with probability $\eta=(a/c)^2$.

\begin{defn}\label{def:acc}
For an integer offset $m\ge0$, the \emph{probe} $\Gamma_m$ is the up-right path that enters row $1$ from the south at column $N-m$, travels east in each row $s$ from column $W^{(m)}_{s-1}$ to column $W^{(m)}_s$, where
\begin{equation*}
	W^{(m)}_s=N-m+\Sigma_s,
\end{equation*}
then moves north, and exits through the east boundary in the first row $s_0\in\{1,\dots,N\}$ satisfying $W^{(m)}_{s_0}>N$, provided such a row exists.
We call $\Gamma_m$ \emph{admissible} for $\sigma$ if $N-m\ge1$, such an exit row $s_0\le N$ exists, it shares no edge with $\sigma$, and every vertex it shares with $\sigma$ is a contact---that is, a west-to-north turn of $R_N$ meeting a south-to-east turn of $\Gamma_m$.
We say that $\Gamma_m$ is \emph{accepted} if it is admissible for $\sigma$ and every contact vertex it shares with $\sigma$ is open, and \emph{rejected} otherwise. Finally, we define the \emph{rejection threshold}
\begin{equation}\label{eq:D-def}
	D=D_{N,\lambda}:=\min\bigl\{m\ge0:\Gamma_m\text{ is rejected}\bigr\}.
\end{equation}
Since $\Gamma_m$ visits each vertex at most once, its conditional acceptance probability given $(\sigma,\Sigma)$ is 
\begin{equation}
    \Acc(\Gamma_m,\sigma):=\prob_W(\Gamma_m\text{ is accepted}\mid\sigma,\Sigma)=\begin{cases}
        \eta^{\#\mathrm{contacts}}\quad &\text{if $\Gamma_m$ is admissible},\\
        0 &\text{otherwise}.
    \end{cases}
\end{equation}
\end{defn}

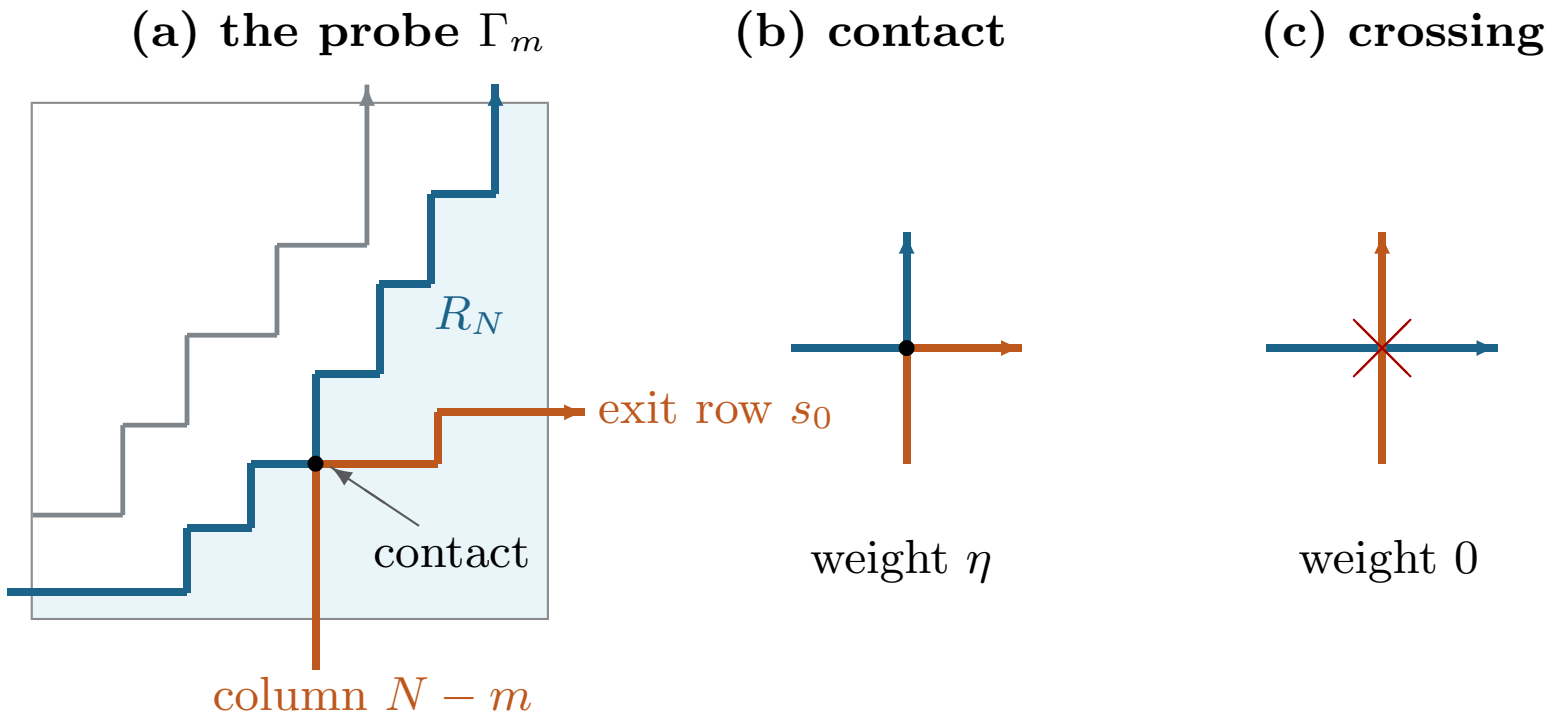
\begin{figure}[!b]
\centering
{\setlength{\unitlength}{0.85cm}%
\begin{picture}(12.6,5.6)(-0.4,-0.8)
  \put(0,0){\textcolor{ProvedFill!65}{\rule{3.4cm}{0.17cm}}}
  \put(1.2,0.2){\textcolor{ProvedFill!65}{\rule{2.38cm}{0.425cm}}}
  \put(1.7,0.7){\textcolor{ProvedFill!65}{\rule{1.955cm}{0.425cm}}}
  \put(2.2,1.2){\textcolor{ProvedFill!65}{\rule{1.53cm}{0.595cm}}}
  \put(2.7,1.9){\textcolor{ProvedFill!65}{\rule{1.105cm}{0.595cm}}}
  \put(3.1,2.6){\textcolor{ProvedFill!65}{\rule{0.765cm}{0.595cm}}}
  \put(3.6,3.3){\textcolor{ProvedFill!65}{\rule{0.34cm}{0.595cm}}}
  \put(0,0){\textcolor{black!45}{\framebox(4,4){}}}
  \linethickness{0.9pt}
  \put(0,0){\textcolor{PathGray}{%
    \put(0,0.8){\line(1,0){0.7}}\put(0.7,0.8){\line(0,1){0.7}}\put(0.7,1.5){\line(1,0){0.5}}\put(1.2,1.5){\line(0,1){0.7}}
    \put(1.2,2.2){\line(1,0){0.7}}\put(1.9,2.2){\line(0,1){0.7}}\put(1.9,2.9){\line(1,0){0.7}}\put(2.6,2.9){\vector(0,1){1.25}}}}
  \linethickness{1.4pt}
  \put(0,0){\textcolor{ProvedBlue}{%
    \put(-0.2,0.2){\line(1,0){1.4}}\put(1.2,0.2){\line(0,1){0.5}}\put(1.2,0.7){\line(1,0){0.5}}\put(1.7,0.7){\line(0,1){0.5}}
    \put(1.7,1.2){\line(1,0){0.5}}\put(2.2,1.2){\line(0,1){0.7}}\put(2.2,1.9){\line(1,0){0.5}}\put(2.7,1.9){\line(0,1){0.7}}
    \put(2.7,2.6){\line(1,0){0.4}}\put(3.1,2.6){\line(0,1){0.7}}\put(3.1,3.3){\line(1,0){0.5}}\put(3.6,3.3){\vector(0,1){0.85}}}}
  \put(0,0){\textcolor{ProbeOrange}{%
    \put(2.2,-0.4){\line(0,1){1.6}}\put(2.2,1.2){\line(1,0){0.95}}\put(3.15,1.2){\line(0,1){0.4}}\put(3.15,1.6){\vector(1,0){1.15}}}}
  \put(2.2,1.2){\circle*{0.12}}
  \put(1.4,-0.72){\small\textcolor{ProbeOrange}{column $N-m$}}
  \put(4.4,1.52){\small\textcolor{ProbeOrange}{exit row $s_0$}}
  \put(3.12,2.25){\small\textcolor{ProvedBlue}{$R_N$}}
  \linethickness{0.5pt}
  \put(3.0,0.72){\textcolor{black!65}{\vector(-3,2){0.68}}}\put(2.65,0.40){\small contact}
  \put(0.75,4.45){\small\textbf{(a) the probe $\Gamma_m$}}
  \put(5.9,2.1){\textcolor{black!25}{\line(1,0){1.8}}}\put(6.8,1.2){\textcolor{black!25}{\line(0,1){1.8}}}
  \linethickness{1.4pt}
  \put(5.9,2.1){\textcolor{ProvedBlue}{\line(1,0){0.9}}}\put(6.8,2.1){\textcolor{ProvedBlue}{\vector(0,1){0.9}}}
  \put(6.8,1.2){\textcolor{ProbeOrange}{\line(0,1){0.9}}}\put(6.8,2.1){\textcolor{ProbeOrange}{\vector(1,0){0.9}}}
  \put(6.8,2.1){\circle*{0.12}}
  \put(6.05,0.35){\small weight $\eta$}
  \put(5.45,4.45){\small\textbf{(b) contact}}
  \put(9.6,2.1){\textcolor{black!25}{\line(1,0){1.8}}}\put(10.5,1.2){\textcolor{black!25}{\line(0,1){1.8}}}
  \linethickness{1.4pt}
  \put(9.6,2.1){\textcolor{ProvedBlue}{\vector(1,0){1.8}}}\put(10.5,1.2){\textcolor{ProbeOrange}{\vector(0,1){1.8}}}
  \linethickness{0.9pt}
  \put(10.28,1.88){\textcolor{red!65!black}{\line(1,1){0.44}}}\put(10.28,2.32){\textcolor{red!65!black}{\line(1,-1){0.44}}}
  \put(9.85,0.35){\small weight $0$}
  \put(9.55,4.45){\small\textbf{(c) crossing}}
\end{picture}}
\caption{(a) The probe $\Gamma_m$ traverses the frozen region south-east of $R_N$. (b) A contact carries weight $\eta$. (c) Crossings and shared edges are forbidden.}
\label{fig:probe}
\end{figure}

Figure~\ref{fig:probe} illustrates an allowed contact and a forbidden crossing. The next proposition shows that the rejection threshold agrees with the first-contact offset $D_0$ up to at most one lattice step.

\begin{prop}\label{prop:threshold}
For every configuration $\sigma$ and every walk trajectory $\Sigma$, set
\begin{equation}\label{eq:Dl}
	D_0=N-\max_{0\le r<N}\bigl\{R_N(r+1)-\Sigma_r\bigr\}
	=\min_{1\le s\le N}\bigl\{N-R_N(s)+\Sigma_{s-1}\bigr\}\in\{0,\dots,N-1\}.
\end{equation}
Then $\Gamma_m$ is admissible with zero contacts for every $0\le m<D_0$, and is inadmissible for every $m>D_0$. Consequently, for all integers $m\ge0$,
\begin{equation}\label{eq:D-acc}
	\{\Gamma_m\text{ is accepted}\}=\{m<D\},\qquad
	\prob_W(D>m\mid\sigma,\Sigma)=\Acc(\Gamma_m,\sigma),
	\qquad\text{and}\qquad D_0\le D\le D_0+1.
\end{equation}
\end{prop}

\begin{proof}
Since $1\le R_N(s)\le N$ and $\Sigma_{s-1}\ge0$, the definition~\eqref{eq:Dl} gives $0\le D_0\le N-1$. Recall that in row $s$, the path $R_N$ travels horizontally from column $R_N(s-1)$ to column $R_N(s)$ (starting from the west boundary when $s=1$) before turning north at column $R_N(s)$, whereas the probe $\Gamma_m$ enters row $s$ from the south at column $W_{s-1}=W^{(m)}_{s-1}$.

Suppose first that $0\le m<D_0$. By~\eqref{eq:Dl}, we have $W_{s-1}>R_N(s)$ for all $1\le s\le N$. In every row, the probe therefore starts strictly to the east of the entire segment of $R_N$ in that row, so it avoids $R_N$ (and hence all other paths) completely. Moreover, $W_{N-1}>R_N(N)=N$ ensures that the probe exits through the east boundary by row $N-1$, while $N-m>R_N(1)\ge1$ guarantees that its entrance column lies inside $\{1,\dots,N\}$. Thus $\Gamma_m$ is admissible with no contacts, and hence is automatically accepted.

Now suppose $D_0<m<N$, and let $s$ be the smallest row index such that $W_{s-1}<R_N(s)$. Before reaching row $s$ the probe has not yet exited the grid, since $W_r\le W_{s-1}<N$ for all $r<s$. If $s=1$, then $\Gamma_m$ enters row $1$ strictly west of the turn column $R_N(1)$ and thus hits the horizontal segment of $R_N$ from below, violating admissibility. If $s>1$, minimality of $s$ gives $R_N(s-1)\le W_{s-2}\le W_{s-1}<R_N(s)$, which means that the vertical edge along which $\Gamma_m$ enters row $s$ either coincides with the north edge of $R_N$ at column $R_N(s-1)$ or hits the horizontal segment of $R_N$ in row $s$ from below; in either case $\Gamma_m$ is inadmissible. Finally, for $m\ge N$ the entrance column $N-m$ is $\le 0$, so $\Gamma_m$ is again inadmissible.

We have thus shown that $\Gamma_m$ is accepted whenever $m<D_0$ and rejected whenever $m>D_0$. By~\eqref{eq:D-def}, it follows immediately that $D=D_0+1$ if $\Gamma_{D_0}$ is accepted and $D=D_0$ otherwise, which yields all three claims in~\eqref{eq:D-acc}.
\end{proof}

Notice that $N-D_0$ measures the maximal horizontal excursion of $R_N$ relative to the probe walk. Centering both paths by the mean slope $v=v(\lambda)$, we can write
\[
 N-D_0=\max_{0\le r<N}\bigl\{(R_N(r+1)-vr)-(\Sigma_r-vr)\bigr\}.
\]
Since the strictly concave function $y\mapsto g(y)-vy$ attains its unique maximum at $y(\lambda)$, where $g'(y)=v$, choosing step law $\pi_\lambda$ naturally focuses the probe on the arctic curve near $(x(\lambda),y(\lambda))$. Meanwhile, the auxiliary open-vertex indicators only affect whether the critical offset $m=D_0$ is accepted, thereby supplying the exact contact weights needed for the partition function identity below.

Because $0\le D\le N$ and $\prob(D>m)=\bbE[\Acc(\Gamma_m,\sigma)]$ by~\eqref{eq:D-acc}, summation by parts yields, for every $k\in\bbR$,
\begin{equation}\label{eq:P-sum}
	\bbE\bigl[e^{-kD_{N,\lambda}}\bigr]=1-(1-e^{-k})\sum_{m=0}^{N-1}e^{-km}\,\bbE\bigl[\Acc(\Gamma_m,\sigma)\bigr].
\end{equation}
\begin{rmk}
    When $k>0$, introducing an independent geometric random variable $G$ with $\prob(G\ge m)=e^{-km}$ ($m\ge0$), one can interpret $\bbE[e^{-kD_{N,\lambda}}]=\prob(G\ge D_{N,\lambda})$ as the rejection probability of the randomly shifted probe $\Gamma_G$; when $k=-q<0$, the quantity $\bbE[e^{qD_{N,\lambda}}]$ is instead a positive exponential moment of $D_{N,\lambda}$.
\end{rmk}

To compare $\bbE[e^{-kD_{N,\lambda}}]$ with the path $R_N$, we use the exponential-family structure of the step laws $(\pi_\lambda)_{\lambda>0}$. By~\eqref{eq:pi}, for every $k>-\lambda$,
\begin{equation}\label{eq:tilt}
	\pi_{\lambda+k}(d)=e^{-kd-\psi(\lambda,k)}\pi_\lambda(d),\qquad
	\bbE_{\pi_\lambda}\bigl[e^{-k\omega}\bigr]=e^{\psi(\lambda,k)},\qquad \psi(\lambda,k):=\Lambda(\lambda+k)-\Lambda(\lambda).
\end{equation}
Differentiating~\eqref{eq:tilt} at $k=0$ confirms that $\omega\sim\pi_\lambda$ has mean $v=v(\lambda)=-\Lambda'(\lambda)$ and variance $\nu=\nu(\lambda)=\Lambda''(\lambda)$, while Taylor's theorem yields
\begin{equation}\label{eq:psi-bounds}
	\psi(\lambda,k)=-vk+\tfrac12\nu k^2+O(k^3),\qquad 0\le kv+\psi(\lambda,k)=\int_0^k(k-z)\,\nu(\lambda+z)\,\rd z\le Ck^2,
\end{equation}
uniformly for $\lambda\in I$ and small $|k|$.

Setting $\Rb(r):=R_N(\min\{r+1,N\})$ for $0\le r\le N$, we have $D_0=N-\max_{0\le r\le N}\{\Rb(r)-\Sigma_r\}$ (since the $r=N$ term never exceeds the $r=N-1$ term). Proposition~\ref{prop:threshold} and~\eqref{eq:tilt} then lead directly to the following comparison bounds.

\begin{lm}\label{lm:compare}
For every configuration $\sigma$, the following inequalities hold:
\begin{enumerate}[(i)]
\item If $k>0$, then $e^{-k}e^{-kD_0}\le e^{-kD_{N,\lambda}}\le e^{-kD_0}$. If $k<0$, then $e^{-kD_0}\le e^{-kD_{N,\lambda}}\le e^{-k}e^{-kD_0}$.
\item If $k>0$, then $\bbE_W[e^{-kD_{N,\lambda}}\mid\sigma]\ge\exp(-k-kN+k\Rb(r)+r\psi(\lambda,k))$ for every $0\le r\le N$.
\end{enumerate}
\end{lm}

\begin{proof}
Part~(i) is immediate from $D_0\le D_{N,\lambda}\le D_0+1$. For part~(ii), using $N-D_0\ge\Rb(r)-\Sigma_r$ together with part~(i) and the moment generating function expression~\eqref{eq:tilt}, we obtain
\[
 \bbE_W\bigl[e^{-kD_{N,\lambda}}\mid\sigma\bigr]
 \ge e^{-k-kN}\bbE_W\bigl[e^{k(\Rb(r)-\Sigma_r)}\bigr]
 =e^{-k-kN+k\Rb(r)+r\psi(\lambda,k)}. \qedhere
\]
\end{proof}

Taking expectations over $\sigma$ in Lemma~\ref{lm:compare}(ii) at $r=s-1$ (where $\Rb(s-1)=R_N(s)$) bounds $\bbE[e^{kR_N(s)}]$ in terms of $\bbE[e^{-kD_{N,\lambda}}]$; applying Markov's inequality $\prob(R_N(s)\ge u)\le e^{-ku}\bbE[e^{kR_N(s)}]$ then gives, for all $k>0$, $1\le s\le N$, and $u\in\bbR$,
\begin{equation}\label{eq:markov}
	\prob\bigl(R_N(s)\ge u\bigr)\le e^{k+\psi(\lambda,k)}\,e^{k(N-u)-s\psi(\lambda,k)}\,\bbE\bigl[e^{-kD_{N,\lambda}}\bigr],
\end{equation}
where the prefactor satisfies $e^{k+\psi(\lambda,k)}=1+O(k)$ uniformly for $\lambda\in I$ as $k\to0$. Thus $\bbE[e^{-kD_{N,\lambda}}]$ directly bounds the upper tail of $R_N(s)$ for $k>0$ (see Section~\ref{sec:ldp}), whereas for $k<0$ the inequality $e^{-kD_0}\le e^{-kD_{N,\lambda}}$ in Lemma~\ref{lm:compare}(i) controls the lower tail of $N-D_0$ and leads to the lower-tail bounds of Section~\ref{sec:tails}.

\subsection{Inhomogeneous partition functions and the Laplace transform identity}\label{sec:spectral}

To evaluate the probe Laplace transform $\bbE[e^{-kD_{N,\lambda}}]$ (and also the boundary moment generating function $h_N(\lambda)$), we need to consider inhomogeneous extensions of the six-vertex model. Up to an overall scaling of $(a,b,c)$, any weights obeying~\eqref{eq:weights} admit the standard spectral parametrizations\footnote{We are using the parameter $\alpha$ instead of $t$ to keep the latter for the time variable in the line ensembles.} (see e.g.,~\cite[\S2.1]{gorin2023}):
\begin{equation}\label{eq:param}
\begin{aligned}
	&\text{AF}: && (a,b,c)=(\sinh(\gamma-\alpha),\sinh(\gamma+\alpha),\sinh 2\gamma), && \gamma>0,\ |\alpha|<\gamma;\\
	&\text{C}: && (a,b,c)=(\gamma-\alpha,\gamma+\alpha,2\gamma), && \gamma>0,\ |\alpha|<\gamma;\\
	&\text{D}: && (a,b,c)=(\sin(\gamma-\alpha),\sin(\gamma+\alpha),\sin 2\gamma), && |\alpha|<\gamma,\ 3\gamma+|\alpha|\le\pi.
\end{aligned}
\end{equation}
The anisotropy parameter takes the values $\Delta=-\cosh2\gamma$, $-1$, and $-\cos2\gamma$ in the three regimes, respectively. In regime~D, the restriction $3\gamma+|\alpha|\le\pi$ is equivalent to $c\ge\max\{a,b\}$ and forces $\gamma\le\pi/3$, whereas in regimes~AF and~C the strict inequality $c>\max\{a,b\}$ holds automatically. Letting $s(u)$ stand for $\sinh u$, $u$, and $\sin u$ in regimes~AF, C, and~D respectively, we set $\ct(u):=s'(u)/s(u)$ and define
\begin{equation*}
	\gamma_\pm=\gamma\pm\alpha,\qquad a(\xi)=s(\gm-\xi),\qquad b(\xi)=s(\gp+\xi),\qquad c=s(2\gamma),
\end{equation*}
so that $a=a(0)$, $b=b(0)$, and $\gp+\gm=2\gamma$. We will use the following two elementary identities for $s$:
\begin{align}
	a(u)\,b(v)-b(u)\,a(v)&=c\,s(v-u),\label{eq:id1}\\
	\ct(u)+\ct(v)&=\frac{s(u+v)}{s(u)s(v)}.\label{eq:id4}
\end{align}

Given complex parameters $\bm\xi=(\xi_1,\dots,\xi_n)\in\bbC^n$ (attached to the rows) and $\bm\zeta=(\zeta_1,\dots,\zeta_n)\in\bbC^n$ (attached to the columns), we assign the site-dependent vertex weights $a(\xi_i+\zeta_j)$, $b(\xi_i+\zeta_j)$, and $c$ to the vertex in column $j$ and row $i$. The corresponding \emph{inhomogeneous $n\times n$ domain-wall partition function} $Z_n(\bm\xi;\bm\zeta)$ is the sum, over all admissible $n\times n$ configurations satisfying the domain-wall boundary conditions of Section~\ref{sec:model}, of the product of these $n^2$ vertex weights. Since $a(\cdot)$ and $b(\cdot)$ are entire, $Z_n(\bm\xi;\bm\zeta)$ is an entire function of $(\bm\xi,\bm\zeta)$. We write $Z_n:=Z_n(\bm 0;\bm 0)$ for the homogeneous partition function, and abbreviate
\[
 Z_n(\xi,\zeta):=Z_n\bigl((\xi,0,\dots,0);(0,\dots,0,\zeta)\bigr)
\]
for the specialization in which only the bottom row (row~$1$) carries parameter $\xi$ and only the rightmost column (column~$n$) carries parameter $\zeta$.

We first consider the partition function $Z_N(\xi,0)$ with a single inhomogeneous row. For $\xi\in[0,\gm)$, one has $a(\xi),b(\xi)>0$. Every configuration in $Z_N(\xi,0)$ with bottom turn $R_N(1)=j$ has $j-1$ straight vertices, one turn, and $N-j$ empty vertices along row~$1$, so its weight differs from the homogeneous weight by $(b(\xi)/b)^{j-1}(a(\xi)/a)^{N-j}$. Setting
\begin{equation}\label{eq:lambda-xi}
	\lambda(\xi)=\log\frac{a\,b(\xi)}{b\,a(\xi)},
\end{equation}
we recover the boundary moment generating function directly as
\begin{equation}\label{eq:one-row}
	\frac{Z_N(\xi,0)}{Z_N}=\frac{b}{b(\xi)}\Bigl(\frac{a(\xi)}{a}\Bigr)^N h_N(\lambda(\xi)).
\end{equation}
Differentiating~\eqref{eq:lambda-xi} and applying~\eqref{eq:id4} gives
\begin{equation}\label{eq:dlambda}
	\frac{\rd\lambda}{\rd\xi}=\ct(\gm-\xi)+\ct(\gp+\xi)=\frac{c}{a(\xi)b(\xi)}=:\sM(\xi)>0 .
\end{equation}
Since $\lambda(0)=0$ and $\lambda(\xi)\to\infty$ as $\xi\uparrow\gm$, the map $\lambda\colon[0,\gm)\to[0,\infty)$ is a strictly increasing analytic bijection, whose inverse we denote by $\rho$. Moreover, \eqref{eq:id1} at $(0,\xi)$ gives $e^\lambda-1=c\,s(\xi)/(b\,a(\xi))$, and at $(0,\gm-\xi)$ gives $b\,s(\xi)+c\,a(\xi)=a\,b(\gm-\xi)$. Substituting into~\eqref{eq:Lambda} yields
\begin{equation*}
	e^{\Lambda(\lambda)}=1+\frac{c\,a(\xi)}{b\,s(\xi)}=\frac{a\,b(\gm-\xi)}{b\,a(\gm-\xi)}.
\end{equation*}
Writing $\xi^*:=\gm-\xi$ for the reflected spectral parameter, this expresses the involution $\Lambda$ as reflection across $\gm/2$ in spectral coordinates:
\begin{equation}\label{eq:dual}
	\rho(\Lambda(\lambda))=\rho(\lambda)^*=\gm-\rho(\lambda).
\end{equation}

Next, we relate the Laplace transform $\bbE[e^{-kD_{N,\lambda}}]$ to a two-parameter inhomogeneous partition function. Fix $\lambda>0$ and $k>-\lambda$ and choose
\begin{equation}\label{eq:xi-zeta}
	\xi=\rho(\lambda+k),\qquad \zeta=\gm-\rho(\lambda)=\rho(\Lambda(\lambda)),\qquad \delta:=\xi+\zeta-\gm=\rho(\lambda+k)-\rho(\lambda),
\end{equation}
so that $\xi,\zeta\in(0,\gm)$. Under the relationship~\eqref{eq:lambda-xi} we have the following expressions for the weight ratios on the bottom row and rightmost column:
\begin{equation}\label{eq:UV}
	U:=\frac{a(\xi)}{b(\xi)}=b_*^{-1}e^{-(\lambda+k)},\qquad V:=\frac{a(\zeta)}{b(\zeta)}=b_*^{-1}e^{-\Lambda(\lambda)}.
\end{equation}
We call the locus $\xi+\zeta=\gm$ (equivalently $\delta=k=0$) the \emph{freezing line}. The identity below is reminiscent of the double (or 2-refined) tangent method of Colomo--Sportiello~\cite[\S6]{colomosportiello2016} and Sportiello~\cite{sportiello2019}; see Remark~\ref{rmk:double-tangent} for a detailed comparison.

\begin{prop}\label{prop:deletion}
For all $N\ge1$, $\lambda>0$, and $k>-\lambda$, with $\xi$ and $\zeta$ defined by~\eqref{eq:xi-zeta}, we have
\begin{equation}\label{eq:deletion}
	\bbE\bigl[e^{-kD_{N,\lambda}}\bigr]=\frac{Z_{N+1}(\xi,\zeta)}{c\,[b(\xi)b(\zeta)]^N Z_N}.
\end{equation}
\end{prop}

\begin{proof}
 It suffices to match the right-hand side of \eqref{eq:deletion} with the right-hand side of \eqref{eq:P-sum}. We expand $Z_{N+1}(\xi,\zeta)$ according to the state of the south-east corner of the $(N+1)\times(N+1)$ grid, viewing it as an $N\times N$ bulk block bordered by row~$1$ (with parameter $\xi$) and column~$N+1$ (with parameter $\zeta$). Because the south and east edges of this corner are empty, the corner is either a turn (with weight $c$) or empty (with weight $a(\xi+\zeta)=-s(\delta)$).

If the south-east corner is a turn, row~$1$ and column~$N+1$ are forced to consist entirely of straight vertices, leaving an arbitrary $N\times N$ domain-wall configuration in the bulk block. This contributes $c\,[b(\xi)b(\zeta)]^N Z_N$---which accounts for the leading $1$ on the right-hand side of~\eqref{eq:P-sum}.

If instead the south-east corner is empty, the outermost path enters row~$1$ from the west, turns north at some column $N-m$ ($0\le m\le N-1$), traverses the $N\times N$ bulk block, and exits into column~$N+1$ at some bulk row $s_0\in\{1,\dots,N\}$. Deleting this outermost path yields a bijection between $(N+1)\times(N+1)$ domain-wall configurations with an empty south-east corner and pairs $(\sigma,\Gamma_m)$, where $\sigma$ is an $N\times N$ domain-wall configuration and $\Gamma_m$ is an admissible probe trajectory truncated at its east exit in row~$s_0$.

Under this bijection, row~$1$ contributes weight $b(\xi)^{N-1-m}c\,a(\xi)^m$, column~$N+1$ contributes weight $a(\zeta)^{s_0-1}c\,b(\zeta)^{N-s_0}$, and the empty corner contributes weight $a(\xi+\zeta)$. Multiplying the three contributions and dividing by $c\,[b(\xi)b(\zeta)]^N$ gives $\frac{c\,a(\xi+\zeta)}{b(\xi)b(\zeta)}\,U^m V^{s_0-1}$. We first express the prefactor $\frac{c\,a(\xi+\zeta)}{b(\xi)b(\zeta)}$ using $\lambda,k$. Applying~\eqref{eq:id1} at $(0,\zeta)$ gives 
\[
\frac{c\,s(\zeta)}{a\,b(\zeta)}=1-\frac{b\,a(\zeta)}{a\,b(\zeta)}=1-e^{-\Lambda(\lambda)}.
\]
Setting $\xi_0:=\rho(\lambda)$ (so $\zeta=\xi_0^*=\gm-\xi_0$, $a(\xi_0)=s(\zeta)$, and $\delta=\xi-\xi_0$), applying~\eqref{eq:id1} one more time at $(\xi_0,\xi)$ together with $\frac{a(\xi)/b(\xi)}{a(\xi_0)/b(\xi_0)}=e^{-k}$ yields
\[
 \frac{c\,a(\xi+\zeta)}{b(\xi)b(\zeta)}
 =-\frac{c\,s(\xi-\xi_0)}{b(\xi)b(\zeta)}
 =-\frac{a(\xi_0)b(\xi)-b(\xi_0)a(\xi)}{b(\xi)b(\zeta)}
 =-\frac{s(\zeta)}{b(\zeta)}\bigl(1-e^{-k}\bigr)
 =-\frac{(1-e^{-\Lambda(\lambda)})(1-e^{-k})}{c_*}.
\]

Inside the $N\times N$ bulk block, adjoining $\Gamma_m$ multiplies the weight of $\sigma$ by its isolated path weight $w_*(\Gamma_m)=b_*^{\#\text{straight}}c_*^{\#\text{turns}}$ times $\eta^{\#\text{contacts}}=\Acc(\Gamma_m,\sigma)$. Dividing by $c\,[b(\xi)b(\zeta)]^N Z_N$ and summing over all configurations therefore implies
\begin{equation}\label{eq:deletion-sum}
	\frac{Z_{N+1}(\xi,\zeta)}{c[b(\xi)b(\zeta)]^NZ_N}=1-(1-e^{-k})\sum_{m=0}^{N-1}\bbE_N\sum_{\Gamma_m}\frac{1-e^{-\Lambda(\lambda)}}{c_*}\,U^m V^{s_0-1}w_*(\Gamma_m)\Acc(\Gamma_m,\sigma).
\end{equation}

Finally, we express the inner sum in~\eqref{eq:deletion-sum} using the free walk law $\prob_W$. Consider a trajectory $\Gamma_m$ entering at column $W_0:=N-m$ and exiting in row~$s_0$. Let $N-m\le W_1\le\dots\le W_{s_0-1}\le N$ be the columns of its north edges in rows $1,\dots,s_0-1$, and define the horizontal displacements $d_r:=W_r-W_{r-1}$ for $1\le r<s_0$ and $d_{s_0}:=N-W_{s_0-1}\ge0$, so that $d_1+\dots+d_{s_0}=N-W_0=m$.

Across rows $1,\dots,s_0-1$ the free path weight is $\prod_{r=1}^{s_0-1}w(d_r)$, while in the exit row~$s_0$ the path makes a single turn and traverses $d_{s_0}$ straight horizontal vertices, giving
\begin{equation*}
	w_*(\Gamma_m)=c_*b_*^{d_{s_0}}\prod_{r=1}^{s_0-1}w(d_r).
\end{equation*}
By~\eqref{eq:pi} and~\eqref{eq:UV}, each interior row factor converts to a $\pi_\lambda$-probability, while summing the geometric tail of $\pi_\lambda$ via~\eqref{eq:Lambda-involution} gives
\begin{equation*}
	\prob_W(\omega_{s_0}>d_{s_0})
	=e^{-\Lambda(\lambda)}\frac{c^2}{b^2}\sum_{d>d_{s_0}}e^{-\lambda d}
	=(1-e^{-\Lambda(\lambda)})e^{-\lambda d_{s_0}}.
\end{equation*}
Together, these yield the two conversions
\begin{equation*}
	V\,w(d_r)=(b_*e^\lambda)^{d_r}\pi_\lambda(d_r)\quad (1\le r<s_0),
	\qquad
	(1-e^{-\Lambda(\lambda)})b_*^{d_{s_0}}=(b_*e^\lambda)^{d_{s_0}}\prob_W(\omega_{s_0}>d_{s_0}).
\end{equation*}
Since $d_1+\dots+d_{s_0}=m$ and $U\,b_*e^\lambda=e^{-k}$ by~\eqref{eq:UV}, substituting these into the summand of~\eqref{eq:deletion-sum} gives
\begin{align*}
 \frac{1-e^{-\Lambda(\lambda)}}{c_*}\,U^m V^{s_0-1}w_*(\Gamma_m)
 &=U^m\bigl(1-e^{-\Lambda(\lambda)}\bigr)b_*^{d_{s_0}}\prod_{r=1}^{s_0-1}\bigl(V\,w(d_r)\bigr)\\
 &=e^{-km}\,\prob_W\bigl(\omega_r=d_r\text{ for }1\le r<s_0,\ \omega_{s_0}>d_{s_0}\bigr).
\end{align*}

The probability on the right-hand side above is precisely that of the event that the probe walk $(N-m+\Sigma_r)_{r\ge0}$ traces $\Gamma_m$ up to its east exit in row~$s_0$. Since these events are disjoint over distinct truncated trajectories and $\Acc=0$ whenever the walk fails to exit by row~$N$, summing over $\Gamma_m$ yields $e^{-km}\bbE_W[\Acc(\Gamma_m,\sigma)\mid\sigma]$. Taking expectations over $\sigma$ turns the $m$-th term of~\eqref{eq:deletion-sum} into $e^{-km}\bbE[\Acc(\Gamma_m,\sigma)]$, which matches~\eqref{eq:P-sum}.
\end{proof}

\begin{rmk}\label{rmk:double-tangent}
The ratio in~\eqref{eq:deletion} is closely related to the generating function for the two boundary turn positions on adjacent sides of the square. Colomo--Sportiello~\cite[\S6]{colomosportiello2016} describe the use of this two-point boundary correlation in the doubly refined tangent method. For repulsive path interactions, Sportiello~\cite{sportiello2019} gives a criterion for identifying an arctic arc from a sharp transition in the normalized doubly refined boundary counts (see also~\cite{debinruelle2021,ruelle2022}).

Proposition~\ref{prop:deletion} gives the ratio a probabilistic interpretation at finite $N$. Deleting the outermost path expresses it as $\bbE[e^{-kD_{N,\lambda}}]$, where $D_{N,\lambda}$ is the rejection threshold of an independent walk probing an untilted $N\times N$ configuration. Here $\lambda$ determines the mean slope of the walk, and $k$ is the Laplace variable. The ratio is strictly positive for every $k>-\lambda$, including $k>0$, where the empty south-east corner has negative weight. Since $D_0\le D_{N,\lambda}\le D_0+1$, estimates of this transform control the first-contact offset both for fixed $k>0$ in the upper-tail large-deviation analysis and for $|k|\asymp N^{-1/3}$ in the fluctuation analysis.
\end{rmk}

\clearpage
\section{Asymptotics of the partition function ratios through orthogonal polynomials}
\label{sec:asymptotics}

In this section, we use the Izergin--Korepin determinant formula to rewrite both the boundary moment generating function $h_N(\lambda)$ and the probe Laplace transform $\bbE[e^{-kD_{N,\lambda}}]$ in terms of orthogonal polynomials for an explicit measure $\mu$. Adapting the comparison method introduced by Bleher and Liechty in the ferroelectric phase~\cite{bleherliechty2009ferro}, we compare $\mu$ with an exactly solvable reference measure $\mu^{\mathrm{ref}}$. This yields the explicit boundary free energy $F(\lambda)$ together with sharp asymptotics for the probe transform.

\subsection{The Izergin--Korepin determinant and orthogonal polynomials}\label{sec:IK}

Our starting point is the Izergin--Korepin determinant formula~\cite{izergin1987,kuperberg1996} for the inhomogeneous domain-wall partition function:
\begin{equation}\label{eq:IK}
	Z_n(\bm\xi;\bm\zeta)=\frac{\prod_{i,j=1}^na(\xi_i+\zeta_j)\,b(\xi_i+\zeta_j)}{\prod_{1\le i<j\le n}s(\xi_j-\xi_i)\,s(\zeta_j-\zeta_i)}\det\bigl[\sM(\xi_i+\zeta_j)\bigr]_{i,j=1}^n,\qquad \sM(z):=\frac{c}{a(z)b(z)}.
\end{equation}
On the vertical strip $-\gp<\Re z<\gm$, the kernel $\sM(z)$ admits a Laplace transform representation with respect to a positive measure $\mu$. Specifically, define the base measure $m$ and density $w$ by
\begin{equation}\label{eq:mu}
	\rd m(x)=\begin{cases}\rd x&\text{(D, C)},\\ 2\sum_{j\in\bbZ}\delta_{2j}(\rd x)&\text{(AF)},\end{cases}\qquad
	w(x)=\begin{cases}e^{\alpha x}\dfrac{\sinh((\pi-2\gamma)x/2)}{\sinh(\pi x/2)}&\text{(D)},\\[2mm] e^{\alpha x-\gamma|x|}&\text{(C, AF)},\end{cases}
\end{equation}
and set $\rd\mu=w\,\rd m$. Then, for all $z$ in the strip $-\gp<\Re z<\gm$,
\begin{equation}\label{eq:laplace}
	\int e^{zx}\,\rd\mu(x)=\ct(\gm-z)+\ct(\gp+z)=\sM(z).
\end{equation}
Indeed, in regime~C both sides are simply $(\gm-z)^{-1}+(\gp+z)^{-1}$, while in regime~AF~\eqref{eq:laplace} follows immediately from the geometric series expansion $\coth u=1+2\sum_{j\ge1}e^{-2ju}$. In regime~D, we apply the standard integral
\[
 \int_\bbR e^{px}\,\frac{\sinh(Ax)}{\sinh(Bx)}\,\rd x
 =\frac{\pi}{B}\,\frac{\sin(\pi A/B)}{\cos(\pi A/B)+\cos(\pi p/B)}
 \qquad(|\Re p|+|A|<B)
\]
with $p=z+\alpha$, $A=\frac{\pi}{2}-\gamma$, and $B=\frac\pi2$, together with the trigonometric identity $\sin(\gm-u)\sin(\gp+u)=\frac12(\cos(2\alpha+2u)-\cos2\gamma)$. In all three regimes, the weight $w$ is strictly positive and decays exponentially with rate $e^{\alpha x-\gamma|x|}$.

Let $(P_j)_{j\ge0}$ be the monic orthogonal polynomials for $\mu$, with squared $L^2(\mu)$-norms $\mathfrak h_j=\int P_j^2\,\rd\mu$, and let $L_j(z)=\int e^{zx}P_j(x)\,\rd\mu(x)$ denote their Laplace transforms on $-\gp<\Re z<\gm$. For each $n\ge1$, the \emph{Christoffel--Darboux kernel} for polynomials of degree strictly less than $n$ in $L^2(\mu)$ is
\begin{equation}\label{eq:CD}
 K_n(x,y):=\sum_{j=0}^{n-1}\frac{P_j(x)P_j(y)}{\mathfrak h_j}
 =\sum_{i,j=0}^{n-1}x^i(G_n^{-1})_{ij}y^j,
\end{equation}
where $G_n=\bigl[\int x^{i+j}\,\rd\mu\bigr]_{0\le i,j<n}$ is the $n\times n$ Hankel moment matrix of $\mu$. For any function $f$ satisfying $\int|x|^j|f(x)|\,\rd\mu(x)<\infty$ for all $j\ge0$, the integral operator $f\mapsto\int K_n(\cdot,y)f(y)\,\rd\mu(y)$ projects $f$ onto polynomials of degree less than $n$ by matching its first $n$ moments (orthogonally if $f\in L^2(\mu)$), and we denote the remainder by
\begin{equation}\label{eq:En-def}
 \Ee_n f(x):=f(x)-\int K_n(x,y)f(y)\,\rd\mu(y)
 =f(x)-\sum_{j=0}^{n-1}\frac{\int fP_j\,\rd\mu}{\mathfrak h_j}P_j(x),
\end{equation}
with $\Ee_0 f:=f$. In particular, $\Ee_n(x^n)=P_n$. Writing $e_z(x):=e^{zx}$, for $-\gp<\Re\xi,\Re\zeta<\gm$ we define the double Laplace transform $\sS_n(\xi,\zeta)$ of $K_n$ and the associated complement double Laplace kernel $\sE_n(\xi,\zeta)$ by
\begin{equation}\label{eq:KN}
	\sS_n(\xi,\zeta):=\iint e^{\xi x+\zeta y}K_n(x,y)\,\rd\mu(x)\rd\mu(y)=\sum_{j=0}^{n-1}\frac{L_j(\xi)L_j(\zeta)}{\mathfrak h_j},\qquad
	\sE_n(\xi,\zeta):=\sM(\xi+\zeta)-\sS_n(\xi,\zeta),
\end{equation}
with $\sS_0:=0$ and $\sE_0(\xi,\zeta):=\sM(\xi+\zeta)$. Whenever $-\gp<\Re(\xi+\zeta)<\gm$, \eqref{eq:laplace} and orthogonality of $\Ee_n e_\xi$ to polynomials of degree less than $n$ give
\begin{equation}\label{eq:KN-rem}
 \sE_n(\xi,\zeta)
 =\int(\Ee_n e_\xi)(x)\,e_\zeta(x)\,\rd\mu(x)
 =\int(\Ee_n e_\xi)(x)\,(\Ee_n e_\zeta)(x)\,\rd\mu(x).
\end{equation}
Outside the strip $-\gp<\Re(\xi+\zeta)<\gm$, we use the right-hand side of~\eqref{eq:KN} to continue $\sE_n$ meromorphically to all $-\gp<\Re\xi,\Re\zeta<\gm$ (note that $\sM(z)=c/(a(z)b(z))$ is meromorphic on $\bbC$ and $\sS_n(\xi,\zeta)$ is analytic for all $-\gp<\Re\xi,\Re\zeta<\gm$). In particular, on $(0,\gm)^2$ it extends meromorphically across the freezing line $\xi+\zeta=\gm$ with a simple pole coming from $\sM(\xi+\zeta)$.

Notice that~\eqref{eq:CD}--\eqref{eq:KN-rem} depend only on $\mu$ being a positive measure on $\bbR$ with infinite support whose Laplace transform $\sM(z)=\int e^{zx}\,\rd\mu(x)$ converges on an open vertical strip containing $0$. Both the Izergin--Korepin ratio $Z_{N+1}(\xi,\zeta)/Z_N$ below and the reference formulas in Section~\ref{sec:reference} follow from the next general lemma, stated in the same notation for any such measure.

\begin{lm}\label{lm:confluent-schur}
Let $\mu$ be any positive measure on $\bbR$ with infinite support whose Laplace transform $\sM(z):=\int e^{zx}\,\rd\mu(x)$ converges on an open vertical strip containing $0$, and let $P_j,\mathfrak h_j,L_j,\sE_n$ be defined by~\eqref{eq:CD}--\eqref{eq:KN}.
\begin{enumerate}[(i)]
\item For every $n\ge1$ and all $u,v$ such that $u$, $v$, and $u+v$ lie in the strip of convergence of $\sM$, writing $(u_0,\dots,u_n)=(u,\epsilon_1,\dots,\epsilon_n)$ and $(v_0,\dots,v_n)=(v,\epsilon'_1,\dots,\epsilon'_n)$, we have
\begin{equation}\label{eq:confluent-schur}
	\lim_{\bm\epsilon,\bm\epsilon'\to\bm0}
	\frac{\det\bigl[\sM(u_i+v_j)\bigr]_{i,j=0}^n}{\det\bigl[\sM(\epsilon_i+\epsilon'_j)\bigr]_{i,j=1}^n}
	=\sE_n(u,v),
\end{equation}
where the limit is taken along tuples with distinct entries $\epsilon_1,\dots,\epsilon_n$ and distinct entries $\epsilon'_1,\dots,\epsilon'_n$.
\item For every $n\ge0$,
\begin{equation}\label{eq:En-origin}
	\sE_n(u,v)=\frac{v^n}{n!}\,L_n(u)+O(v^{n+1})\quad \text{as }v\to 0,\qquad
	L_n(u)=\frac{u^n}{n!}\,\mathfrak h_n+O(u^{n+1})\quad \text{as }u\to0,
\end{equation}
where the first expansion holds for every $u$ in the strip of convergence of $\sM$.
\end{enumerate}
\end{lm}

\begin{proof}
For~(i), set $V(\bm\epsilon):=\prod_{1\le i<j\le n}(\epsilon_j-\epsilon_i)$. For any functions $f_1,\dots,f_n$ analytic near~$0$ and distinct $\epsilon_1,\dots,\epsilon_n$ near~$0$, successively forming divided differences along the rows yields
\[
 \frac{\det\bigl[f_j(\epsilon_i)\bigr]_{i,j=1}^n}{V(\bm\epsilon)}
 =\det\bigl[f_j[\epsilon_1,\dots,\epsilon_i]\bigr]_{i,j=1}^n,
\]
where each divided difference admits the Cauchy integral representation~\cite[\S9]{deboor2005}
\[
 f[\epsilon_1,\dots,\epsilon_i]
 =\frac{1}{2\pi\mathrm{i}}\oint_{\mathcal C}\frac{f(z)}{\prod_{k=1}^i(z-\epsilon_k)}\,\rd z
 \xrightarrow{\bm\epsilon\to\bm0}
 \frac{1}{2\pi\mathrm{i}}\oint_{\mathcal C}\frac{f(z)}{z^i}\,\rd z
 =\frac{f^{(i-1)}(0)}{(i-1)!}
\]
along a small positively oriented circle $\mathcal C$ around~$0$ enclosing $\epsilon_1,\dots,\epsilon_n$. Applying this identity to both the rows $\bm\epsilon$ and the columns $\bm\epsilon'$ of $[\sM(\epsilon_i+\epsilon'_j)]_{i,j=1}^n$ gives
\[
 \lim_{\bm\epsilon,\bm\epsilon'\to\bm0}
 \frac{\det\bigl[\sM(\epsilon_i+\epsilon'_j)\bigr]_{i,j=1}^n}{V(\bm\epsilon)V(\bm\epsilon')}
 =\det\Bigl[\frac{\sM^{(i+j)}(0)}{i!\,j!}\Bigr]_{i,j=0}^{n-1}
 =\frac{\det G_n}{\prod_{j=0}^{n-1}(j!)^2}>0,
\]
where $\det G_n>0$ because $G_n$ is the Gram matrix of $1,x,\dots,x^{n-1}$ in $L^2(\mu)$ and $\mu$ has infinite support. Applying the same row and column operations to the last $n$ rows and columns of $[\sM(u_i+v_j)]_{i,j=0}^n$ gives
\[
 \lim_{\bm\epsilon,\bm\epsilon'\to\bm0}
 \frac{\det\bigl[\sM(u_i+v_j)\bigr]_{i,j=0}^n}{V(\bm\epsilon)V(\bm\epsilon')}
 =\frac{1}{\prod_{j=0}^{n-1}(j!)^2}
 \det\begin{pmatrix}\sM(u+v) & \mathbf r_n(u)^{\mathsf T}\\ \mathbf r_n(v) & G_n\end{pmatrix},
\]
where $\mathbf r_n(z):=(\sM^{(i)}(z))_{0\le i<n}=(\int x^ie^{zx}\,\rd\mu)_{0\le i<n}$. Taking the ratio of the two limits and applying the Schur complement formula together with~\eqref{eq:CD} and~\eqref{eq:KN} gives
\[
\sM(u+v)-\mathbf r_n(u)^{\mathsf T}G_n^{-1}\mathbf r_n(v)=\sM(u+v)-\sS_n(u,v)=\sE_n(u,v).
\]

For~(ii), fix $u$ in the open strip of convergence of $\sM$. For $|v|$ small enough that $u+v$ also lies in this strip, \eqref{eq:KN-rem} gives $\sE_n(u,v)=\int(\Ee_n e_u)(x)\,e^{vx}\,\rd\mu(x)$. Differentiating under the integral sign at $v=0$ yields $\partial_v^k\sE_n(u,0)=\int(\Ee_n e_u)(x)\,x^k\,\rd\mu(x)$, which vanishes for $0\le k<n$ by orthogonality of $\Ee_n e_u$ to polynomials of degree $<n$. For $k=n$, since $x^n-P_n(x)$ has degree $<n$ and $P_n$ is orthogonal to polynomials of degree $<n$, we obtain $\partial_v^n\sE_n(u,0)=\int(\Ee_n e_u)P_n\,\rd\mu=\int e_u P_n\,\rd\mu=L_n(u)$, proving the first expansion in~\eqref{eq:En-origin}. Expanding $L_n(u)=\int e^{ux}P_n(x)\,\rd\mu(x)$ at $u=0$ in the same way gives $L_n^{(k)}(0)=\int x^k P_n\,\rd\mu=0$ for $0\le k<n$ and $L_n^{(n)}(0)=\int x^n P_n\,\rd\mu=\mathfrak h_n$.
\end{proof}

Applying Lemma~\ref{lm:confluent-schur} to the Izergin--Korepin determinant~\eqref{eq:IK} (cf.\ the framed Hankel determinant identity of Gharakhloo and Liechty~\cite[(4.14)]{gharakhloo2024}) yields the following representation for the probe Laplace transform.

\begin{lm}\label{lm:schur}
For all $N\ge1$ and $\xi,\zeta\in(0,\gm)$ (and also for $N=0$ with $Z_0:=1$),
\begin{equation}\label{eq:schur}
	\frac{Z_{N+1}(\xi,\zeta)}{Z_N}=\Bigl(\frac{a(\xi)b(\xi)a(\zeta)b(\zeta)}{s(\xi)s(\zeta)}\Bigr)^N\Bigl[c-a(\xi+\zeta)b(\xi+\zeta)\,\sS_N(\xi,\zeta)\Bigr].
\end{equation}
Setting $\delta=\xi+\zeta-\gm$ and $d(\delta):=-1/\sM(\xi+\zeta)=s(\delta)s(2\gamma+\delta)/c=\delta+O(\delta^2)$, Proposition~\ref{prop:deletion} says
\begin{equation}\label{eq:EP-kernel}
	\bbE\bigl[e^{-kD_{N,\lambda}}\bigr]=\Bigl(\frac{a(\xi)a(\zeta)}{s(\xi)s(\zeta)}\Bigr)^N\bigl[1+d(\delta)\sS_N(\xi,\zeta)\bigr]=-d(\delta)\Bigl(\frac{a(\xi)a(\zeta)}{s(\xi)s(\zeta)}\Bigr)^N\sE_N(\xi,\zeta).
\end{equation}
Note that the right-hand side above is analytic at $\delta=0$ since the zero of $d(\delta)$ and the pole of $\sE_N(\xi,\zeta)$ cancel.
\end{lm}

\begin{proof}
For $N=0$, \eqref{eq:schur} holds immediately since $Z_1(\xi,\zeta)=c$ and $\sS_0=0$. For $N\ge1$, by symmetry of~\eqref{eq:IK} in $\bm\zeta$, apply~\eqref{eq:IK} at size $N+1$ with row parameters $(u_0,\dots,u_N)=(\xi,\epsilon_1,\dots,\epsilon_N)$ and column parameters $(v_0,\dots,v_N)=(\zeta,\epsilon'_1,\dots,\epsilon'_N)$ (with distinct $\epsilon_i$ and distinct $\epsilon'_j$ near $0$) and divide by~\eqref{eq:IK} at size $N$ with $(\epsilon_1,\dots,\epsilon_N)$ and $(\epsilon'_1,\dots,\epsilon'_N)$. All interior factors cancel, leaving
\[
 \frac{Z_{N+1}(\xi,\bm\epsilon;\,\zeta,\bm\epsilon')}{Z_N(\bm\epsilon;\,\bm\epsilon')}
 =a(\xi+\zeta)b(\xi+\zeta)
 \prod_{j=1}^N\frac{a(\xi+\epsilon'_j)b(\xi+\epsilon'_j)a(\epsilon_j+\zeta)b(\epsilon_j+\zeta)}{s(\epsilon_j-\xi)s(\epsilon'_j-\zeta)}\,
 \frac{\det\bigl[\sM(u_i+v_j)\bigr]_{i,j=0}^N}{\det\bigl[\sM(\epsilon_i+\epsilon'_j)\bigr]_{i,j=1}^N}.
\]
Letting $\bm\epsilon,\bm\epsilon'\to\bm0$ for $\xi,\zeta\in(0,\gm)$ with $\xi+\zeta<\gm$ (using $s(-\xi)s(-\zeta)=s(\xi)s(\zeta)$) and invoking Lemma~\ref{lm:confluent-schur}(i) for $\mu$ gives
\begin{align*}
 \frac{Z_{N+1}(\xi,\zeta)}{Z_N}
 &=\Bigl(\frac{a(\xi)b(\xi)a(\zeta)b(\zeta)}{s(\xi)s(\zeta)}\Bigr)^N a(\xi+\zeta)b(\xi+\zeta)\,\sE_N(\xi,\zeta)\\
 &=\Bigl(\frac{a(\xi)b(\xi)a(\zeta)b(\zeta)}{s(\xi)s(\zeta)}\Bigr)^N\Bigl[c-a(\xi+\zeta)b(\xi+\zeta)\,\sS_N(\xi,\zeta)\Bigr].
\end{align*}
Since both sides of~\eqref{eq:schur} are analytic on $(0,\gm)^2$, analytic continuation extends~\eqref{eq:schur} to all $\xi,\zeta\in(0,\gm)$. Finally, dividing by $c\,[b(\xi)b(\zeta)]^N$ and substituting $a(\xi+\zeta)=-s(\delta)$, $b(\xi+\zeta)=s(2\gamma+\delta)$, and $\sM(\xi+\zeta)=-1/d(\delta)$ yields~\eqref{eq:EP-kernel}.
\end{proof}

Taking $\zeta\downarrow0$ in~\eqref{eq:schur} also yields the boundary moment generating function $h_N(\lambda)$ (cf.\ Colomo and Pronko~\cite[(A.8)--(A.12)]{colomo2009}). Indeed, replacing $N$ by $N-1\ge0$ in~\eqref{eq:schur}, rewriting the bracket as $a(\xi+\zeta)b(\xi+\zeta)\,\sE_{N-1}(\xi,\zeta)$, and letting $\zeta\downarrow0$ via Lemma~\ref{lm:confluent-schur}(ii) and $s(\zeta)=\zeta+O(\zeta^3)$ gives
\[
 \frac{Z_N(\xi,0)}{Z_{N-1}}
 =\frac{[a(\xi)b(\xi)]^N(ab)^{N-1}}{s(\xi)^{N-1}(N-1)!}\,L_{N-1}(\xi).
\]
Letting $\xi\downarrow0$ and applying Lemma~\ref{lm:confluent-schur}(ii) once more yields $Z_N/Z_{N-1}=(ab)^{2N-1}\mathfrak h_{N-1}/((N-1)!)^2$. Dividing the two identities and comparing with~\eqref{eq:one-row} produces
\begin{equation}\label{eq:hN}
	h_N(\lambda)=\frac{(N-1)!}{\mathfrak h_{N-1}}\Bigl(\frac{b(\xi)}{b}\Bigr)^{N+1}s(\xi)^{-(N-1)}L_{N-1}(\xi),\qquad \xi=\rho(\lambda).
\end{equation}

\subsection{The reference measure}\label{sec:reference}

To extract the large-$N$ asymptotics of $\mathfrak h_n$, $L_n$, and $\sE_N$, we compare $\mu$ with the explicitly solvable reference measure $\rd\mu^{\mathrm{ref}}=w^{\mathrm{ref}}\,\rd m$, where
\begin{equation}\label{eq:wref}
	w^{\mathrm{ref}}(x)=\frac{e^{\alpha x}}{2\cosh(\gamma x)}.
\end{equation}
In regimes~D and~C, where $\rd m(x)=\rd x$, the measure $\mu^{\mathrm{ref}}$ is a rescaled free-fermion measure: along the free-fermion line $\gamma=\frac\pi4$ ($\Delta=0$) in regime~D it coincides identically with $\mu$, and for general $\gamma$ the change of variable $y=\frac{4\gamma}{\pi}x$ turns $\rd\mu^{\mathrm{ref}}(x)$ into $\frac{\pi}{4\gamma}$ times the free-fermion measure with $\tilde\alpha=\frac{\pi\alpha}{4\gamma}\in(-\frac\pi4,\frac\pi4)$. The orthogonal polynomials associated with the reference measure are classical: in regimes~D and~C they are rescaled Meixner--Pollaczek polynomials~\cite[\S18.19]{dlmf}, whereas in regime~AF they are related to the elliptic Stieltjes--Carlitz polynomials~\cite{zhedanov2014}.

Comparing~\eqref{eq:wref} with~\eqref{eq:mu}, we find that
\begin{equation}\label{eq:ratio}
	\frac{w(x)}{w^{\mathrm{ref}}(x)}-1=\begin{cases}\dfrac{\sinh((\pi/2-2\gamma)x)}{\sinh(\pi x/2)}&\text{(D)},\\[2mm] e^{-2\gamma|x|}&\text{(C, AF)}.\end{cases}
\end{equation}
As the next lemma shows, our standing weight condition~\eqref{eq:weights} ensures not only that $w$ and $w^{\mathrm{ref}}$ are comparable, but also that their difference decays at least as fast as $(w^{\mathrm{ref}})^2$.

\begin{lm}\label{lm:quadratic}
There exists a constant $C\ge1$ (in fact, $C=2$ suffices) such that, on the support of $m$,
\begin{equation*}
	C^{-1}w^{\mathrm{ref}}\le w\le Cw^{\mathrm{ref}},\qquad |w-w^{\mathrm{ref}}|\le C\,(w^{\mathrm{ref}})^2,\qquad |w-w^{\mathrm{ref}}|\le C\,w .
\end{equation*}
\end{lm}
\begin{proof}
We verify all three bounds with $C=2$. Set $\beta_0:=\min\{2\gamma,\pi-2\gamma\}$ in regime~D and $\beta_0:=2\gamma$ in regimes~C and~AF. We first claim that for all $x\in\bbR$,
\begin{equation}\label{eq:ratio-bounds}
	\frac{2}{3}\le\frac{w(x)}{w^{\mathrm{ref}}(x)}\le 2
	\qquad\text{and}\qquad
	\Bigl|\frac{w(x)}{w^{\mathrm{ref}}(x)}-1\Bigr|\le e^{-\beta_0|x|}.
\end{equation}
In regimes~C and~AF, \eqref{eq:ratio} gives $w(x)/w^{\mathrm{ref}}(x)-1=e^{-2\gamma|x|}\in(0,1]$, so~\eqref{eq:ratio-bounds} holds immediately. In regime~D, the constraint $3\gamma+|\alpha|\le\pi$ implies $0<\gamma\le\pi/3$. Writing $u:=\frac\pi2|x|\ge0$ and $\theta:=|1-\frac{4\gamma}{\pi}|\in[0,1)$, we have
\[
 \Bigl|\frac{w(x)}{w^{\mathrm{ref}}(x)}-1\Bigr|
 =\frac{\sinh(\theta u)}{\sinh u}
 =e^{-(1-\theta)u}\,\frac{1-e^{-2\theta u}}{1-e^{-2u}}
 \le e^{-(1-\theta)u}=e^{-\beta_0|x|}
\]
for $u>0$, and the bound extends to $u=0$ by continuity. Moreover, $w/w^{\mathrm{ref}}\ge1$ when $\gamma\le\pi/4$, whereas for $\pi/4<\gamma\le\pi/3$ we have $\theta=\frac{4\gamma}{\pi}-1\le\frac13$ and convexity of $\sinh$ on $[0,\infty)$ yields $\sinh(\theta u)\le\theta\sinh u$, so $w/w^{\mathrm{ref}}\ge1-\theta\ge\frac23$. Combined with $|w/w^{\mathrm{ref}}-1|\le1$, this establishes~\eqref{eq:ratio-bounds} in all three regimes.
From~\eqref{eq:ratio-bounds} we immediately obtain $\frac12w^{\mathrm{ref}}\le w\le2w^{\mathrm{ref}}$ as well as $|w-w^{\mathrm{ref}}|\le w^{\mathrm{ref}}\le2w$. Finally, the parameter constraints $|\alpha|<\gamma$ and (in regime~D) $3\gamma+|\alpha|\le\pi$ imply $\beta_0\ge\gamma+|\alpha|$. Since $w^{\mathrm{ref}}(x)=\frac{e^{\alpha x}}{2\cosh(\gamma x)}\ge\frac12e^{-(\gamma+|\alpha|)|x|}$, the second estimate in~\eqref{eq:ratio-bounds} gives
\[
 |w(x)-w^{\mathrm{ref}}(x)|\le w^{\mathrm{ref}}(x)\,e^{-\beta_0|x|}
 \le w^{\mathrm{ref}}(x)\,e^{-(\gamma+|\alpha|)|x|}
 \le 2\,w^{\mathrm{ref}}(x)^2. \qedhere
\]
\end{proof}

Notice an important consequence of the quadratic bound $|w-w^{\mathrm{ref}}|\le C(w^{\mathrm{ref}})^2$: the Laplace transform of $(w-w^{\mathrm{ref}})\,\rd m$ converges analytically on the doubled strip $-2\gp<\Re z<2\gm$. This enlarged analyticity strip will allow our kernel comparison to pass smoothly across the freezing line $\xi+\zeta=\gm$.

We now solve the orthogonal polynomial system for $\mu^{\mathrm{ref}}$ explicitly, starting from its Laplace transform $\sK_0(z):=\int e^{zx}\,\rd\mu^{\mathrm{ref}}(x)$ on the strip $-\gp<\Re z<\gm$. Set $\kappa:=\pi/(2\gamma)$. In regimes~D and~C, where $\rd m(x)=\rd x$, Euler's beta integral expresses $\sK_0$ in terms of the trigonometric function $\sH(z):=\sin(\kappa z)/\kappa$. In regime~AF, restricting $w^{\mathrm{ref}}$ to the discrete lattice $2\bbZ$ replaces $\sin(\kappa z)$ by its elliptic counterpart: let $\vartheta_1$ and $\vartheta_4$ denote the Jacobi theta functions of nome $\mathfrak q=e^{-\pi\kappa}$ (see~\cite[\S20.2]{dlmf}),
\[
 \vartheta_1(u):=2\sum_{n=0}^{\infty}(-1)^n\mathfrak q^{(n+1/2)^2}\sin((2n+1)u),\qquad
 \vartheta_4(u):=1+2\sum_{n=1}^{\infty}(-1)^n\mathfrak q^{n^2}\cos(2nu).
\]
Then $\vartheta_4$ is positive and $\pi$-periodic on $\bbR$, while $\vartheta_1(u+\pi)=-\vartheta_1(u)$ and $\vartheta_1(\pi-u)=\vartheta_1(u)$. We define
\begin{equation}\label{eq:H}
	\sH(z):=\begin{cases}
		\dfrac{\sin(\kappa z)}{\kappa} & \text{(D, C)},\\[2.5mm]
		\dfrac{\vartheta_1(\kappa z)}{\kappa\vartheta_1'(0)} & \text{(AF)},
	\end{cases}
	\qquad
	\Theta(z):=\begin{cases}
		1 & \text{(D, C)},\\[2.5mm]
		\vartheta_4(\kappa z) & \text{(AF)}.
	\end{cases}
\end{equation}
The trigonometric case is precisely the $\mathfrak q\to0$ limit of the elliptic one (in which $\vartheta_4\to1$ and $\vartheta_1(u)/\vartheta_1'(0)\to\sin u$). Across all three regimes, since $\kappa\cdot2\gamma=\pi$, the function $\sH$ satisfies $\sH'(0)=1$, $\sH>0$ on $(0,2\gamma)$, $\sH(2\gamma-z)=\sH(z)$, and $\sH(z+2\gamma)=-\sH(z)$, while $\Theta$ is strictly positive, smooth, and $2\gamma$-periodic on $\bbR$.

\begin{lm}\label{lm:ref-laplace}
For all $z$ in the strip $-\gp<\Re z<\gm$,
\begin{equation}\label{eq:K0}
	\sK_0(z):=\int e^{zx}\,\rd\mu^{\mathrm{ref}}(x)
	=\frac{\Theta(\gp+z)}{\sH(\gp+z)\,\Theta(0)}.
\end{equation}
\end{lm}

\begin{proof}
In regimes~D and~C, substituting $y=e^{2\gamma x}$ in $\int_{\bbR}\frac{e^{(z+\alpha)x}}{2\cosh(\gamma x)}\,\rd x$ and evaluating the beta integral gives
\[
 \int_{\bbR}\frac{e^{(z+\alpha)x}}{2\cosh(\gamma x)}\,\rd x
 =\frac{1}{2\gamma}\int_0^\infty\frac{y^{\frac{z+\gp}{2\gamma}-1}}{1+y}\,\rd y
 =\frac{\pi}{2\gamma\sin\!\bigl(\frac{\pi}{2\gamma}(\gp+z)\bigr)}
 =\frac{1}{\sH(\gp+z)}.
\]
In regime~AF, we apply the Poisson summation formula to $t\mapsto e^{2(z+\alpha)t}/\cosh(2\gamma t)$ over $\bbZ$. The integral we just evaluated gives the Fourier transform explicitly:
\[
 \int_{\bbR}\frac{e^{2(z+\alpha)t-2\pi\mathrm{i}kt}}{\cosh(2\gamma t)}\,\rd t
 =\int_{\bbR}\frac{e^{(z-\mathrm{i}\pi k+\alpha)x}}{2\cosh(\gamma x)}\,\rd x
 =\frac{\kappa}{\sin(\kappa(\gp+z-\mathrm{i}\pi k))},
\]
and therefore
\[
 \int e^{zx}\,\rd\mu^{\mathrm{ref}}
 =\sum_{j\in\bbZ}\frac{e^{2j(z+\alpha)}}{\cosh(2\gamma j)}
 =\sum_{k\in\bbZ}\frac{\kappa}{\sin(\kappa(\gp+z-\mathrm{i}\pi k))}.
\]
We identify the right-hand side above with the AF expression in~\eqref{eq:K0}. Viewed as functions of $u=\gp+z$, both are $\mathrm{i}\pi$-periodic and $2\gamma$-antiperiodic, with simple poles at the lattice points $u=2\gamma l+\mathrm{i}\pi k$ ($l,k\in\bbZ$) of residue $(-1)^l$. Indeed, for the AF expression $\vartheta_4(\kappa u)/(\sH(u)\vartheta_4(0))$, $2\gamma$-antiperiodicity follows from $\vartheta_4(\kappa u+\pi)=\vartheta_4(\kappa u)$ and $\sH(u+2\gamma)=-\sH(u)$, $\mathrm{i}\pi$-periodicity follows because $\vartheta_1$ and $\vartheta_4$ share the same quasi-periodicity multiplier under shifts by $\mathrm{i}\pi\kappa$ (since $\mathfrak q=e^{-\pi\kappa}$; see~\cite[\S20.2]{dlmf}), and since $\vartheta_1$ has simple zeros at $\pi\bbZ+\mathrm{i}\pi\kappa\bbZ$ and $\kappa=\pi/(2\gamma)$, the zeros of $\vartheta_1(\kappa u)$ as a function of $u$ lie at $2\gamma\bbZ+\mathrm{i}\pi\bbZ$ and are simple with $\sH'(0)=1$, giving residue $1$ at $u=0$ and hence $(-1)^l$ at $u=2\gamma l+\mathrm{i}\pi k$. Their difference is therefore an entire, doubly periodic (hence bounded), antiperiodic function, and must vanish identically by Liouville's theorem.
\end{proof}

Let $P^{\mathrm{ref}}_n$, $\mathfrak h^{\mathrm{ref}}_n$, $L^{\mathrm{ref}}_n$, and $\sE^{\mathrm{ref}}_n$ be the orthogonal polynomial data~\eqref{eq:CD}--\eqref{eq:KN} associated with $\mu^{\mathrm{ref}}$. Because $\sK_0(u+v)$ in~\eqref{eq:K0} is a trigonometric (in regimes~D and~C) or elliptic (in regime~AF) Cauchy kernel, its determinants factor explicitly.

\begin{lm}\label{lm:cauchy-frobenius}
For every $n\ge1$ and generic $u_1,\dots,u_n,v_1,\dots,v_n\in\bbC$,
\begin{equation}\label{eq:cauchy-frobenius}
	\det\bigl[\sK_0(u_i+v_j)\bigr]_{i,j=1}^n
	=\frac{\Theta\!\left(n\gp+\sum_{i=1}^n(u_i+v_i)\right)}{\Theta(0)}
	\frac{\prod_{1\le i<j\le n}\sH(u_j-u_i)\,\sH(v_j-v_i)}{\prod_{i,j=1}^n\sH(\gp+u_i+v_j)}.
\end{equation}
\end{lm}

\begin{proof}
In regimes~D and~C, where $\Theta\equiv1$ and $\sH(z)=(e^{\mathrm{i}\kappa z}-e^{-\mathrm{i}\kappa z})/(2\mathrm{i}\kappa)$, setting $z_i:=e^{2\mathrm{i}\kappa(\gp+u_i)}$ and $w_j:=e^{-2\mathrm{i}\kappa v_j}$ puts $\sK_0$ in rational Cauchy form:
\[
 \sK_0(u_i+v_j)=2\mathrm{i}\kappa\,e^{\mathrm{i}\kappa(\gp+u_i)}e^{-\mathrm{i}\kappa v_j}\,\frac{1}{z_i-w_j}.
\]
Factoring out the row and column prefactors and applying Cauchy's determinant identity,
\[
 \det\Bigl[\frac{1}{z_i-w_j}\Bigr]_{i,j=1}^n
 =\frac{\prod_{1\le i<j\le n}(z_i-z_j)(w_j-w_i)}{\prod_{i,j=1}^n(z_i-w_j)},
\]
together with $z_i-z_j=-2\mathrm{i}\kappa\,e^{\mathrm{i}\kappa(2\gp+u_i+u_j)}\sH(u_j-u_i)$, $w_j-w_i=-2\mathrm{i}\kappa\,e^{-\mathrm{i}\kappa(v_i+v_j)}\sH(v_j-v_i)$, and $z_i-w_j=2\mathrm{i}\kappa\,e^{\mathrm{i}\kappa(\gp+u_i-v_j)}\sH(\gp+u_i+v_j)$, all factors of $2\mathrm{i}\kappa$ and exponentials cancel,  which yields~\eqref{eq:cauchy-frobenius}.

In regime~AF, recall Frobenius's elliptic Cauchy determinant formula~\cite{frobenius1882,rosengren2006}: for generic $p_1,\dots,p_n$, $q_1,\dots,q_n$, and $t$ in $\bbC$,
\[
 \det\left[\frac{\vartheta_1(p_i-q_j+t)}{\vartheta_1(t)\,\vartheta_1(p_i-q_j)}\right]_{i,j=1}^n
 =\frac{\vartheta_1\!\left(t+\sum_{i=1}^n(p_i-q_i)\right)}{\vartheta_1(t)}
 \frac{\prod_{1\le i<j\le n}\vartheta_1(p_i-p_j)\,\vartheta_1(q_j-q_i)}{\prod_{i,j=1}^n\vartheta_1(p_i-q_j)}.
\]
Setting $t=\mathrm{i}\pi\kappa/2$ (where $\vartheta_1(z+\mathrm{i}\pi\kappa/2)=\mathrm{i}\mathfrak q^{-1/4}e^{-\mathrm{i}z}\vartheta_4(z)$, see~\cite[\S20.2]{dlmf}), $p_i=\kappa(\gp+u_i)$, and $q_j=-\kappa v_j$, and using the oddness of $\vartheta_1$ together with $\sH(z)=\vartheta_1(\kappa z)/(\kappa\vartheta_1'(0))$ yields~\eqref{eq:cauchy-frobenius}.
\end{proof}

Applying Lemma~\ref{lm:cauchy-frobenius} to the confluent determinant ratio of Lemma~\ref{lm:confluent-schur} leads directly to the functions
\begin{equation}\label{eq:phi}
	\varphi(z):=\frac{\sH(z)}{\sH(\gp+z)},
	\qquad
	\sK_n(z):=\frac{\Theta((n+1)\gp+z)}{\sH(\gp+z)\,\Theta(n\gp)} \qquad (n\ge0)
\end{equation}
(so $\sK_0$ agrees with~\eqref{eq:K0}), and yields the closed-form solution of the reference orthogonal polynomial system.

\begin{prop}\label{prop:ref}
For all $n\ge0$ and $-\gp<\Re u,\Re v<\gm$,
\begin{equation}\label{eq:ref-formulas}
	L^{\mathrm{ref}}_n(u)=\frac{n!}{\sH(\gp)^n}\varphi(u)^n\sK_n(u),\qquad
	\mathfrak h^{\mathrm{ref}}_n=\frac{(n!)^2}{\sH(\gp)^{2n}}\sK_n(0),
\end{equation}
and, as an identity for meromorphic functions,
\begin{equation}\label{eq:ref-kernel}
	\sE^{\mathrm{ref}}_n(u,v)=\bigl[\varphi(u)\varphi(v)\bigr]^n\sK_n(u+v).
\end{equation}
\end{prop}
\begin{proof}
The case $n=0$ of~\eqref{eq:ref-kernel} is Lemma~\ref{lm:ref-laplace}. For $n\ge1$ and $u,v$ in the open set $\{-\gp<\Re u,\Re v,\Re(u+v)<\gm\}$, applying Lemma~\ref{lm:cauchy-frobenius} at size $n+1$ to $(u_0,\dots,u_n)=(u,\epsilon_1,\dots,\epsilon_n)$ and $(v_0,\dots,v_n)=(v,\epsilon'_1,\dots,\epsilon'_n)$ and dividing by size $n$ for $(\epsilon_1,\dots,\epsilon_n)$ and $(\epsilon'_1,\dots,\epsilon'_n)$ cancels all interior products:
\[
 \frac{\det\bigl[\sK_0(u_i+v_j)\bigr]_{i,j=0}^n}{\det\bigl[\sK_0(\epsilon_i+\epsilon'_j)\bigr]_{i,j=1}^n}
 =\frac{\Theta\!\left((n+1)\gp+u+v+\sum_{j=1}^n(\epsilon_j+\epsilon'_j)\right)}{\Theta\!\left(n\gp+\sum_{j=1}^n(\epsilon_j+\epsilon'_j)\right)\sH(\gp+u+v)}
 \prod_{j=1}^n\frac{\sH(\epsilon_j-u)\,\sH(\epsilon'_j-v)}{\sH(\gp+u+\epsilon'_j)\,\sH(\gp+\epsilon_j+v)}.
\]
Letting $\bm\epsilon,\bm\epsilon'\to\bm0$ along tuples with distinct entries, the left-hand side converges to $\sE_n^{\mathrm{ref}}(u,v)$ by Lemma~\ref{lm:confluent-schur}(i), while the right-hand side converges to $[\varphi(u)\varphi(v)]^n\sK_n(u+v)$ since $\sH$ is odd (and $\sH(\gp+u),\sH(\gp+v),\Theta(n\gp)\ne0$). Meromorphic continuation extends~\eqref{eq:ref-kernel} to all $-\gp<\Re u,\Re v<\gm$.

Finally, since $\varphi(0)=0$ and $\varphi'(0)=\sH'(0)/\sH(\gp)=1/\sH(\gp)$, expanding~\eqref{eq:ref-kernel} as $v\to0$ at fixed $u$ in the strip $-\gp<\Re u<\gm$ gives
\[
 \sE_n^{\mathrm{ref}}(u,v)
 =\frac{v^n}{\sH(\gp)^n}\,\varphi(u)^n\sK_n(u)+O(v^{n+1}).
\]
Comparing with Lemma~\ref{lm:confluent-schur}(ii) yields the first formula in~\eqref{eq:ref-formulas}. Expanding $L_n^{\mathrm{ref}}(u)$ as $u\to0$ in the same way gives $L_n^{\mathrm{ref}}(u)=\frac{n!}{\sH(\gp)^{2n}}\sK_n(0)\,u^n+O(u^{n+1})$, and comparing with Lemma~\ref{lm:confluent-schur}(ii) again gives the second formula in~\eqref{eq:ref-formulas}.
\end{proof}

We end this subsection with the uniform estimates on $\varphi$ and $\sK_n$ needed for our comparison arguments, together with the pole expansion of $\sK_n$ at the freezing line $z=\gm$. Define
\begin{equation}\label{eq:Theta}
	\Theta_n(\delta):=\frac{\Theta(n\gp+\delta)}{\Theta(n\gp)}.
\end{equation}
In particular $\Theta_0(\delta)=\Theta(\delta)/\Theta(0)$. Note that $\Theta_n$ is identically $1$ in regimes~D and~C.

\begin{lm}\label{lm:ref-bounds}
Let $\mathcal I\Subset(0,\gm)$ be compact, set $\mathcal I_0=\mathcal I\cup\{0\}$, and define $\mathcal T=\bbR$ in regimes~D and~C and $\mathcal T=[-\frac\pi2,\frac\pi2]$ in regime~AF. Then there exist constants $C\ge 1$ and $r_0\in(0,1)$ such that, for all $n\ge1$ and $\xi\in\mathcal I_0$,
\begin{enumerate}[(i)]
\item $C^{-1}\le\sK_n(\xi)\le C$; the inequalities also hold for $n=0$;
\item $\int_{\mathcal T}|\varphi(-\mathrm{i}y)|^{2n}|\sK_n(\xi-\mathrm{i}y)|^2\,\rd y\le C/n$ in regimes~D and~C, and $\le Cr_0^{2n}$ in regime~AF;
\item as meromorphic functions, $\sK_n(\gm+\delta)=-\Theta_n(\delta)/\sH(\delta)$, and $|\Theta_n(\delta)-1|\le C|\delta|$ for all real $\delta$.
\end{enumerate}
\end{lm}

\begin{proof}
For~(i), in regimes~D and~C we have $\sK_n(\xi)=\kappa/\sin(\kappa(\gp+\xi))$, where $\kappa(\gp+\xi)$ stays in a compact subset of $(0,\pi)$; in regime~AF, the additional $\vartheta_4$ factors are strictly positive, continuous, and $\pi$-periodic on $\bbR$, hence uniformly bounded above and away from zero.

For~(ii), in regimes~D and~C we have
\[
 |\varphi(-\mathrm{i}y)|^2=\frac{\sinh^2(\kappa y)}{\sin^2(\kappa\gp)+\sinh^2(\kappa y)}\le 1-c_0e^{-2\kappa|y|}
\]
and $|\sK_n(\xi-\mathrm{i}y)|\le Ce^{-\kappa|y|}$. Making the change of variables $u=e^{-2\kappa|y|}$ bounds the integral by $\frac C\kappa\int_0^1(1-c_0u)^n\,\rd u\le C'/n$. In regime~AF, the Jacobi triple product formula~\cite[(20.5.1)]{dlmf},
\[
 \vartheta_1(u)=2\mathfrak q^{1/4}\sin u\prod_{k=1}^{\infty}(1-\mathfrak q^{2k})(1-\mathfrak q^{2k}e^{2\mathrm{i}u})(1-\mathfrak q^{2k}e^{-2\mathrm{i}u}),
\]
expresses $|\varphi(-\mathrm{i}y)|=|\vartheta_1(-\mathrm{i}\kappa y)/\vartheta_1(\kappa\gp-\mathrm{i}\kappa y)|$ as $\bigl|\frac{\sin(\mathrm{i}\kappa y)}{\sin(\kappa\gp-\mathrm{i}\kappa y)}\bigr|$ multiplied by the product over $k\ge1$ of
\[
 \frac{(1-\mathfrak q^{2k}e^{2\kappa y})(1-\mathfrak q^{2k}e^{-2\kappa y})}{|1-\mathfrak q^{2k}e^{2\kappa y+2\mathrm{i}\kappa\gp}|\,|1-\mathfrak q^{2k}e^{-2\kappa y-2\mathrm{i}\kappa\gp}|}\le1,
\]
where each factor is at most~$1$ by the triangle inequality $|1-re^{\mathrm{i}\phi}|\ge1-r$, since $\mathfrak q^{2k}e^{2\kappa|y|}\le e^{-\pi\kappa}<1$ for all $|y|\le\pi/2$ and $k\ge1$. Since the leading ratio is strictly less than $1$ uniformly on the compact interval $\mathcal T$, we have $|\varphi(-\mathrm{i}y)|\le r_0<1$ on $\mathcal T$, while $\sK_n(\xi-\mathrm{i}y)$ is uniformly bounded on $\mathcal I_0\times\mathcal T$, yielding the bound $Cr_0^{2n}$.

For~(iii), since $(n+1)\gp+\gm=n\gp+2\gamma$ and $\kappa\cdot2\gamma=\pi$, the $\pi$-periodicity of $\vartheta_4$ together with $\sH(2\gamma+\delta)=-\sH(\delta)$ gives $\sK_n(\gm+\delta)=-\Theta_n(\delta)/\sH(\delta)$. The Lipschitz bound $|\Theta_n(\delta)-1|\le C|\delta|$ follows from the mean value theorem, since $\vartheta_4'$ is bounded and $\vartheta_4$ is bounded away from zero on $\bbR$.
\end{proof}

\subsection{Comparison and asymptotics of the Laplace transform}\label{sec:comparison}

We now transfer the explicit formulas for $\mu^{\mathrm{ref}}$ to the actual orthogonality measure $\mu$. For any real-valued function $f$ satisfying $\int|x|^j|f(x)|\,(\rd\mu+\rd\mu^{\mathrm{ref}})<\infty$ for all integers $j\ge0$, recall the orthogonal complement projections $\Ee_n f$ and $\Ee^{\mathrm{ref}}_n f$ from~\eqref{eq:En-def}, and define their difference and weighted $L^2$-norm by
\begin{equation*}
	\Dd_nf:=\Ee^{\mathrm{ref}}_nf-\Ee_nf,\qquad
	\mathcal Q_n(f):=\int(\Ee^{\mathrm{ref}}_nf)^2\,|w-w^{\mathrm{ref}}|\,\rd m .
\end{equation*}

\begin{lm}\label{lm:perturb}
Let $f$ and $g$ be real functions as above with $\mathcal Q_n(f)+\mathcal Q_n(g)<\infty$. Then $\Dd_nf$ is a polynomial of degree strictly less than $n$, and
\begin{equation}\label{eq:Dbound}
	\int(\Dd_nf)^2\,\rd\mu\le C\,\mathcal Q_n(f),
\end{equation}
where $C$ is the constant from Lemma~\ref{lm:quadratic}. If, in addition, $fg\in L^1(\mu)\cap L^1(\mu^{\mathrm{ref}})$, then
\begin{equation}\label{eq:perturb}
	\int\Ee_nf\,\Ee_ng\,\rd\mu-\int\Ee^{\mathrm{ref}}_nf\,\Ee^{\mathrm{ref}}_ng\,\rd\mu^{\mathrm{ref}}
	=\int\Ee^{\mathrm{ref}}_nf\,\Ee^{\mathrm{ref}}_ng\,(w-w^{\mathrm{ref}})\,\rd m-\int\Dd_nf\,\Dd_ng\,\rd\mu .
\end{equation}
Moreover, regardless of whether $fg$ is integrable, both integrals on the right-hand side of~\eqref{eq:perturb} converge absolutely and each is bounded in absolute value by $C\,\mathcal Q_n(f)^{1/2}\mathcal Q_n(g)^{1/2}$.
\end{lm}

\begin{proof}
By definition, $\Dd_nf$ is a polynomial of degree strictly less than $n$. For any polynomial $q$ of degree strictly less than $n$, the orthogonality relations $\int(\Ee_nf)q\,\rd\mu=0$ and $\int(\Ee^{\mathrm{ref}}_nf)q\,\rd\mu^{\mathrm{ref}}=0$ imply
\begin{equation*}
	\int(\Dd_nf)q\,\rd\mu=\int(\Ee^{\mathrm{ref}}_nf)q\,\rd\mu-\int(\Ee^{\mathrm{ref}}_nf)q\,\rd\mu^{\mathrm{ref}}=\int(\Ee^{\mathrm{ref}}_nf)\,q\,(w-w^{\mathrm{ref}})\,\rd m.
\end{equation*}
Setting $q=\Dd_nf$ and applying the Cauchy--Schwarz inequality together with $|w-w^{\mathrm{ref}}|\le Cw$ from Lemma~\ref{lm:quadratic}, we obtain
\[
 \int(\Dd_nf)^2\,\rd\mu\le\mathcal Q_n(f)^{1/2}\Bigl(C\int(\Dd_nf)^2\,\rd\mu\Bigr)^{1/2},
\]
which rearranges to~\eqref{eq:Dbound}. Next, when $fg\in L^1(\mu)\cap L^1(\mu^{\mathrm{ref}})$, all integrals below are finite; writing $\rd\mu=\rd\mu^{\mathrm{ref}}+(w-w^{\mathrm{ref}})\,\rd m$ and substituting $\Ee^{\mathrm{ref}}_nf=\Ee_nf+\Dd_nf$ and $\Ee^{\mathrm{ref}}_ng=\Ee_ng+\Dd_ng$ on the right gives
\begin{align*}
 \int\Ee^{\mathrm{ref}}_nf\,\Ee^{\mathrm{ref}}_ng\,\rd\mu^{\mathrm{ref}}
 +\int\Ee^{\mathrm{ref}}_nf\,\Ee^{\mathrm{ref}}_ng\,(w-w^{\mathrm{ref}})\,\rd m
 &=\int\Ee^{\mathrm{ref}}_nf\,\Ee^{\mathrm{ref}}_ng\,\rd\mu \\
 &=\int\Ee_nf\,\Ee_ng\,\rd\mu+\int\Dd_nf\,\Dd_ng\,\rd\mu,
\end{align*}
where the cross terms vanish by orthogonality. Rearranging establishes~\eqref{eq:perturb}. The final bound follows directly from Cauchy--Schwarz and~\eqref{eq:Dbound}.
\end{proof}

Lemma~\ref{lm:perturb} reduces comparing $\mathfrak h_n$, $L_n$, and $\sE_N$ against their reference counterparts to bounding $\mathcal Q_n(x^n)$ and $\mathcal Q_n(e_\xi)$; we establish these bounds and the resulting comparison next using Plancherel's theorem.
\begin{prop}\label{prop:op-compare}
For every compact set $\mathcal I\Subset(0,\gm)$ with $\mathcal I_0:=\mathcal I\cup\{0\}$, there exists a constant $C<\infty$ such that, for all $n\ge1$ and $\xi\in\mathcal I_0$,
\begin{equation}\label{eq:A-bounds}
	\mathcal Q_n(x^n)\le\frac Cn\,\mathfrak h^{\mathrm{ref}}_n,\qquad \mathcal Q_n(e_\xi)\le\frac Cn\,\varphi(\xi)^{2n}.
\end{equation}
Consequently, uniformly in $n\ge1$ and $\xi\in\mathcal I$,
\begin{equation}\label{eq:relative-error}
	\frac{\mathfrak h_n}{\mathfrak h^{\mathrm{ref}}_n}=1+O(n^{-1}),\qquad \frac{L_n(\xi)}{L^{\mathrm{ref}}_n(\xi)}=1+O(n^{-1}).
\end{equation}
In regime~AF, the factor $1/n$ in~\eqref{eq:A-bounds} improves to $r_0^{2n}$, and both error terms in~\eqref{eq:relative-error} improve to $O(r_0^{2n})$, with $r_0\in(0,1)$ from Lemma~\ref{lm:ref-bounds}.
\end{prop}
\begin{proof}
Writing $\widehat f(y)=\int e^{-\mathrm{i}yx}f(x)\,\rd m(x)$, Plancherel's theorem gives $\int|f|^2\,\rd m=\frac1{2\pi}\int_{\mathcal T}|\widehat f(y)|^2\,\rd y$ across all three regimes. For $f=w^{\mathrm{ref}}P^{\mathrm{ref}}_n$ and $f=w^{\mathrm{ref}}\Ee^{\mathrm{ref}}_ne_\xi$, applying~\eqref{eq:KN-rem} and Proposition~\ref{prop:ref} with $u=\xi$ and $v=-\mathrm{i}y$ yields
\begin{align*}
	\int e^{-\mathrm{i}yx}P^{\mathrm{ref}}_n(x)\,\rd\mu^{\mathrm{ref}}(x)
	&=L^{\mathrm{ref}}_n(-\mathrm{i}y)=\frac{n!}{\sH(\gp)^n}\varphi(-\mathrm{i}y)^n\sK_n(-\mathrm{i}y),\\
	\int e^{-\mathrm{i}yx}(\Ee^{\mathrm{ref}}_ne_\xi)(x)\,\rd\mu^{\mathrm{ref}}(x)
	&=\sE^{\mathrm{ref}}_n(\xi,-\mathrm{i}y)=[\varphi(\xi)\varphi(-\mathrm{i}y)]^n\sK_n(\xi-\mathrm{i}y).
\end{align*}
Since $\Ee^{\mathrm{ref}}_n(x^n)=P^{\mathrm{ref}}_n$, the quadratic bound $|w-w^{\mathrm{ref}}|\le C(w^{\mathrm{ref}})^2$ from Lemma~\ref{lm:quadratic}, Plancherel's theorem, and~\eqref{eq:ref-formulas} give
\begin{align*}
 \mathcal Q_n(x^n)
 &\le C\int|w^{\mathrm{ref}}P^{\mathrm{ref}}_n|^2\,\rd m
 =\frac{C}{2\pi}\frac{\mathfrak h^{\mathrm{ref}}_n}{\sK_n(0)}
 \int_{\mathcal T}|\varphi(-\mathrm{i}y)|^{2n}|\sK_n(-\mathrm{i}y)|^2\,\rd y,\\
 \mathcal Q_n(e_\xi)
 &\le C\int|w^{\mathrm{ref}}\Ee^{\mathrm{ref}}_ne_\xi|^2\,\rd m
 =\frac{C}{2\pi}\,\varphi(\xi)^{2n}
 \int_{\mathcal T}|\varphi(-\mathrm{i}y)|^{2n}|\sK_n(\xi-\mathrm{i}y)|^2\,\rd y.
\end{align*}
Lemma~\ref{lm:ref-bounds}(i)--(ii) now yields~\eqref{eq:A-bounds}.

Since $\Ee_n(x^n)=P_n$ and $\Ee^{\mathrm{ref}}_n(x^n)=P^{\mathrm{ref}}_n$, the left-hand side of~\eqref{eq:perturb} equals $\mathfrak h_n-\mathfrak h^{\mathrm{ref}}_n$ for $f=g=x^n$, and $L_n(\xi)-L^{\mathrm{ref}}_n(\xi)$ for $f=e_\xi$ and $g=x^n$ (by orthogonality of $P_n$ and $P^{\mathrm{ref}}_n$ to polynomials of degree $<n$). Lemma~\ref{lm:perturb} and~\eqref{eq:A-bounds} therefore give $|\mathfrak h_n-\mathfrak h^{\mathrm{ref}}_n|\le Cn^{-1}\mathfrak h^{\mathrm{ref}}_n$ and
\[
 |L_n(\xi)-L^{\mathrm{ref}}_n(\xi)|\le C\,\mathcal Q_n(e_\xi)^{1/2}\mathcal Q_n(x^n)^{1/2}\le Cn^{-1}\varphi(\xi)^n(\mathfrak h^{\mathrm{ref}}_n)^{1/2}.
\]
By~\eqref{eq:ref-formulas}, $\varphi(\xi)^n(\mathfrak h^{\mathrm{ref}}_n)^{1/2}/L^{\mathrm{ref}}_n(\xi)=\sK_n(0)^{1/2}/\sK_n(\xi)$, which is uniformly bounded on $\mathcal I$ by Lemma~\ref{lm:ref-bounds}(i). This completes the proof of~\eqref{eq:relative-error}. In regime~AF, the same arguments with the exponential bound $Cr_0^{2n}$ from Lemma~\ref{lm:ref-bounds}(ii) give the improved errors.
\end{proof}

 Turning to the two-variable kernel $\sE_N(\xi,\zeta)$, the doubled strip of analyticity from Lemma~\ref{lm:quadratic} enables us to extend the comparison across the freezing line $\xi+\zeta=\gm$.

\begin{lm}\label{lm:kernel-compare}
For every compact set $\mathcal I\Subset(0,\gm)$, there exists a constant $C$ such that, for all $N\ge1$ and all $\xi,\zeta\in\mathcal I$ with $\xi+\zeta\ne\gm$,
\begin{equation}\label{eq:kernel-compare}
	\bigl|\sE_N(\xi,\zeta)-[\varphi(\xi)\varphi(\zeta)]^N\sK_N(\xi+\zeta)\bigr|\le\frac CN\,[\varphi(\xi)\varphi(\zeta)]^N .
\end{equation}
\end{lm}

\begin{proof}
Let $\mathsf D_N(\xi,\zeta)$ denote the right-hand side of~\eqref{eq:perturb} for $f=e_\xi$, $g=e_\zeta$, and $n=N$. By~\eqref{eq:KN-rem} and Lemma~\ref{lm:perturb}, $\sE_N-\sE_N^{\mathrm{ref}}=\mathsf D_N$ on $\{\xi,\zeta\in(0,\gm):\xi+\zeta<\gm\}$, while Lemma~\ref{lm:perturb} and~\eqref{eq:A-bounds} give $|\mathsf D_N(\xi,\zeta)|\le CN^{-1}[\varphi(\xi)\varphi(\zeta)]^N$ on $\mathcal I^2$. Since $\sE_N^{\mathrm{ref}}(\xi,\zeta)=[\varphi(\xi)\varphi(\zeta)]^N\sK_N(\xi+\zeta)$ by~\eqref{eq:ref-kernel}, it suffices to check that both $\sE_N-\sE_N^{\mathrm{ref}}$ and $\mathsf D_N$ extend analytically to $(0,\gm)^2$, whence they agree there by the identity theorem.

By Lemma~\ref{lm:quadratic}, $|w-w^{\mathrm{ref}}|\le C(w^{\mathrm{ref}})^2$ has finite exponential moments on $(-2\gp,2\gm)$, so $\int e^{zx}(w-w^{\mathrm{ref}})\,\rd m$ is analytic on $-2\gp<\Re z<2\gm$. Since it agrees with $\sM(z)-\sK_0(z)$ on $-\gp<\Re z<\gm$, the meromorphic function $\sM-\sK_0$ extends analytically across $z=\gm$; since $\sS_N$ and $\sS_N^{\mathrm{ref}}$ are already analytic on $(0,\gm)^2$, it follows that $\sE_N-\sE_N^{\mathrm{ref}}$ extends analytically to $(0,\gm)^2$. Likewise, $\mathsf D_N$ is analytic on $(0,\gm)^2$: the polynomials $\Dd_N e_\xi,\Dd_N e_\zeta$ and the polynomial parts of $\Ee_N^{\mathrm{ref}}e_\xi,\Ee_N^{\mathrm{ref}}e_\zeta$ have coefficients analytic on $(0,\gm)$ (via $L_j,L_j^{\mathrm{ref}}$), while the exponential factors in the first integral of~\eqref{eq:perturb} have exponents $\xi,\zeta,\xi+\zeta<2\gm$.
\end{proof}

We are now ready to evaluate both the boundary moment generating function $h_N(\lambda)$ and the probe Laplace transform $\bbE[e^{-kD_{N,\lambda}}]$.

\begin{thm}\label{thm:free-energy}
With $\xi=\rho(\lambda)$, we have, locally uniformly for $\lambda\in J$,
\begin{equation}\label{eq:hN-asymp}
	h_N(\lambda)=e^{NF(\lambda)}\,\frac{b(\xi)\,s(\xi)}{b\,\sH(\xi)}\,\Theta_N(\xi)\,\bigl(1+O(N^{-1})\bigr),\qquad
	F(\lambda)=\log\Bigl[\frac{b(\xi)}{b}\,\frac{\sH(\gp)\,\sH(\xi)}{s(\xi)\,\sH(\gp+\xi)}\Bigr].
\end{equation}
In particular, the limit~\eqref{eq:F-def} exists, and $F$ extends analytically to a neighborhood of $[0,\infty)$ with $F(0)=0$.
For every $\lambda>0$, under the tilted measure $\rd\prob^\lambda_N=e^{\lambda R_N(1)}\rd\prob_N/h_N(\lambda)$, the mean $\bbE_N^\lambda[R_N(1)]/N$ converges to $F'(\lambda)$, and for every $\varepsilon>0$ there exists $c_{\lambda,\varepsilon}>0$ such that $\prob^\lambda_N(|R_N(1)/N-F'(\lambda)|>\varepsilon)\le e^{-c_{\lambda,\varepsilon}N}$ for all sufficiently large $N$.
\end{thm}

\begin{proof}
Setting $n=N-1$ and inserting Propositions~\ref{prop:ref} and~\ref{prop:op-compare} into~\eqref{eq:hN}, we find
\begin{equation*}
	h_N(\lambda)=\Bigl(\frac{b(\xi)}{b}\Bigr)^{N+1}\Bigl(\frac{\sH(\gp)\varphi(\xi)}{s(\xi)}\Bigr)^{N-1}\frac{\sK_{N-1}(\xi)}{\sK_{N-1}(0)}\bigl(1+O(N^{-1})\bigr), 
\end{equation*}
which immediately implies~\eqref{eq:hN-asymp} since $\sK_{N-1}(\xi)/\sK_{N-1}(0)=\Theta_N(\xi)\sH(\gp)/\sH(\gp+\xi)$. Because $\Theta_N(\xi)$ is uniformly bounded above and away from zero, taking $\frac1N\log h_N(\lambda)$ proves the existence of the limit~\eqref{eq:F-def}. Moreover, $\sH(\xi)/s(\xi)\to1$ as $\xi\to0$, and $\rho$ is analytic near $0$ since $\lambda'(0)=\sM(0)>0$, which yields the analytic extension of $F$ across $0$ with $F(0)=0$.

Finally, because $\frac1N\log h_N$ is a sequence of convex functions converging pointwise to the differentiable function $F$, their derivatives $\bbE^\lambda_N[R_N(1)]/N$ converge to $F'(\lambda)$. For the upper-tail concentration bound, the exponential Markov inequality with $t>0$ gives
\[
 \prob_N^\lambda\bigl(R_N(1)/N\ge F'(\lambda)+\varepsilon\bigr)
 \le e^{-tN(F'(\lambda)+\varepsilon)}\,\bbE_N^\lambda\bigl[e^{tR_N(1)}\bigr]
 =e^{-tN(F'(\lambda)+\varepsilon)}\,\frac{h_N(\lambda+t)}{h_N(\lambda)},
\]
so $\limsup_{N\to\infty}N^{-1}\log\prob_N^\lambda(R_N(1)/N\ge F'(\lambda)+\varepsilon)\le F(\lambda+t)-F(\lambda)-t(F'(\lambda)+\varepsilon)$, which is strictly negative for small $t>0$ by differentiability of $F$. Taking small $t<0$ similarly yields the lower-tail bound.
\end{proof}

As a quick check, along the free-fermion line $\gamma=\pi/4$, \eqref{eq:ratio} shows that $w=w^{\mathrm{ref}}$, so our comparison is exact at every finite $N$; substituting $\sH(z)=\sin(2z)/2$ into~\eqref{eq:hN} and~\eqref{eq:ref-formulas} yields $h_N(\lambda)=e^\lambda(1-p+pe^\lambda)^{N-1}$ with $p=b^2/(a^2+b^2)$, recovering the classical fact that $R_N(1)-1$ follows $\mathrm{Bin}(N-1,p)$ when $\Delta=0$.

Write $\mathscr D:=\{(\lambda,k):\lambda>0,\ k>-\lambda\}$ for the domain of admissible probe parameters.

\begin{thm}\label{thm:mean}
For $(\lambda,k)\in\mathscr D$, set $\delta=\rho(\lambda+k)-\rho(\lambda)$ and $\Psi(\lambda,k)=F(\lambda+k)-F(\lambda)-k$.
\begin{enumerate}[(i)]
\item Uniformly for $(\lambda,k)$ in compact subsets of $\mathscr D$ and all $N\ge1$,
\begin{equation}\label{eq:mean-sharp}
	e^{-N\Psi(\lambda,k)}\,\bbE\bigl[e^{-kD_{N,\lambda}}\bigr]=\frac{d(\delta)}{\sH(\delta)}\,\Theta_N(\delta)+O\Bigl(\frac{|\delta|}{N}\Bigr),
\end{equation}
and the leading factor is uniformly bounded above and away from zero. In particular, $\frac1N\log\bbE[e^{-kD_{N,\lambda}}]$ converges to $\Psi(\lambda,k)$ locally uniformly on $\mathscr D$. Here $d(\delta)/\sH(\delta):=1$ at $\delta=0$.
\item For every compact interval $I\Subset J$, there exist $k_I\in(0,\min I)$ and $C_I<\infty$ such that, for all $N\ge1$, $\lambda\in I$, and $|k|<k_I$,
\begin{equation}\label{eq:mean}
	\bigl|e^{-N\Psi(\lambda,k)}\,\bbE\bigl[e^{-kD_{N,\lambda}}\bigr]-1\bigr|\le C_I|k| .
\end{equation}
\end{enumerate}
\end{thm}

\begin{proof}
When $(\lambda,k)$ ranges over a compact subset of $\mathscr D$, the shifted spectral parameters $\xi=\rho(\lambda+k)$ and $\zeta=\gm-\rho(\lambda)$ stay in a fixed compact set $\mathcal I\Subset(0,\gm)$, while $\delta=\xi+\zeta-\gm\in(-\gm,\gm)$. Combining~\eqref{eq:EP-kernel} with Lemma~\ref{lm:kernel-compare} and Lemma~\ref{lm:ref-bounds}(iii), we obtain
\begin{equation*}
	\bbE\bigl[e^{-kD_{N,\lambda}}\bigr]=\Bigl[\frac{a(\xi)a(\zeta)}{s(\xi)s(\zeta)}\varphi(\xi)\varphi(\zeta)\Bigr]^N\Bigl(\frac{d(\delta)}{\sH(\delta)}\Theta_N(\delta)+O\Bigl(\frac{|\delta|}N\Bigr)\Bigr).
\end{equation*}
To simplify the base of the $N$-th power, let $\xi_0=\rho(\lambda)$, so that $\zeta=\xi_0^*=\gm-\xi_0$. Then $a(\zeta)=s(\xi_0)$ and $s(\zeta)=a(\xi_0)$, while $\sH(\zeta)=\sH(\gp+\xi_0)$ and $\sH(\gp+\zeta)=\sH(2\gamma-\xi_0)=\sH(\xi_0)$ give $\varphi(\zeta)=1/\varphi(\xi_0)$. Comparing with the formula for $F$ in~\eqref{eq:hN-asymp} and using~\eqref{eq:lambda-xi}, we find
\begin{equation*}
	\frac{a(\xi)a(\zeta)}{s(\xi)s(\zeta)}\varphi(\xi)\varphi(\zeta)=\frac{a(\xi)/b(\xi)}{a(\xi_0)/b(\xi_0)}\,e^{F(\lambda+k)-F(\lambda)}=e^{-k}e^{F(\lambda+k)-F(\lambda)}=e^{\Psi(\lambda,k)},
\end{equation*}
which proves~\eqref{eq:mean-sharp}.

Next, for $0<|\delta|<\gm$, the factors $s(\delta)$ and $\sH(\delta)$ share the same sign, and $s(2\gamma+\delta)>0$ because $2\gamma+\delta>\gp>0$ in all regimes (with $2\gamma+\delta<3\gamma-\alpha\le\pi$ in regime~D). At $\delta=0$ we have $d(\delta)/\sH(\delta)=1$. Since $\vartheta_4$ is strictly positive and periodic on $\bbR$, the leading term in~\eqref{eq:mean-sharp} is uniformly bounded above and away from zero on compact subsets of $\mathscr D$, and taking logarithms gives the locally uniform limit in~(i). Finally, part~(ii) follows immediately from~(i) because $|\delta|\asymp|k|$, $d(\delta)=\delta+O(\delta^2)$, $\sH(\delta)=\delta+O(\delta^3)$, and $\Theta_N(\delta)=1+O(\delta)$ uniformly in $N$.
\end{proof}

Observe that in regimes~D and~C, \eqref{eq:mean-sharp} asserts that $e^{-N\Psi(\lambda,k)}\bbE[e^{-kD_{N,\lambda}}]\to d(\delta)/\sH(\delta)$ at rate $O(1/N)$, whereas in regime~AF the leading factor may oscillate with $N$ through $\Theta_N(\delta)$, reflecting the quasi-periodic $N$-dependence of the antiferroelectric partition function~\cite{bleherliechty2010}.

\clearpage
\section{Geometry of the arctic curve and the cubic phase}
\label{sec:curve}

We now establish the geometric properties of the arctic curve~\eqref{eq:arc} and the cubic phase expansion used in Sections~\ref{sec:ldp}--\ref{sec:airy}. The main step is proving $y'(\lambda)>0$ on $J$, which rules out cusps, gives a strictly concave graph $x=g(y)$, and ensures positivity of the Airy scale $\chi=(\nu y'/2)^{1/3}$ in~\eqref{eq:scales}. Rather than differentiating~\eqref{eq:hN-asymp} three times, we express $v$ and $F'$ as expectations under a tilted spectral measure $\Qq_\xi$, reducing $y'>0$ uniformly across regimes~D, C, and~AF to a short convexity and sign-change argument. Anti-diagonal symmetry and endpoint asymptotics then yield the cubic expansion and KPZ scaling relations of Section~\ref{sec:cubic}.

\subsection{Concavity, symmetry, and endpoints}\label{sec:geometry}

Recall the spectral measure $\mu$ and its Laplace transform $\sM(z)=\int e^{zh}\,\rd\mu(h)$ from~\eqref{eq:mu}--\eqref{eq:laplace}, converging on $-\gp<\Re z<\gm$. For $0\le\xi<\gm$, let $\rd\Qq_\xi(h):=e^{\xi h}\,\rd\mu(h)/\sM(\xi)$, with expectation $\bbE_\xi$ and covariance $\Cov_\xi$, and set
\begin{equation}\label{eq:X-f}
	X=X(h):=e^{-\gp h},\qquad f_\beta(u):=\frac{1-u}{1-u^\beta}\quad\bigl(f_\beta(1):=1/\beta\bigr),\qquad \beta:=\frac{2\gamma}{\gp}>1.
\end{equation}
Since $\beta>1$, the factors $1-u$ and $1-u^\beta$ share the same sign with $|1-u|<|1-u^\beta|$ for $u\in(0,\infty)\setminus\{1\}$, while $f_\beta(1)=1/\beta\in(0,1)$, so $0<f_\beta<1$ on $(0,\infty)$. Moreover, direct differentiation yields
\[
 f_\beta''(u)=\frac{\beta u^{\beta-2}E(u)}{(u^\beta-1)^3},
 \qquad
 E(u):=(\beta-1)(u^{\beta+1}-1)-(\beta+1)(u^\beta-u).
\]
Since $E(1)=E'(1)=0$ and $E''(u)=\beta(\beta^2-1)(u-1)u^{\beta-2}$ has the sign of $u-1$, $E'(u)>0$ for $u\ne1$; thus $E(u)$ and $u^\beta-1$ share the sign of $u-1$ (with $f_\beta''(1)=(\beta^2-1)/(6\beta)>0$), so $f_\beta$ is strictly convex.

Whenever $0<\xi<\gm$, both $\xi$ and $\xi-\gp$ lie strictly inside $(-\gp,\gm)$, so $\bbE_\xi[|h|^j(1+X)]$ is locally bounded in $\xi$ for all $j\ge0$. Differentiating under the integral sign gives, for every measurable $f$ with $|f(h)|\le C(1+X)(1+|h|^j)$,
\begin{equation}\label{eq:dcov}
	\frac{\rd}{\rd\xi}\bbE_\xi[f(h)]=\bbE_\xi[hf(h)]-\bbE_\xi[h]\,\bbE_\xi[f(h)]=\Cov_\xi(h,f(h)).
\end{equation}

\begin{lm}\label{lm:tilted}
For every $\lambda>0$ with $\xi=\rho(\lambda)$, we have
\begin{equation*}
	v(\lambda)=\bbE_\xi[X],\qquad F'(\lambda)=\bbE_\xi[f_\beta(X)],\qquad \nu(\lambda)=-\frac{\Cov_\xi(h,X)}{\sM(\xi)}>0.
\end{equation*}
\end{lm}

\begin{proof}
\emph{Expressions for $v$ and $\nu$.}
With $\xi^*=\gm-\xi$ from~\eqref{eq:dual}, differentiating $\rho(\Lambda(\lambda))=\rho(\lambda)^*$ via $\rho'=1/(\sM\circ\rho)$ from~\eqref{eq:dlambda} gives $v(\lambda)=-\Lambda'(\lambda)=\sM(\xi^*)/\sM(\xi)$. Since $\gp+\gm=2\gamma$, we have $a(\xi^*)=s(\xi)=b(\xi-\gp)$ and $b(\xi^*)=s(2\gamma-\xi)=a(\xi-\gp)$, so $\sM(\xi^*)=\sM(\xi-\gp)$. By~\eqref{eq:laplace} at $z=\xi-\gp\in(-\gp,\gm)$,
\[
 v(\lambda)=\frac{1}{\sM(\xi)}\int e^{(\xi-\gp)h}\,\rd\mu(h)=\bbE_\xi[X],
 \qquad
 \nu(\lambda)=-v'(\lambda)=-\frac{1}{\sM(\xi)}\frac{\rd}{\rd\xi}\bbE_\xi[X]=-\frac{\Cov_\xi(h,X)}{\sM(\xi)},
\]
where the second equality uses~\eqref{eq:dcov}. Because $h\mapsto X(h)=e^{-\gp h}$ is strictly decreasing and $\Qq_\xi$ has infinite support, $\Cov_\xi(h,X)<0$ and hence $\nu(\lambda)>0$.

\emph{Integral representation for $F'$.}
Setting $\ct_{\sH}:=\sH'/\sH$, differentiating~\eqref{eq:hN-asymp}, and multiplying by $\rd\lambda/\rd\xi=\sM(\xi)$ gives $\sM(\xi)F'(\lambda)=\ct(\gp+\xi)-\ct(\xi)+\ct_{\sH}(\xi)-\ct_{\sH}(\gp+\xi)$. Since $X^\beta=e^{-2\gamma h}$, the identity $F'(\lambda)=\bbE_\xi[f_\beta(X)]$ is equivalent to
\begin{equation}\label{eq:Fprime-int}
	\ct(\gp+\xi)-\ct(\xi)+\ct_{\sH}(\xi)-\ct_{\sH}(\gp+\xi)
	=\int e^{\xi h}\,\frac{1-e^{-\gp h}}{1-e^{-2\gamma h}}\,\rd\mu(h).
\end{equation}

To verify~\eqref{eq:Fprime-int}, set $\rd\mu_0(h):=e^{-\alpha h}\,\rd\mu(h)$, which is an even measure in all three regimes. Using $\alpha+\gamma=\gp$ and multiplying numerator and denominator by $e^{\gamma h}$ turns $e^{(\xi+\alpha)h}(1-e^{-\gp h})/(1-e^{-2\gamma h})$ into $(e^{(\gp+\xi)h}-e^{\xi h})/(2\sinh(\gamma h))$. Averaging $h$ with $-h$ therefore writes the right-hand side of~\eqref{eq:Fprime-int} as $\mathcal J(\gp+\xi)-\mathcal J(\xi)$, where $\mathcal J(u):=\int\frac{\sinh(uh)}{2\sinh(\gamma h)}\,\rd\mu_0(h)$ for $0<u<2\gamma$. Here the values of the integrand at $h=0$ are all understood by continuity. It thus suffices to show that $\mathcal J(u)=\ct(u)-\ct_{\sH}(u)$ for $0<u<2\gamma$.

We start with the single integral identity
\[
 \mathcal J_A(u):=2\int_0^\infty\frac{\sinh(uz)}{e^{Az}-1}\,\rd z
 =\sum_{m=1}^\infty\Bigl(\frac{1}{Am-u}-\frac{1}{Am+u}\Bigr)
 =\frac{1}{u}-\frac{\pi}{A}\cot\frac{\pi u}{A},
 \qquad |\Re u|<A,
\]
obtained by expanding $(e^{Az}-1)^{-1}=\sum_{m\ge1}e^{-Amz}$, integrating term by term (justified by Fubini's theorem, as $|\sinh(uz)|e^{-Amz}\le C_u\min(z,1)\,e^{-(Am-|\Re u|)z}$), and using Euler's partial-fraction expansion for $\cot$.

In regime~C where $\rd\mu_0(h)=e^{-\gamma|h|}\,\rd h$, we have $e^{-\gamma z}/(2\sinh(\gamma z))=(e^{2\gamma z}-1)^{-1}$ for $z>0$, giving $\mathcal J(u)=\mathcal J_{2\gamma}(u)=\ct(u)-\ct_{\sH}(u)$. In regime~D where $\rd\mu_0(h)=\frac{\sinh((\pi-2\gamma)h/2)}{\sinh(\pi h/2)}\,\rd h$, we have
\[
 \frac{\sinh((\pi-2\gamma)z/2)}{2\sinh(\gamma z)\sinh(\pi z/2)}
 =\frac{e^{\pi z}-e^{2\gamma z}}{(e^{2\gamma z}-1)(e^{\pi z}-1)}
 =\frac{1}{e^{2\gamma z}-1}-\frac{1}{e^{\pi z}-1}
 \qquad \text{for } z>0,
\]
so $\mathcal J(u)=\mathcal J_{2\gamma}(u)-\mathcal J_\pi(u)=\cot u-\kappa\cot(\kappa u)=\ct(u)-\ct_{\sH}(u)$, since $2\gamma\le2\pi/3<\pi$ by~\eqref{eq:param}.

In regime~AF, where $\rd\mu_0=2\sum_{j\in\bbZ}e^{-2\gamma|j|}\delta_{2j}$, setting $\phi_u(h):=\frac{\sinh(uh)}{2\sinh(\gamma h)}e^{-\gamma|h|}$ (the even integrand of regime~C) gives $\mathcal J(u)=2\sum_{j\in\bbZ}\phi_u(2j)$, with Fourier transform
\[
 2\int_{\bbR}\phi_u(2t)\,e^{-2\pi\mathrm{i}kt}\,\rd t
 =\int_{\bbR}\phi_u(h)\cos(\pi kh)\,\rd h
 =\frac{\mathcal J_{2\gamma}(u+\mathrm{i}\pi k)+\mathcal J_{2\gamma}(u-\mathrm{i}\pi k)}{2},
\]
as $\sinh(uh)\cos(\pi kh)=\frac12(\sinh((u+\mathrm{i}\pi k)h)+\sinh((u-\mathrm{i}\pi k)h))$. Since $\mathcal J_{2\gamma}(u+\mathrm{i}\pi k)+\mathcal J_{2\gamma}(u-\mathrm{i}\pi k)=O(k^{-2})$ is summable and $t\mapsto 2\phi_u(2t)$ is continuous with exponential decay, the Poisson summation formula gives
\[
 \mathcal J(u)
 =\mathcal J_{2\gamma}(u)+\sum_{k=1}^\infty\bigl(\mathcal J_{2\gamma}(u+\mathrm{i}\pi k)+\mathcal J_{2\gamma}(u-\mathrm{i}\pi k)\bigr)
 =\coth u-\ct_{\sH}(u).
\]
Indeed, substituting $\mathcal J_{2\gamma}(w)=\frac1w-\kappa\cot(\kappa w)$, the first part sums to $\frac1u+\sum_{k\ge1}(\frac1{u+\mathrm{i}\pi k}+\frac1{u-\mathrm{i}\pi k})=\coth u$, while rewriting the factors of the Jacobi triple product~\cite[(20.5.1)]{dlmf} as $1-2\mathfrak q^{2k}\cos(2\kappa u)+\mathfrak q^{4k}=4\mathfrak q^{2k}\sin(\kappa(u+\mathrm{i}\pi k))\sin(\kappa(u-\mathrm{i}\pi k))$ (with $\mathfrak q=e^{-\pi\kappa}$) and taking $\frac{\rd}{\rd u}\log$ shows that the second part sums to $\ct_{\sH}(u)$.
\end{proof}

\begin{prop}\label{prop:geometry}
The functions $F,v,\nu,x,y$ are real-analytic on $J$, with $\nu>0$, $y'>0$, and $0<y<x<1$. The curve $\lambda\mapsto(x(\lambda),y(\lambda))$ is the graph $x=g(y)$ of a strictly concave function connecting $(F'(0),0)$ as $\lambda\downarrow0$ to $(1,y_*)$ as $\lambda\to\infty$, where $0<F'(0)<1$; it satisfies the identities and anti-diagonal symmetry
\begin{gather}
	F'=x-vy,\qquad F''=\nu y,\qquad x'=vy',\qquad g'(y)=v,\qquad g''(y)=-\frac{\nu}{y'}<0,\label{eq:geometry}\\
	\bigl(x(\Lambda(\lambda)),y(\Lambda(\lambda))\bigr)=\bigl(1-y(\lambda),1-x(\lambda)\bigr).\label{eq:reflection}
\end{gather}
On every compact subinterval of $J$, all derivatives of $F,v,\nu,x,y$, as well as $1/v$, $1/\nu$, and $1/y'$, are bounded.
\end{prop}

\begin{proof}
Real-analyticity on $J$ follows from~\eqref{eq:Lambda}, Theorem~\ref{thm:free-energy}, and~\eqref{eq:arc}, with $\nu>0$ by Lemma~\ref{lm:tilted}.

\emph{Strict monotonicity $y'>0$ and concavity.}
Differentiating $x=F'+vy$ from~\eqref{eq:arc} and using $v'=-\nu$ and $F''=\nu y$ immediately gives $x'=F''-\nu y+vy'=vy'$. To prove $y'>0$, note from Lemma~\ref{lm:tilted} and~\eqref{eq:dcov} that $\sM(\xi)F''(\lambda)=\Cov_\xi(h,f_\beta(X))$ and $-\sM(\xi)\nu(\lambda)=\Cov_\xi(h,X)<0$ for $\xi=\rho(\lambda)$, so $F''(\lambda)-y(\lambda)\nu(\lambda)=0$ reads
\begin{equation}\label{eq:cov}
 \Cov_\xi\bigl(h,f_\beta(X)\bigr)+y(\lambda)\,\Cov_\xi(h,X)=0.
\end{equation}
Fix $\lambda_0\in J$, set $\xi_0:=\rho(\lambda_0)$ and $(x_0,y_0):=(x(\lambda_0),y(\lambda_0))$, and define $r(h):=f_\beta(X(h))-x_0+y_0X(h)$. Since $\Cov_s(h,r)=\Cov_s(h,f_\beta(X))+y_0\Cov_s(h,X)$ for all $s\in(0,\gm)$ and $\rd\lambda/\rd\xi=\sM(\xi)$, differentiating~\eqref{eq:cov} in $\xi$ at $\xi=\xi_0$ gives $\sM(\xi_0)y'(\lambda_0)\Cov_{\xi_0}(h,X)=-\frac{\rd}{\rd s}\big|_{s=\xi_0}\Cov_s(h,r)$. At $s=\xi_0$, the two envelope equations yield
\begin{equation}\label{eq:r-moments}
	\bbE_{\xi_0}[r]=F'(\lambda_0)-x_0+y_0v(\lambda_0)=0,
	\qquad
	\bbE_{\xi_0}[hr]=\Cov_{\xi_0}(h,r)=0.
\end{equation}
Differentiating $\Cov_s(h,r)=\bbE_s[hr]-\bbE_s[h]\,\bbE_s[r]$ via~\eqref{eq:dcov} gives 
\[
	\frac{\rd}{\rd s}\Cov_s(h,r)=\Cov_s(h,hr)-\Var_s(h)\,\bbE_s[r]-\bbE_s[h]\,\Cov_s(h,r),
\]
which reduces at $s=\xi_0$ to $\bbE_{\xi_0}[h^2r]$ by~\eqref{eq:r-moments}.

Because $u\mapsto f_\beta(u)-x_0+y_0u$ is strictly convex on $(0,\infty)$ and $X(h)=e^{-\gp h}$ is strictly decreasing, $r$ has at most two real zeros. Since $\Qq_{\xi_0}$ has infinite support, $\bbE_{\xi_0}[r]=0$ forces $r$ to take both positive and negative values on $\supp(\Qq_{\xi_0})$, and $r$ cannot change sign only once at some $h_*$ (otherwise $(h-h_*)r(h)$ would have constant sign on $\supp(\Qq_{\xi_0})$, contradicting $\bbE_{\xi_0}[(h-h_*)r(h)]=0$ from~\eqref{eq:r-moments}). Hence $r$ changes sign at exactly two points $h_-<h_+$, staying negative on $(h_-,h_+)$ and positive outside $[h_-,h_+]$, so $(h-h_-)(h-h_+)r(h)\ge0$ everywhere with strict inequality on a set of positive $\Qq_{\xi_0}$-measure. By~\eqref{eq:r-moments},
\[
	y'(\lambda_0)=-\frac{\bbE_{\xi_0}[h^2r]}{\sM(\xi_0)\Cov_{\xi_0}(h,X)} = -\frac{\bbE_{\xi_0}[(h-h_-)(h-h_+)r(h)]}{\sM(\xi_0)\Cov_{\xi_0}(h,X)}>0, 
\]
 since $\sM(\xi_0)>0$ and $\Cov_{\xi_0}(h,X)<0$. Finally, since $x,y$ are real-analytic on $J$ and $y'>0$, the inverse function theorem implies that $y^{-1}$ and hence $g:=x\circ y^{-1}$ are real-analytic, with $g'(y)=x'/y'=v$ and $g''(y)=v'/y'=-\nu/y'<0$, proving~\eqref{eq:geometry} and strict concavity.

\emph{Anti-diagonal symmetry.}
For $\lambda\in J$ with $\xi=\rho(\lambda)$, we have $\xi^*=\gm-\xi=\rho(\Lambda(\lambda))$ by~\eqref{eq:dual}. Since $\gp+\gm=2\gamma$ and $\sH(2\gamma-z)=\sH(z)$, we have
\[
\sH(\xi^*)=\sH(\gp+\xi),\quad \sH(\gp+\xi^*)=\sH(\xi),\quad s(\xi^*)=a(\xi), \quad s(\xi)=a(\xi^*).
\]
 Adding~\eqref{eq:hN-asymp} at $\xi$ and $\xi^*$ via $b(\xi)/a(\xi)=(b/a)e^\lambda$ and $b(\xi^*)/a(\xi^*)=(b/a)e^{\Lambda(\lambda)}$ from~\eqref{eq:lambda-xi} gives
\begin{equation}\label{eq:F-duality}
	F(u)+F(\Lambda(u))=u+\Lambda(u)+C_0,\qquad C_0:=2\log\frac{\sH(\gp)}{a},\qquad u\in J.
\end{equation}
Because $\Lambda$ is an involution,~\eqref{eq:F-duality} is equivalent to $\Phi_{x,y}(u)+\Phi_{1-y,1-x}(\Lambda(u))=C_0$ for all $(x,y)$ and $u\in J$. Since $\Lambda'(u)\ne0$, the double-root condition $\Phi'_{x,y}(\lambda)=\Phi''_{x,y}(\lambda)=0$ holds if and only if $\Phi'_{1-y,1-x}(\Lambda(\lambda))=\Phi''_{1-y,1-x}(\Lambda(\lambda))=0$. As $\nu\ne0$, the linear system~\eqref{eq:double-root} determines $(x,y)$ uniquely, establishing~\eqref{eq:reflection}.

\emph{Endpoint constraints and uniform bounds.}
As $\lambda\downarrow0$, $F''(\lambda)$ stays bounded by Theorem~\ref{thm:free-energy} while $v(\lambda)\sim\lambda^{-1}$ and $\nu(\lambda)\sim\lambda^{-2}$ by~\eqref{eq:Lambda}, forcing $y(\lambda)=F''(\lambda)/\nu(\lambda)=O(\lambda^2)\to0$ and $v(\lambda)y(\lambda)=O(\lambda)\to0$. Since $0<f_\beta<1$, dominated convergence in $F'(\lambda)=\bbE_\xi[f_\beta(X)]$ gives $x(\lambda)\to F'(0)=\bbE_0[f_\beta(X)]\in(0,1)$ as $\lambda\downarrow 0$. Sending $\lambda\to\infty$ (so that $\Lambda(\lambda)\downarrow0$) in~\eqref{eq:reflection} then gives $(x(\lambda),y(\lambda))\to(1,1-F'(0))=(1,y_*)$.

Because $y$ increases strictly from $0$ and $F',v>0$, we have $x,y>0$ on $J$, and~\eqref{eq:reflection} implies $x,y<1$. Whenever $v(\lambda)\ge1$, we immediately have $x-y=F'+(v-1)y>0$; if instead $v(\lambda)<1$, differentiating $\Lambda(\Lambda(\lambda))=\lambda$ gives $v(\Lambda(\lambda))=1/v(\lambda)>1$, so~\eqref{eq:reflection} yields $x(\lambda)-y(\lambda)=x(\Lambda(\lambda))-y(\Lambda(\lambda))>0$. Thus we always have $0<y<x<1$, as claimed. Finally, on any compact subinterval of $J$, real-analyticity and positivity of $v,\nu,y'$ give uniform bounds for all derivatives of $F,v,\nu,x,y$ and for $1/v,1/\nu,1/y'$.
\end{proof}

\subsection{The cubic phase and the scaling constants}\label{sec:cubic}

Recall the phase function $\Phi_{x,y}(u)=F(u)-xu-y\Lambda(u)$ from~\eqref{eq:envelope}, together with $\psi(\lambda,k)=\Lambda(\lambda+k)-\Lambda(\lambda)$ from~\eqref{eq:tilt} and $\Psi(\lambda,k)=F(\lambda+k)-F(\lambda)-k$ from Theorem~\ref{thm:mean}. For $\lambda\in J$, define the \emph{centered phase} at $(x(\lambda),y(\lambda))$ by
\begin{equation}\label{eq:Upsilon}
	\Upsilon_\lambda(k):=\Phi_{x(\lambda),y(\lambda)}(\lambda+k)-\Phi_{x(\lambda),y(\lambda)}(\lambda)=\Psi(\lambda,k)+\bigl(1-x(\lambda)\bigr)k-y(\lambda)\,\psi(\lambda,k).
\end{equation}

\begin{prop}\label{prop:cubic}
For all $\lambda,\lambda+k\in J$,
\begin{equation*}
	\Upsilon_\lambda(k)=\int_0^k(k-z)\,\nu(\lambda+z)\bigl(y(\lambda+z)-y(\lambda)\bigr)\,\rd z,
\end{equation*}
so $\Upsilon_\lambda(k)$ has the same sign as $k$. Uniformly for $\lambda$ in any compact interval $I\Subset J$ and small $|k|$, we have
\begin{equation}\label{eq:cubic}
	\Upsilon_\lambda(k)=\tfrac13\chi(\lambda)^3k^3+O(k^4),
	\qquad
	\Phi_{x(\lambda),y(\lambda)}(\lambda+k)-\Phi_{x(\lambda),y(\lambda)}(\lambda-k)=\tfrac23\chi(\lambda)^3k^3+O(k^5).
\end{equation}
\end{prop}

\begin{proof}
Differentiating~\eqref{eq:Upsilon} with respect to $k$ and using~\eqref{eq:geometry} gives $\Upsilon_\lambda'(k)=F'(\lambda+k)-x(\lambda)+y(\lambda)\,v(\lambda+k)$ and $\Upsilon_\lambda''(k)=F''(\lambda+k)-y(\lambda)\,\nu(\lambda+k)=\nu(\lambda+k)(y(\lambda+k)-y(\lambda))$, with $\Upsilon_\lambda(0)=\Upsilon_\lambda'(0)=0$. Integrating $\Upsilon_\lambda''$ twice then gives the desired integral representation. Since $\nu>0$ and $y$ is strictly increasing, $(k-z)(y(\lambda+z)-y(\lambda))>0$ for all $z$ strictly between $0$ and $k$, so $\Upsilon_\lambda(k)$ shares the sign of $k$.

Next, $\Upsilon_\lambda'''(0)=\nu(\lambda)y'(\lambda)=2\chi(\lambda)^3$ by~\eqref{eq:scales}, so Taylor's theorem gives the first expansion in~\eqref{eq:cubic}, uniformly on compact $I\Subset J$ by Proposition~\ref{prop:geometry}. For $\Phi_{x(\lambda),y(\lambda)}(\lambda+k)-\Phi_{x(\lambda),y(\lambda)}(\lambda-k)=\Upsilon_\lambda(k)-\Upsilon_\lambda(-k)$, all even powers of $k$ cancel and the linear term vanishes, leaving $\frac23\chi(\lambda)^3k^3+O(k^5)$.
\end{proof}

Geometrically, $\Upsilon_\lambda'(k)=\ell_{\lambda+k}(y(\lambda))-g(y(\lambda))\ge0$ is the horizontal gap at height $y(\lambda)$ between the arctic curve and the tangent line of parameter $\lambda+k$, with leading behavior $\frac12\nu(\lambda)y'(\lambda)k^2=\chi(\lambda)^3k^2$ as $k\to0$.

Finally, evaluating $x,y,v,\nu,\chi,\tau$ at $\lambda$, under the rescaling $(\tau N^{2/3},\chi N^{1/3})$ in~\eqref{eq:Y}, a walk of step variance $\nu$ has limiting variance $\nu\tau/\chi^2$ per unit time, while the tangent-centered arctic curve has quadratic coefficient $g''(y)\tau^2/(2\chi)$. Matching the diffusivity $2$ and parabolic drift $-t^2$ of the parabolic Airy line ensemble therefore imposes
\begin{equation}\label{eq:scale-balance}
	\nu\tau=2\chi^2,\qquad \frac{g''(y)\tau^2}{2\chi}=-1.
\end{equation}
By~\eqref{eq:geometry}, \eqref{eq:scale-balance} is equivalent to~\eqref{eq:scales}, and Taylor expansion gives, uniformly for bounded $t$ and $\lambda\in I$,
\begin{equation}\label{eq:parabola}
	\frac{N g(y+\tau N^{-1/3}t)-Nx-v\tau N^{2/3}t}{\chi N^{1/3}}=-t^2+O(N^{-1/3}).
\end{equation}

\clearpage
\section{Upper-tail large deviations}
\label{sec:ldp}

As a direct application of the asymptotics of the probe Laplace transform $\bbE[e^{-kD_{N,\lambda}}]$ obtained in Section~\ref{sec:asymptotics}, we establish the speed-$N$ upper-tail large-deviation principle (LDP) for the outermost path $R_N$. As we will note at the end of the section, the edge expansion of the resulting rate function also illustrates the upper-tail behavior of the Tracy--Widom fluctuations discussed later.

Recall from~\eqref{eq:Dl} and Lemma~\ref{lm:compare}(i) that, for all $k>0$,
\begin{equation}
	e^{-k}\max_{0\le r<N}e^{k(R_N(r+1)-\Sigma_r)}
	\le e^{k(N-D_{N,\lambda})}
	\le \max_{0\le r<N}e^{k(R_N(r+1)-\Sigma_r)}.
\end{equation}
Hence the asymptotics of $\bbE[e^{-kD_{N,\lambda}}]$ directly control the expectation of the maximum of $N$ positive terms indexed by the rows. Replacing this maximum by the sum over all $N$ rows costs at most a factor of $N$, negligible on the speed-$N$ logarithmic scale. Thus
\begin{equation}\label{eq:probe-max}
\begin{aligned}
	e^{-k}\frac{1}{N}\sum_{r=0}^{N-1}e^{k(R_N(r+1)-\Sigma_r)}
	\le e^{k(N-D_{N,\lambda})}\le \sum_{r=0}^{N-1}e^{k(R_N(r+1)-\Sigma_r)}.
\end{aligned}
\end{equation}
Averaging out the probe walk using $\bbE_W[e^{-k\Sigma_r}]=e^{r\psi(\lambda,k)}$ from~\eqref{eq:tilt} converts the expectation of the sum above into a weighted sum of single-row Laplace transforms:
\begin{equation*}
	\bbE\Bigl[\sum_{r=0}^{N-1}e^{k(R_N(r+1)-\Sigma_r)}\Bigr]
	=\sum_{r=0}^{N-1}e^{hr}\,\bbE\bigl[e^{kR_N(r+1)}\bigr],
\end{equation*}
where $h:=\psi(\lambda,k)=\Lambda(\lambda+k)-\Lambda(\lambda)<0$. We further normalize the right-hand side above by $1/N$ and view the row average as an expectation over a random row $U_N$ uniformly chosen from $\{0,\dots,N-1\}$ independently of $\sigma$. Writing $\Pi_N$ for the joint law of $(X_N,T_N):=(R_N(U_N+1)/N,\,U_N/N)$, we introduce the joint scaled cumulant generating function (CGF)
\begin{equation}\label{eq:grand-canonical}
	Q_N(k,h):=\frac1N\log\bbE\bigl[e^{N(kX_N+hT_N)}\bigr]
	=\frac1N\log\biggl(\frac1N\sum_{r=0}^{N-1}e^{hr}\,\bbE\bigl[e^{kR_N(r+1)}\bigr]\biggr),
	\qquad k>0,\ h<0 .
\end{equation}
Here $k>0$ tilts the column $X_N$ eastward into the frozen corner, while $h<0$ weights the row $T_N$ to determine which row dominates the sum. 

To carry out a G\"artner--Ellis type tilting argument for every point $(x,y)$ in the open frozen corner $\{(x,y):0<y<y_*,\ g(y)<x<1\}$, we need the limiting CGF $Q=\lim_{N\to\infty}Q_N$ to be differentiable on $\{k>0,\ h<0\}$ and its gradient map $(k,h)\mapsto\nabla Q(k,h)$ to be a bijection onto the open frozen corner. The next lemma establishes both properties, identifies the inverse map $(x,y)\mapsto(k,h)$ via the two tangent lines to the arctic curve through $(x,y)$, and matches the Legendre transform of $Q$ with~\eqref{eq:rate}; monotonicity of $R_N$ will then extract the fixed-row upper tail from $\Pi_N$.

\begin{lm}\label{lm:joint}
The limiting CGF $Q(k,h):=\lim_{N\to\infty}Q_N(k,h)$ exists on $\{k>0,\ h<0\}$ (with the limit being locally uniform) and is real-analytic: for every $k>0$ and $h<0$, there exists a unique $\lambda>0$ such that
\begin{equation}\label{eq:joint}
	h=\psi(\lambda,k)=\Lambda(\lambda+k)-\Lambda(\lambda),
	\qquad
	Q(k,h)=F(\lambda+k)-F(\lambda).
\end{equation}
Moreover, the gradient map $(k,h)\mapsto\nabla Q(k,h)$ is a bijection from $\{k>0,\ h<0\}$ onto the open frozen corner $\{(x,y):0<y<y_*,\ g(y)<x<1\}$. Explicitly, setting $u_-=\lambda$ and $u_+=\lambda+k$, the map is given by
\begin{equation}\label{eq:gradient}
	\partial_hQ=\frac{F'(u_+)-F'(u_-)}{v(u_-)-v(u_+)}=:y,
	\qquad
	\partial_kQ=\ell_{u_-}(y)=\ell_{u_+}(y)=:x,
\end{equation}
where $\ell_u(y)=F'(u)+v(u)y$ is the tangent line~\eqref{eq:tangent-height}. Conversely, for every $(x,y)$ in the open frozen corner (with $\lambda_y\in J$ the unique parameter satisfying $y(\lambda_y)=y$), the equation $\ell_u(y)=x$ has precisely two roots
\begin{equation}\label{eq:roots-intro}
	0<u_-<\lambda_y<u_+<\infty,\qquad \ell_{u_-}(y)=\ell_{u_+}(y)=x ,
\end{equation}
the inverse of $\nabla Q$ is $(x,y)\mapsto(u_+-u_-,\Lambda(u_+)-\Lambda(u_-))$, and the Legendre transform of $Q$ recovers~\eqref{eq:rate}:
\begin{equation}\label{eq:rate-closed}
	kx+hy-Q(k,h)=(u_+-u_-)x+y\bigl[\Lambda(u_+)-\Lambda(u_-)\bigr]-F(u_+)+F(u_-)=I_y(x).
\end{equation}
\end{lm}

\begin{proof}
We start by checking~\eqref{eq:joint}. For fixed $k>0$, the real-analytic function $\psi(\lambda,k)=\Lambda(\lambda+k)-\Lambda(\lambda)$ has derivative $\partial_\lambda\psi(\lambda,k)=v(\lambda)-v(\lambda+k)>0$ (since $v'=-\nu<0$) and increases from $-\infty$ to $0$ on $(0,\infty)$ (since $\Lambda(0+)=+\infty$ and $\Lambda(\infty)=0$). Hence $h=\psi(\lambda,k)$ admits a unique solution $\lambda=\lambda(k,h)>0$ for every $k>0$ and $h<0$, and $\lambda(k,h)$ is real-analytic by the implicit function theorem. Taking expectations in~\eqref{eq:probe-max} and substituting~\eqref{eq:grand-canonical} gives
\begin{equation}\label{eq:max-sum}
	e^{-k}e^{NQ_N(k,h)}
	\le e^{kN}\bbE\bigl[e^{-kD_{N,\lambda}}\bigr]
	\le N e^{NQ_N(k,h)}.
\end{equation}
Taking $\frac1N\log$ and applying Theorem~\ref{thm:mean}(i) gives the second identity in~\eqref{eq:joint}, locally uniformly since $(k,h)\mapsto(\lambda,k)$ maps compact subsets of $\{k>0,\ h<0\}$ to compact subsets of $\mathscr D=\{(\lambda,k):\lambda>0,\ \lambda+k>0\}$. Since $F$ is analytic on $(0,\infty)$ by Theorem~\ref{thm:free-energy}, $Q$ is real-analytic.

Setting $u_-=\lambda$ and $u_+=\lambda+k$, implicit differentiation of the first identity in~\eqref{eq:joint} via $\Lambda'=-v$ yields
\begin{equation*}
	\partial_h\lambda=\frac{1}{v(u_-)-v(u_+)},
	\qquad
	\partial_k\lambda=\frac{v(u_+)}{v(u_-)-v(u_+)}.
\end{equation*}
Differentiating $Q(k,h)=F(\lambda+k)-F(\lambda)$ then gives
\begin{align*}
	\partial_h Q&=\bigl(F'(u_+)-F'(u_-)\bigr)\,\partial_h\lambda
	=\frac{F'(u_+)-F'(u_-)}{v(u_-)-v(u_+)}=:y,\\
	\partial_k Q&=F'(u_+)+\bigl(F'(u_+)-F'(u_-)\bigr)\,\partial_k\lambda
	=F'(u_+)+v(u_+)\,y=\ell_{u_+}(y),
\end{align*}
which also equals $\ell_{u_-}(y)$ by the definition of $y$, proving~\eqref{eq:gradient}.

To see~\eqref{eq:roots-intro}, note that by~\eqref{eq:geometry}, for every $y\in\bbR$,
\begin{equation*}
	\partial_u\ell_u(y)=F''(u)-\nu(u)y=\nu(u)\bigl(y(u)-y\bigr).
\end{equation*}
For $0<y<y_*$, Proposition~\ref{prop:geometry} gives a unique $\lambda_y\in J$ with $y(\lambda_y)=y$, so $u\mapsto\ell_u(y)$ decreases strictly on $(0,\lambda_y]$ to $\ell_{\lambda_y}(y)=g(y)$ and increases strictly on $[\lambda_y,\infty)$. As $u\downarrow0$, $\ell_u(y)\to+\infty$ since $v(u)\sim u^{-1}$; as $u\to\infty$, $v(u)\to0$ and $F'(u)=x(u)-v(u)y(u)\to1$, so $\ell_u(y)\to1$. Thus for every $g(y)<x<1$, $\ell_u(y)=x$ has precisely two roots $0<u_-<\lambda_y<u_+<\infty$, establishing~\eqref{eq:roots-intro}.

Combining~\eqref{eq:joint}--\eqref{eq:roots-intro} implies the bijectivity of $\nabla Q$ onto the open frozen corner. To see this, we factor the map $(k,h)\mapsto \nabla Q(k,h)$ through $(u_-,u_+)=(\lambda,\lambda+k)$ as
\begin{equation*}
	\{k>0,\ h<0\}
	\;\longrightarrow\;
	\{0<u_-<u_+<\infty\}
	\;\longrightarrow\;
	\mathcal C:=\{(x,y):0<y<y_*,\ g(y)<x<1\}.
\end{equation*}
By~\eqref{eq:joint}, the first map $(k,h)\mapsto(\lambda,\lambda+k)$ is bijective with inverse $(u_-,u_+)\mapsto(u_+-u_-,\Lambda(u_+)-\Lambda(u_-))$ since $\Lambda$ is strictly decreasing. By~\eqref{eq:gradient}, the second map sends $(u_-,u_+)$ to the intersection point $(x,y)$ of the tangent lines $x=\ell_{u_-}(y)$ and $x=\ell_{u_+}(y)$. Applying Rolle's theorem to $u\mapsto\ell_u(y)$ on $[u_-,u_+]$ gives $u_0\in(u_-,u_+)$ with $y=y(u_0)\in(0,y_*)$, so $u_-<\lambda_y<u_+$, and strict monotonicity of $\ell_u(y)$ on $(\lambda_y,\infty)$ yields $g(y)<x=\ell_{u_+}(y)<1$. Hence this map has image in $\mathcal C$. Moreover, for any $(x,y)\in\mathcal C$, a pair $(u_-,u_+)$ with $0<u_-<u_+<\infty$ maps to $(x,y)$ if and only if $\ell_{u_-}(y)=\ell_{u_+}(y)=x$, which by~\eqref{eq:roots-intro} has a unique solution. Both maps are therefore bijections, and so is their composition. This also gives the form of the inverse of $\nabla Q$.

Finally, by~\eqref{eq:Phi-prime} we have $x-\ell_u(y)=-\Phi'_{x,y}(u)$. Integrating~\eqref{eq:rate} over $[u_-,u_+]$ and using~\eqref{eq:envelope} gives
\begin{equation*}
	I_y(x)=\Phi_{x,y}(u_-)-\Phi_{x,y}(u_+)
	=(u_+-u_-)x+y\bigl[\Lambda(u_+)-\Lambda(u_-)\bigr]-F(u_+)+F(u_-),
\end{equation*}
which equals $kx+hy-Q(k,h)$ by~\eqref{eq:joint}, establishing~\eqref{eq:rate-closed}.
\end{proof}
We now prove the upper-tail large-deviation principle. By the reflection symmetries of Section~\ref{sec:symmetries}, it suffices to consider the south-east corner.
\begin{proof}[Proof of Theorem~\ref{thm:ldp}]
\emph{Upper bound.}
Given $(x,y)$ in the open frozen corner, let $u_\pm=u_\pm(x,y)$ be the two roots given by~\eqref{eq:roots-intro} and set $k=u_+-u_->0$ and $h=\Lambda(u_+)-\Lambda(u_-)<0$. Markov's inequality gives
\begin{equation*}
	\prob\bigl(R_N(s_N)\ge r_N\bigr)\le e^{-kr_N}\bbE\bigl[e^{kR_N(s_N)}\bigr]
	\le N\exp\bigl(NQ_N(k,h)-kr_N-h(s_N-1)\bigr),
\end{equation*}
where in the second inequality we bound the single Laplace transform of row $s_N$ by the sum over all rows. Taking $\tfrac{1}{N}\log$ and sending $N\to\infty$, by Lemma~\ref{lm:joint} we have
\begin{equation*}
	\limsup_{N\to\infty}\frac{1}{N}\log\prob\bigl(R_N(s_N)\ge r_N\bigr)\le Q(k,h)-kx-hy=-I_y(x).
\end{equation*}

\emph{Lower bound.}
We follow the G\"artner--Ellis exponential-tilting proof locally on $\{k>0,\ h<0\}$. Fix $(x,y)$ in the open frozen corner, let $(k,h)=(\nabla Q)^{-1}(x,y)\in\{k>0,\ h<0\}$ be given by Lemma~\ref{lm:joint} (so $\partial_k Q(k,h)=x$ and $\partial_h Q(k,h)=y$), and define the tilted law $\widehat\Pi_N^{k,h}$ on $\bbR^2$ by
\begin{equation*}
	\frac{\rd\widehat\Pi_N^{k,h}}{\rd\Pi_N}(z,t)=\exp\bigl(N\bigl(kz+ht-Q_N(k,h)\bigr)\bigr).
\end{equation*}
We first show that $\widehat\Pi_N^{k,h}$ concentrates around $(x,y)$. For any $\varepsilon>0$ and $q>0$, Markov's inequality gives
\begin{equation*}
	\widehat\Pi_N^{k,h}\bigl(\{z\ge x+\varepsilon\}\bigr)
	\le e^{-qN(x+\varepsilon)}\int e^{qNz}\,\rd\widehat\Pi_N^{k,h}(z,t)
	=\exp\Bigl(N\bigl[Q_N(k+q,h)-Q_N(k,h)-q(x+\varepsilon)\bigr]\Bigr).
\end{equation*}
Taking $\tfrac1N\log$ and sending $N\to\infty$, by Lemma~\ref{lm:joint} we have
\begin{equation*}
	\limsup_{N\to\infty}\frac1N\log\widehat\Pi_N^{k,h}\bigl(\{z\ge x+\varepsilon\}\bigr)
	\le Q(k+q,h)-Q(k,h)-q(x+\varepsilon).
\end{equation*}
Since $\partial_k Q(k,h)=x$, the right-hand side is $-q\varepsilon+o(q)<0$ for small $q>0$, so $\widehat\Pi_N^{k,h}(\{z\ge x+\varepsilon\})\to0$. Choosing small $q<0$ (with $k+q>0$) similarly yields $\widehat\Pi_N^{k,h}(\{z\le x-\varepsilon\})\to0$, and applying the same argument in the second coordinate via $Q_N(k,h+q)$ (with $h+q<0$) gives $\widehat\Pi_N^{k,h}(\{|t-y|\ge\varepsilon\})\to0$. Thus $\widehat\Pi_N^{k,h}(B_\varepsilon(x,y))\to1$ for the open rectangle $B_\varepsilon(x,y):=\{(z,t):|z-x|<\varepsilon,\ |t-y|<\varepsilon\}$.

Since $kz+ht\le kx+hy+\varepsilon(k+|h|)$ on $B_\varepsilon(x,y)$, by the definition of $\widehat\Pi_N^{k,h}$ we have
\begin{equation*}
	\Pi_N\bigl(B_\varepsilon(x,y)\bigr)
	\ge\exp\Bigl(N\bigl[Q_N(k,h)-kx-hy-\varepsilon(k+|h|)\bigr]\Bigr)\,\widehat\Pi_N^{k,h}\bigl(B_\varepsilon(x,y)\bigr).
\end{equation*}
Taking $\tfrac1N\log$ and sending $N\to\infty$, by Lemma~\ref{lm:joint} and $\widehat\Pi_N^{k,h}(B_\varepsilon(x,y))\to1$ we obtain
\begin{equation}\label{eq:joint-lower}
	\liminf_{N\to\infty}\frac1N\log\Pi_N\bigl(B_\varepsilon(x,y)\bigr)
	\ge Q(k,h)-kx-hy-\varepsilon(k+|h|)
	=-I_y(x)-\varepsilon(k+|h|).
\end{equation}

To pass from the uniform row $U_N+1$ back to the deterministic row $s_N$, pick a nearby point $(x',y')$ in the open frozen corner with $x'>x$ and $y'<y$. For $0<\varepsilon<\min\{x'-x,\,y-y'\}$ and all sufficiently large $N$, the event $\{(X_N,T_N)\in B_\varepsilon(x',y')\}$ implies both $U_N+1\le s_N$ and $R_N(U_N+1)\ge r_N$. Monotonicity of $R_N$ therefore gives
\begin{equation*}
	\prob\bigl(R_N(s_N)\ge r_N\bigr)\ge\Pi_N\bigl(B_\varepsilon(x',y')\bigr).
\end{equation*}
Applying~\eqref{eq:joint-lower} at $(x',y')$ and letting first $\varepsilon\downarrow0$ and then $(x',y')\to(x,y)$ gives
\begin{equation*}
	\liminf_{N\to\infty}\frac1N\log\prob\bigl(R_N(s_N)\ge r_N\bigr)\ge -I_y(x).
\end{equation*}
Here we use the continuity of $I_y(x)$ in $(x,y)$ on the open frozen corner: since $\ell_u(y)-x$ is real-analytic with $\partial_u\ell_{u_-}(y)<0<\partial_u\ell_{u_+}(y)$, the implicit function theorem shows that $(x,y)\mapsto u_\pm(x,y)$ are real-analytic, and hence so is $I_y(x)$ by~\eqref{eq:rate-closed}. Together with the upper bound, this establishes~\eqref{eq:ldp}. Finally, since~\eqref{eq:ldp} holds for all sequences $(r_N/N,s_N/N)\to(x,y)$ and $I_y(x)$ is continuous, the convergence in ~\eqref{eq:ldp} is uniform convergence on compact subsets of the open frozen corner by a standard subsequence argument.
\end{proof}

\begin{rmk}\label{rmk:edge}
Fix $\lambda_0\in J$ and set $y_0=y(\lambda_0)$, $x_0=g(y_0)$, $\chi_0=\chi(\lambda_0)$. By Section~\ref{sec:cubic}, $\ell_{\lambda_0+t}(y_0)-x_0=\Upsilon'_{\lambda_0}(t)=\chi_0^3t^2+O(t^3)$ as $t\to0$, so for small $d>0$ the two roots of $\ell_u(y_0)=x_0+d$ satisfy $u_\pm-\lambda_0=\pm\sqrt{d/\chi_0^3}+O(d)$. Substituting into~\eqref{eq:rate} gives
\begin{equation}\label{eq:edge-expansion}
	I_{y_0}(x_0+d)
	=\int_{-\sqrt{d/\chi_0^3}}^{\sqrt{d/\chi_0^3}}\bigl(d-\chi_0^3t^2\bigr)\,\rd t+O(d^2)
	=\frac{4}{3\chi_0^{3/2}}\,d^{3/2}+O(d^2)\qquad \text{as }d\downarrow0.
\end{equation}
Evaluating $NI_{y_0}(x_0+d)$ at the fluctuation scale $d=\chi_0MN^{-2/3}$ yields $\frac43M^{3/2}+O(M^2N^{-1/3})$ for $M=o(N^{2/3})$, matching the leading right-tail exponent $-\log(1-F_2(M))\sim\frac43M^{3/2}$ of the GUE Tracy--Widom distribution.
\end{rmk}

\clearpage
\section{Fluctuation-scale tail bounds and the arctic curve theorem}
\label{sec:tails}

In Section~\ref{sec:ldp}, we used the probe asymptotics from Theorem~\ref{thm:mean}(i) at fixed positive tilts $k>0$ to study macroscopic excursions of $R_N$ into the frozen corner. We now move forward to the fluctuation scale $|k|\asymp N^{-1/3}$, where the sharper small-tilt asymptotics of Theorem~\ref{thm:mean}(ii) apply to both signs of $k$, to prove the quantitative upper- and lower-tail bounds of Theorem~\ref{thm:tails}, deduce the arctic curve theorem, and establish the top-path height bounds needed for Section~\ref{sec:tightness-bg}.

Throughout this section, $I\Subset J$ denotes a fixed compact interval, and we fix a slightly larger compact interval $I'\Subset J$ containing $I$ in its interior. Unless stated otherwise, all estimates hold uniformly for $\lambda\in I$ (and by the same argument on $I'$ as well), with $x,y,v,\nu,\chi,\tau$ evaluated at $\lambda$, so that $x=g(y)=\ell_\lambda(y)=F'(\lambda)+vy$. Recalling the tangent line $\ell_\lambda$ from~\eqref{eq:tangent-height}, we denote the macroscopic tangent line to the arctic curve at $(Nx,Ny)$ by
\begin{equation}\label{eq:tangent-line}
	T_{N,\lambda}(s):=N\ell_\lambda(s/N)=Nx+v\,(s-Ny)=NF'(\lambda)+vs,\qquad 0\le s\le N.
\end{equation}

\subsection{Upper-tail bounds}\label{sec:upper-tails}

We first control the upper tail of the outermost path relative to $T_{N,\lambda}$ using positive tilts $k=2\theta>0$ on the scale $N^{-1/3}$. We will choose the two probe parameters symmetrically around $\lambda$ to cancel the even powers in the phase expansion~\eqref{eq:cubic} and produce the sharp Tracy--Widom exponent $-\frac43M^{3/2}$ (cf.~\cite[Theorem~2.2]{ejs2020}, where similar ideas were used). To obtain this sharp bound simultaneously across all rows $0\le s\le N$, we shift the symmetry center slightly from $\lambda$ to a parameter $m=m(\lambda,\theta)$ so that, for the probe walk with increment law $\pi_{m-\theta}$, the effective slope $-\psi(m-\theta,2\theta)/(2\theta)$ coming from the Laplace transform $\bbE_W[e^{-2\theta\Sigma_s}]=e^{s\psi(m-\theta,2\theta)}$ matches the tangent slope $v=v(\lambda)$ identically.

More specifically, fix $\theta>0$ small enough such that $[\lambda-2\theta,\lambda+2\theta]\subset I'$ for all $\lambda\in I$ and $2\theta<k_{I'}$, where $k_{I'}$ is the threshold in Theorem~\ref{thm:mean}(ii). Consider the function
\begin{equation*}
	u\longmapsto\psi(u-\theta,2\theta)=\Lambda(u+\theta)-\Lambda(u-\theta),
	\qquad u\in[\lambda-\theta,\lambda+\theta].
\end{equation*}
Its derivative is $v(u-\theta)-v(u+\theta)>0$ (since $v'=-\nu<0$), and by the mean value theorem and strict monotonicity of $v$,
\begin{equation*}
	\psi(\lambda-2\theta,2\theta)=\Lambda(\lambda)-\Lambda(\lambda-2\theta)
	<-2\theta v(\lambda)
	<\Lambda(\lambda+2\theta)-\Lambda(\lambda)=\psi(\lambda,2\theta).
\end{equation*}
Hence there is a unique $m=m(\lambda,\theta)\in(\lambda-\theta,\lambda+\theta)$ solving
\begin{equation}\label{eq:slope-match}
	\psi(m-\theta,2\theta)=-2\theta v(\lambda).
\end{equation}
Expanding $\Lambda(m\pm\theta)$ around $m$ gives $\psi(m-\theta,2\theta)=-2\theta v(m)+O(\theta^3)$, so $v(m)-v(\lambda)=O(\theta^2)$. Since $\nu=-v'$ is bounded away from zero on $I'$, we obtain
\begin{equation*}
	m=\lambda+O(\theta^2)
\end{equation*}
uniformly for $\lambda\in I$. Thus the shifted endpoints $m\pm\theta$ remain symmetric around $\lambda$ up to $O(\theta^2)$ and stay inside $I'$, preserving the $O(\theta^5)$ cancellation in the phase expansion while eliminating the residual row dependence in Lemma~\ref{lm:compare}(ii): by~\eqref{eq:slope-match} and $T_{N,\lambda}(s)=N(x-vy)+vs$, the $s$-dependent terms in its exponent simplify to
\begin{equation}\label{eq:row-cancel}
	2\theta\Rb(s)+s\psi(m-\theta,2\theta)
	=2\theta\bigl(\Rb(s)-vs\bigr)
	=2\theta\bigl(\Rb(s)-T_{N,\lambda}(s)\bigr)+2\theta N(x-vy)
\end{equation}
for every $0\le s\le N$.  Substituting this into Lemma~\ref{lm:compare}(ii) therefore bounds $\exp\bigl(2\theta(\Rb(s)-T_{N,\lambda}(s))\bigr)$ from above by a multiple of $\bbE_W[e^{-2\theta D_{N,m-\theta}}\mid\sigma]$ independent of $s$, allowing us to obtain the sharp upper-tail estimates for the maximum over all rows $0\le s\le N$ in the next proposition.

\begin{prop}\label{prop:upper}
There exist constants $C,c,\varepsilon>0$ such that, for all $N\ge1$ and all $\lambda\in I$,
\begin{enumerate}[(i)]
\item if $0<M\le\varepsilon N^{2/3}$, then
\begin{equation*}
	\prob\Bigl(\max_{0\le s\le N}\bigl\{\Rb(s)-T_{N,\lambda}(s)\bigr\}\ge\chi MN^{1/3}\Bigr)\le\Bigl(1+C\frac{\sqrt M}{N^{1/3}}\Bigr)\exp\Bigl(-\frac43M^{3/2}+C\frac{M^{5/2}}{N^{2/3}}\Bigr);
\end{equation*}
\item for every $M\ge0$,
\begin{equation*}
	\prob\Bigl(\max_{0\le s\le N}\bigl\{\Rb(s)-T_{N,\lambda}(s)\bigr\}\ge\chi MN^{1/3}\Bigr)\le Ce^{-cM^{3/2}} .
\end{equation*}
\end{enumerate}
\end{prop}

\begin{proof}
Let $\theta>0$ be small enough as above, and let $m=m(\lambda,\theta)$ be the solution of~\eqref{eq:slope-match}. Substituting~\eqref{eq:row-cancel} into Lemma~\ref{lm:compare}(ii) at $(m-\theta,2\theta)$, maximizing over $0\le s\le N$, and taking expectations over $\sigma$ gives
\begin{align*}
	\bbE\exp\Bigl(2\theta\max_{0\le s\le N}\bigl\{\Rb(s)-T_{N,\lambda}(s)\bigr\}\Bigr)
	&\le e^{2\theta+2\theta N(1-x+vy)}\,\bbE\bigl[e^{-2\theta D_{N,m-\theta}}\bigr]\\
	&\le e^{2\theta}(1+2C_{I'}\theta)\exp\Bigl(N\bigl[\Psi(m-\theta,2\theta)+2\theta(1-x+vy)\bigr]\Bigr)\\
	&\le (1+C\theta)\exp\Bigl(N\bigl[\Phi_{x,y}(m+\theta)-\Phi_{x,y}(m-\theta)\bigr]\Bigr),
\end{align*}
where the second inequality applies Theorem~\ref{thm:mean}(ii) on $I'$, and the third uses $\Psi(m-\theta,2\theta)=F(m+\theta)-F(m-\theta)-2\theta$, \eqref{eq:slope-match} in the form $2\theta v=\Lambda(m-\theta)-\Lambda(m+\theta)$, and~\eqref{eq:envelope}.

Next, write $(x_m,y_m):=(x(m),y(m))$. By~\eqref{eq:envelope} and~\eqref{eq:slope-match},
\begin{align*}
	\Phi_{x,y}(m+\theta)-\Phi_{x,y}(m-\theta)
	&=\bigl[\Phi_{x_m,y_m}(m+\theta)-\Phi_{x_m,y_m}(m-\theta)\bigr]+2\theta\bigl[g(y_m)-g(y)-g'(y)(y_m-y)\bigr]\\
	&=\tfrac23\chi(m)^3\theta^3+O(\theta^5)=\tfrac23\chi^3\theta^3+O(\theta^5),
\end{align*}
uniformly on $I$, where the second line applies~\eqref{eq:cubic} at $m\in I'$ together with $m=\lambda+O(\theta^2)$, which gives $y_m-y=O(\theta^2)$, $g(y_m)-g(y)-g'(y)(y_m-y)=O((y_m-y)^2)=O(\theta^4)$, and $\chi(m)^3=\chi^3+O(\theta^2)$ by Proposition~\ref{prop:geometry}.
Applying Markov's inequality for any $M>0$, we deduce that
\begin{align*}
	\prob\Bigl(\max_{0\le s\le N}\bigl\{\Rb(s)-T_{N,\lambda}(s)\bigr\}\ge\chi MN^{1/3}\Bigr)
	&\le e^{-2\theta\chi MN^{1/3}}\,\bbE\exp\Bigl(2\theta\max_{0\le s\le N}\bigl\{\Rb(s)-T_{N,\lambda}(s)\bigr\}\Bigr)\\
	&\le (1+C\theta)\exp\Bigl(\tfrac23N\chi^3\theta^3-2\theta\chi MN^{1/3}+O(N\theta^5)\Bigr).
\end{align*}
Choosing $\theta=\sqrt M/(\chi N^{1/3})$ (admissible whenever $0<M\le\varepsilon N^{2/3}$ for $\varepsilon>0$ small enough) to minimize the leading exponent, we obtain~(i).

For~(ii), shrinking $\varepsilon$ makes the bound in~(i) at most $Ce^{-M^{3/2}}$ for all $0<M\le\varepsilon N^{2/3}$ (and trivially at $M=0$ for $C\ge1$). Since $\Rb(s)\le N$ while $T_{N,\lambda}(s)=NF'(\lambda)+vs>0$ (by Lemma~\ref{lm:tilted}), we have $\Rb(s)-T_{N,\lambda}(s)<N$ for all $0\le s\le N$, so the event is empty whenever $M\ge N^{2/3}/\chi$. On the remaining range $\varepsilon N^{2/3}<M<N^{2/3}/\chi$, monotonicity in $M$ gives probability at most $Ce^{-\varepsilon^{3/2}N}\le Ce^{-cM^{3/2}}$ with $c=\min\{1,(\varepsilon\inf_I\chi)^{3/2}\}$.
\end{proof}

The flat tangent bound in Proposition~\ref{prop:upper} is not enough if we want to compare $\Rb$ with the probe walk across all rows. Indeed, the centered walk fluctuates on scale $|s-Ny|^{1/2}$, which can be much larger than $N^{1/3}$ when $s$ is far from $Ny$. However, the strict concavity of the arctic curve pulls $\Rb$ below $T_{N,\lambda}$ by order $(s-Ny)^2/N$, which dominates these fluctuations once $|s-Ny|\gg N^{2/3}$. From this observation we obtain the following global parabolic upper-tail bound.

\begin{lm}\label{lm:envelope}
There exist constants $\varkappa,C,c>0$ such that, for all $N\ge1$, $\lambda\in I$, and $M\ge0$,
\begin{equation*}
	\prob\Bigl(\max_{0\le s\le N}\Bigl\{\Rb(s)-T_{N,\lambda}(s)+\varkappa\frac{(s-Ny)^2}{N}\Bigr\}\ge MN^{1/3}\Bigr)\le Ce^{-cM^{3/2}}.
\end{equation*}
\end{lm}

\begin{proof}
Fix $\delta>0$ so that $[y-\delta,y+\delta]\subset y(I')$ for all $\lambda\in I$. By~\eqref{eq:geometry}, $-g''(y(\lambda))=\nu(\lambda)/y'(\lambda)$ is continuous and strictly positive on $I'$, so $-g''\ge c_0>0$ on $y(I')$. For $u\in y(I')$, write $T_u(s):=T_{N,\lambda_u}(s)=Ng(u)+g'(u)(s-Nu)$ for the tangent line at row $Nu$ (where $y(\lambda_u)=u$, so $T_y=T_{N,\lambda}$). Whenever $u\in y(I')$ lies between $y$ and $z\in[0,1]$, monotonicity of $g'$ gives $(g'(y)-g'(u))(z-u)\ge0$, and Taylor's theorem yields
\begin{equation}\label{eq:tangent-sep}
	T_y(Nz)-T_u(Nz)=\bigl[T_y(Nu)-T_u(Nu)\bigr]+N\bigl(g'(y)-g'(u)\bigr)(z-u)\ge\tfrac{c_0}2N(u-y)^2.
\end{equation}
Fix $\varkappa:=\min\{c_0/8,c_0\delta^2/2\}$, and consider the finite mesh
\[
 \mathcal U:=\bigl\{u_m:=y+mN^{-1/3}:m\in\bbZ,\ |m|\le\delta N^{1/3}\bigr\}\cup\{y-\delta,y+\delta\}\subset y(I').
\]
Suppose a row $s=Nz$ satisfies $\Rb(s)-T_y(s)+\varkappa N(z-y)^2\ge MN^{1/3}$, and let $u\in\mathcal U$ be the mesh point closest to $z$ lying between $y$ and $z$. If $z\in(y-\delta,y+\delta)$, then $u=u_m$ satisfies $|m|N^{-1/3}\le|z-y|<(|m|+1)N^{-1/3}$, so $(|m|+1)^2\le2m^2+2$ gives $\varkappa N(z-y)^2\le(2\varkappa m^2+2\varkappa)N^{1/3}$. Adding $\Rb(s)-T_y(s)\ge MN^{1/3}-\varkappa N(z-y)^2$ to $T_y(s)-T_{u_m}(s)\ge\frac{c_0}2m^2N^{1/3}$ from~\eqref{eq:tangent-sep} and using $\frac{c_0}2-2\varkappa\ge\frac{c_0}4$ yields
\begin{equation*}
	\Rb(s)-T_{u_m}(s)\ge N^{1/3}\Bigl(M-2\varkappa+\tfrac{c_0}4m^2\Bigr).
\end{equation*}
If instead $z\notin(y-\delta,y+\delta)$, then $u=y\pm\delta$. By the trivial bound $|z-y|\le1$ and $\varkappa\le c_0\delta^2/2$, \eqref{eq:tangent-sep} gives $T_y(s)-T_{y\pm\delta}(s)\ge\frac{c_0}2N\delta^2\ge\varkappa N(z-y)^2$, so $\Rb(s)-T_{y\pm\delta}(s)\ge MN^{1/3}$.

For $M\ge4\varkappa$, we have $M-2\varkappa\ge M/2$. Taking a union bound over $\mathcal U$, applying Proposition~\ref{prop:upper}(ii) uniformly on $I'$, and using $(a+b)^{3/2}\ge a^{3/2}+b^{3/2}$, we obtain
\begin{align*}
	&\prob\Bigl(\max_{0\le s\le N}\Bigl\{\Rb(s)-T_y(s)+\varkappa\frac{(s-Ny)^2}{N}\Bigr\}\ge MN^{1/3}\Bigr)\\
	&\qquad\le\sum_{u\in\{y-\delta,y+\delta\}}\prob\Bigl(\max_{0\le r\le N}\bigl\{\Rb(r)-T_u(r)\bigr\}\ge MN^{1/3}\Bigr)\\
	&\qquad\quad+\sum_{|m|\le\delta N^{1/3}}\prob\Bigl(\max_{0\le r\le N}\bigl\{\Rb(r)-T_{u_m}(r)\bigr\}\ge N^{1/3}\bigl(\tfrac M2+\tfrac{c_0}4m^2\bigr)\Bigr)\\
	&\qquad\le 2Ce^{-cM^{3/2}}+\sum_{|m|\le\delta N^{1/3}}Ce^{-c(M^{3/2}+|m|^3)}\le C'e^{-cM^{3/2}}.
\end{align*}
Enlarging $C'$ if necessary to cover the case $0\le M<4\varkappa$, we complete the proof.
\end{proof}

\subsection{Lower-tail bounds for local maxima}\label{sec:witness}

We now move to the lower bound. Fix $\lambda\in I$, set $n:=\lfloor Ny\rfloor$, and let $k>-\lambda$. To separate the $N^{1/3}$ fluctuations near row $n$ from the $O(N^{1/2})$ fluctuation of $\Sigma_n$ in $N-D_0=\max_{0\le s\le N}(\Rb(s)-\Sigma_s)$, define the centered variables
\begin{equation}\label{eq:centered-vars}
	X_s:=\frac{\Rb(s)-T_{N,\lambda}(s)}{N^{1/3}},\qquad
	W_s:=\frac{\Sigma_s-\Sigma_n-v(s-n)}{N^{1/3}},\qquad
	S_{N,\lambda}:=\max_{0\le s\le N}(X_s-W_s).
\end{equation}
Since $T_{N,\lambda}(s)-v(s-n)=Nx-v(Ny-n)$ does not depend on $s$, we have $\Rb(s)-\Sigma_s=N^{1/3}(X_s-W_s)+Nx-v(Ny-n)-\Sigma_n$, and taking the maximum over $0\le s\le N$ yields
\begin{equation*}
	N^{1/3}S_{N,\lambda}=\Sigma_n-D_0+(1-x)N+v(Ny-n).
\end{equation*}
Let $\widetilde\prob_{\lambda,k}$ (with expectation $\widetilde\bbE_{\lambda,k}$) denote the joint law under which the six-vertex configuration $\sigma$ still has law $\prob_N$ and, independently of $\sigma$, the walk increments $\omega_1,\dots,\omega_N$ are independent with distribution $\pi_{\lambda+k}$ on $\{1,\dots,n\}$ and $\pi_\lambda$ on $\{n+1,\dots,N\}$. By~\eqref{eq:tilt}, $\prod_{j=1}^n\pi_{\lambda+k}(\omega_j)=e^{-k\Sigma_n-n\psi(\lambda,k)}\prod_{j=1}^n\pi_\lambda(\omega_j)$, so changing measure to $\widetilde\bbE_{\lambda,k}$ cancels $e^{k\Sigma_n}$ in $e^{kN^{1/3}S_{N,\lambda}}$.  Substituting~\eqref{eq:Upsilon} then gives the centered probe identity
\begin{equation}\label{eq:centered-probe}
	\widetilde\bbE_{\lambda,k}\bigl[e^{kN^{1/3}S_{N,\lambda}}\bigr]
	=\exp\Bigl(N\Upsilon_\lambda(k)+(Ny-n)\bigl(\psi(\lambda,k)+kv\bigr)\Bigr)\,e^{-N\Psi(\lambda,k)}\bbE\bigl[e^{-kD_0}\bigr].
\end{equation}

Evaluating~\eqref{eq:centered-probe} at negative tilts $k=-q<0$ and comparing the parabolic upper bound on $\Rb$ from Lemma~\ref{lm:envelope} against the walk fluctuations confines the maximizer of $S_{N,\lambda}$ to a local window around $Ny$, yielding the following lower-tail bound for the local maximum.

\begin{prop}\label{prop:witness}
There exist constants $A,C,c>0$ such that, for all $N\ge1$, $\lambda\in I$, and $M\ge1$,
\begin{equation}\label{eq:lower_maximum}
	\prob\Bigl(\max_{\substack{1\le s\le N\\ |s-Ny|\le A\sqrt M\,N^{2/3}}}
	\bigl\{R_N(s)-T_{N,\lambda}(s)\bigr\}<-MN^{1/3}\Bigr)\le Ce^{-cM^{3/2}}.
\end{equation}
\end{prop}

\begin{proof}
Let $\varkappa>0$ be the constant from Lemma~\ref{lm:envelope}, set $A:=1+\varkappa^{-1/2}$ and $D:=1+\sup_I v$, and write $B$ for the event in~\eqref{eq:lower_maximum}. Since $R_N(s)\ge1$ and $T_{N,\lambda}(s)=NF'(\lambda)+vs<DN$ for all $1\le s\le N$ (as $F'(\lambda)<1$ by Lemma~\ref{lm:tilted}), we have $R_N(s)-T_{N,\lambda}(s)>-DN$ everywhere. Because $y\in(0,1)$ and $A>1$, the row $s=\lceil Ny\rceil$ lies in the window $\{1\le s\le N:|s-Ny|\le A\sqrt M\,N^{2/3}\}$ for every $M\ge1$, so $B$ is empty whenever $M\ge DN^{2/3}$. By possibly enlarging $C$, we may therefore assume that $M\le DN^{2/3}$ is sufficiently large (so that $N$ is also sufficiently large, in particular $N\ge8$).

Set $h:=M/6$, $q:=\alpha\sqrt M\,N^{-1/3}$, and $\widetilde\prob:=\widetilde\prob_{\lambda,-q}$ (with expectation $\widetilde\bbE$), where $\alpha>0$ will be chosen small depending only on $(a,b,c)$ and $I,I'$. With $t_s:=(s-Ny)/N^{2/3}$, define the path and walk events
\begin{equation*}
	E:=\bigl\{X_s\le h-\varkappa t_s^2\text{ for all }s\bigr\},\qquad
	G:=\bigl\{W_s\ge -h-\tfrac{\varkappa}{2}t_s^2\text{ for all }s\bigr\}.
\end{equation*}
We will show below that, for $\alpha>0$ sufficiently small and $M\le DN^{2/3}$ sufficiently large,
\begin{equation}\label{eq:witness-three}
	\prob(E^c)\le Ce^{-cM^{3/2}},\qquad
	\widetilde\prob\bigl(S_{N,\lambda}<-h\bigr)\le Ce^{-\alpha M^{3/2}/6},\qquad
	\widetilde\prob(G)\ge\tfrac12.
\end{equation}
We first deduce~\eqref{eq:lower_maximum} from~\eqref{eq:witness-three}. On $E\cap G\cap\{S_{N,\lambda}\ge-h\}$, let $s_*$ be any maximizer of $(X_s-W_s)$. Then
\begin{equation*}
	-h\le X_{s_*}-W_{s_*}\le 2h-\tfrac{\varkappa}{2}t_{s_*}^2,
\end{equation*}
which simultaneously forces 
\[
\frac{\varkappa}{2}t_{s_*}^2\le3h=\frac M2\quad \text{and }X_{s_*}\ge-h+W_{s_*}\ge-2h-\frac{\varkappa}{2}t_{s_*}^2\ge-5h.
\]
 The first bound gives $|s_*-Ny|\le\sqrt{M/\varkappa}\,N^{2/3}$, so $r:=\min\{s_*+1,N\}\in\{1,\dots,N\}$ lies in the window $|r-Ny|\le A\sqrt M\,N^{2/3}$. Since $\Rb(s_*)=R_N(\min\{s_*+1,N\})=R_N(r)$ and $0\le r-s_*\le1$, the second bound gives
\begin{equation*}
	R_N(r)-T_{N,\lambda}(r)=N^{1/3}X_{s_*}-v(r-s_*)\ge -5hN^{1/3}-v\ge -MN^{1/3}
\end{equation*}
for $M$ large enough so that $h=M/6\ge\sup_I v$. This can not hold on $B$, hence $B\cap E\cap G\subseteq\{S_{N,\lambda}<-h\}$. By the independence of $\sigma$ and the walk under $\widetilde\prob$, together with~\eqref{eq:witness-three}, we obtain
\begin{equation*}
	\tfrac12\,\prob(B\cap E)\le\prob(B\cap E)\,\widetilde\prob(G)
	=\widetilde\prob(B\cap E\cap G)\le\widetilde\prob\bigl(S_{N,\lambda}<-h\bigr)\le Ce^{-\alpha M^{3/2}/6}.
\end{equation*}
Multiplying by $2$ and adding $\prob(E^c)\le Ce^{-cM^{3/2}}$ yields~\eqref{eq:lower_maximum}. 

It remains to verify the three bounds in~\eqref{eq:witness-three}. The first bound $\prob(E^c)\le Ce^{-cM^{3/2}}$ follows from Lemma~\ref{lm:envelope}.

For the second bound, since $q\le\alpha\sqrt D$, taking $\alpha$ small ensures that $\lambda-q\in I'$, $q<k_I$ (recall its definition from Theorem~\ref{thm:mean}(ii)), and~\eqref{eq:psi-bounds} holds uniformly on $I$. By Lemma~\ref{lm:compare}(i) and Theorem~\ref{thm:mean}(ii), 
\[
e^{-N\Psi(\lambda,-q)}\bbE[e^{qD_0}]\le e^{-N\Psi(\lambda,-q)}\bbE[e^{qD_{N,\lambda}}]\le1+C_Iq.
\]
 Since $\Upsilon_\lambda(-q)<0$ by Proposition~\ref{prop:cubic}, while $Ny-n\in[0,1)$ and $0\le\psi(\lambda,-q)-qv\le Cq^2$ by~\eqref{eq:psi-bounds}, identity~\eqref{eq:centered-probe} at $k=-q$ gives $\widetilde\bbE[e^{-qN^{1/3}S_{N,\lambda}}]\le C$. Markov's inequality then yields \[
 \widetilde\prob(S_{N,\lambda}<-h)\le Ce^{-qhN^{1/3}}=Ce^{-\alpha M^{3/2}/6}.
 \]

For the third bound $\widetilde\prob(G)\ge1/2$, since $W_s=\widetilde\bbE W_s+(W_s-\widetilde\bbE W_s)$, it suffices to show that $\widetilde\bbE W_s\ge-\frac h2-\frac{\varkappa}{4}t_s^2$ for all $0\le s\le N$, and that $W_s-\widetilde\bbE W_s\ge-\frac h2-\frac{\varkappa}{4}t_s^2$ holds for all $0\le s\le N$ with $\widetilde\prob$-probability at least $1/2$. For the drift, only the first $n$ increments change mean under $\widetilde\prob$, each by $v(\lambda-q)-v(\lambda)=O(q)$. Since $n=\lfloor Ny\rfloor\le Ny$, we have $(n-s)_+\le|s-Ny|$, whence
\begin{equation*}
	|\widetilde\bbE W_s|\le Cq(n-s)_+N^{-1/3}\le C\alpha\sqrt M\,|t_s|\le\tfrac{C\alpha}{2}(M+t_s^2).
\end{equation*}
Shrinking $\alpha$ so that $\frac{C\alpha}{2}\le\min\{\frac{1}{12},\frac{\varkappa}{4}\}$ keeps $\widetilde\bbE W_s\ge-\frac h2-\frac{\varkappa}{4}t_s^2$ for all $0\le s\le N$.

For the centered walk $W_s-\widetilde\bbE W_s$, partition $\{0,\dots,N\}$ into the blocks $L_m:=\{0\le s\le N:mN^{2/3}\le|s-n|<(m+1)N^{2/3}\}$ for integers $m\ge0$. Because $|n-Ny|<1$ and $N\ge8$, every $s\in L_m$ with $m\ge1$ satisfies $|t_s|\ge m-N^{-2/3}\ge\frac34m$, so the barrier obeys $\frac h2+\frac{\varkappa}{4}t_s^2\ge\frac h2+\frac{\varkappa}{8}m^2$ throughout $L_m$ for all $m\ge0$. On each side of $n$, $W_s-\widetilde\bbE W_s$ has independent mean-zero increments of variance at most $N^{-2/3}\sup_{I'}\nu$, so Kolmogorov's maximal inequality over $|s-n|<(m+1)N^{2/3}$ gives
\begin{equation*}
	\widetilde\prob\Bigl(\max_{s\in L_m}\bigl|W_s-\widetilde\bbE W_s\bigr|>\frac h2+\frac{\varkappa}{8}m^2\Bigr)
	\le\frac{C(m+1)}{\bigl(\frac h2+\frac{\varkappa}{8}m^2\bigr)^2}.
\end{equation*}
Taking a union bound over $m\ge0$ gives
\begin{equation*}
	\widetilde\prob\Bigl(\exists s:W_s-\widetilde\bbE W_s<-\frac h2-\frac{\varkappa}{4}t_s^2\Bigr)
	\le\sum_{m=0}^\infty\frac{C(m+1)}{\bigl(\frac h2+\frac{\varkappa}{8}m^2\bigr)^2},
\end{equation*}
which tends to $0$ as $M=6h\to\infty$ by dominated convergence, and is therefore at most $1/2$ for all sufficiently large $M$. Together with the drift bound, this yields $\widetilde\prob(G)\ge1/2$, completing the proof.
\end{proof}

\subsection{Free-bridge estimates and the lower-tail bound}\label{sec:lower-tails}

To turn the local-maximum estimate of Proposition~\ref{prop:witness} into a lower-tail bound for the minimum across a window around $Ny$, we locate one high row on each side of the window and resample the segment of $R_N$ in between via Proposition~\ref{prop:gibbs}. By stochastic monotonicity (Lemma~\ref{lm:monotone}), we may drop the lower wall and bound the conditional lower tail of $R_N$ by that of a free random walk bridge with the same or lower endpoints. We first record the standard fluctuation and Brownian-limit estimates for free bridges (the latter will also be used in Section~\ref{sec:tightness-bg}).

\begin{lm}\label{lm:bridges}
Let $x$ be a free random walk bridge (with row weight $w$, as in Section~\ref{sec:rows}) from $x(0)$ to $x(0)+d$ in $n\ge1$ steps, with $d/n$ in a fixed compact subset of $(0,\infty)$, and let $\theta=v^{-1}(d/n)$.
\begin{enumerate}[(i)]
\item Uniformly over $n\ge1$ and the admissible endpoints,
\begin{equation*}
	\prob\Bigl(\max_{0\le s\le n}\bigl|x(s)-x(0)-sd/n\bigr|>u\Bigr)
	\le C\exp\bigl(-c\min\{u^2/n,u\}\bigr)\qquad \text{for all }u\ge0.
\end{equation*}
\item Define $\widetilde X_n(t)=(x(nt)-x(0)-td)/\sqrt{\nu(\theta)n}$ for $0\le t\le1$ by linear interpolation. Along every sequence with $d/n$ in the given compact subset of $(0,\infty)$, $\widetilde X_n$ converges in distribution in $C[0,1]$ to a standard Brownian bridge $B^{\mathrm{br}}$ from $0$ to $0$.
\end{enumerate}
\end{lm}

\begin{proof}
Since $v$ is a homeomorphism, $\theta=v^{-1}(d/n)$ stays in a fixed compact subset $\Theta\Subset J$.

For~(i), by possibly enlarging $C$ we can assume $n$ is large and set $l:=\lfloor n/2\rfloor\ge1$. Replacing the step weight $w$ by $\pi_\theta$ leaves the bridge law unchanged by Remark~\ref{rmk:tilt-bridge}. Let $S_s$ be the unconditioned $\pi_\theta$-walk (with $S_0=0$, mean $sv(\theta)=sd/n$, and transition probabilities $p_{\theta,s}(z):=\prob_{\pi_\theta}(S_s=z)$). On the first half $\{0,\dots,l\}$, the law of the bridge $(x(s)-x(0))_{0\le s\le l}$ has Radon--Nikodym derivative $p_{\theta,n-l}(d-S_l)/p_{\theta,n}(d)$ relative to $(S_s)_{0\le s\le l}$. By the uniform local central limit theorem~\cite[Theorem~1.1(i)]{kortchemskimarzouk2023} we have, uniformly over $\theta\in\Theta$,
\begin{equation*}
	\sup_{z\in\bbZ}p_{\theta,n-l}(z)\le\frac{C}{\sqrt n}
	\qquad\text{and}\qquad
	p_{\theta,n}(d)\ge\frac{c}{\sqrt n},
\end{equation*}
for some $c,C>0$, so this Radon--Nikodym derivative is uniformly bounded.

For the centered walk $\widetilde S_s:=S_s-sv(\theta)$, \eqref{eq:tilt} and~\eqref{eq:psi-bounds} give $\beta_0,K>0$ such that 
\[
	\log\bbE_{\pi_\theta}[e^{\pm\beta(\omega_1-v(\theta))}]\le K\beta^2,
\]
for all $0<\beta\le\beta_0$ and $\theta\in\Theta$. Applying Doob's maximal inequality to the positive supermartingales $\exp(\pm\beta\widetilde S_s-K\beta^2s)$ and setting $\beta:=\min\{u/(2Kl),\beta_0\}$ (for $u>0$, while $u=0$ is trivial) yields
\begin{equation*}
	\prob_{\pi_\theta}\Bigl(\max_{0\le s\le l}|S_s-sd/n|>u\Bigr)
	\le 2\exp\bigl(-c\min\{u^2/n,u\}\bigr).
\end{equation*}
Multiplying by the bounded Radon--Nikodym derivative controls the bridge over $0\le s\le l$. Applying the same estimate to the time-reversed bridge $x^{\mathrm{rev}}(j):=x(n)-x(n-j)$ covers $n-l\le s\le n$, establishing~(i).

For~(ii), since $d/n$ lies in a compact subset of $(0,\infty)$, every subsequence has a further subsequence along which $d/n\to\gamma\in(0,\infty)$. Along any such subsequence, the invariance principle for conditioned random walks~\cite[Theorem~3.2(i)]{kortchemskimarzouk2023} (see also~\cite{dimitrovwu2021} for a strong coupling) implies that $\widetilde X_n$ converges in distribution in $C[0,1]$ to a standard Brownian bridge $B^{\mathrm{br}}$ from $0$ to $0$. Because this limit does not depend on $\gamma$, the convergence holds along the full sequence.
\end{proof}

Combining Proposition~\ref{prop:witness} with Lemma~\ref{lm:bridges}(i) via Gibbs resampling and stochastic monotonicity yields a lower-tail bound for the minimum of $R_N-T_{N,\lambda}$ over a window of width $\asymp\sqrt M\,N^{2/3}$ around $Ny$.

\begin{prop}\label{prop:lower}
Let $A$ be the constant from Proposition~\ref{prop:witness} applied on $I'$. There exist constants $\alpha,C,c>0$ such that, for all $N\ge1$, $\lambda\in I$, and $M\ge0$,
\begin{equation*}
	\prob\Bigl(\min_{\substack{1\le s\le N\\ |s-Ny|\le A\sqrt{\alpha M}\,N^{2/3}}}
	\bigl\{R_N(s)-T_{N,\lambda}(s)\bigr\}\le-MN^{1/3}\Bigr)\le Ce^{-cM^{3/2}}.
\end{equation*}
\end{prop}

\begin{proof}
As in the proof of Proposition~\ref{prop:witness}, we have $R_N(s)-T_{N,\lambda}(s)>-DN$ for all $1\le s\le N$ with $D:=1+\sup_I v$, so the event is empty for $M\ge DN^{2/3}$. With $\alpha>0$ chosen small below (depending only on $(a,b,c)$ and $I,I'$), by enlarging $C$ we may assume that $M\le DN^{2/3}$ is sufficiently large (so that $N$ is large, $\alpha M\ge1$, and $w:=A\sqrt{\alpha M}\,N^{2/3}$ satisfies $w\ge2$ and $vw\ge1$).

Consider the two shifted points $y_\pm:=y\pm 2w/N$. Because $I$ lies in the interior of $I'\Subset J$ and $y\colon J\to(0,y_*)$ is a strictly increasing diffeomorphism (see Proposition~\ref{prop:geometry}), $y(I)$ lies in the interior of $y(I')\Subset(0,y_*)$. Since $M\le DN^{2/3}$ gives $3w/N\le 3A\sqrt{\alpha D}$, choosing $\alpha>0$ small enough ensures that $[y-3w/N,\,y+3w/N]\subset y(I')\Subset(0,y_*)$ for all $\lambda\in I$. In particular, $y_\pm\in y(I')$, so there exist unique parameters $\lambda_\pm\in I'$ with $y(\lambda_\pm)=y_\pm$. Moreover, since $y(I')$ is compact inside $(0,1)$ and $w\ge2$, for $N$ sufficiently large the windows $\mathsf W_\pm:=\{s\in\bbZ:|s-Ny_\pm|\le w\}$ are disjoint subsets of $\{2,\dots,N\}$ lying immediately to the left and right of the central window $|s-Ny|\le w$.

Applying Proposition~\ref{prop:witness} on $I'$ at $\lambda_\pm$ with parameter $\alpha M\ge1$, we find that outside an event of probability at most $Ce^{-cM^{3/2}}$, each window $\mathsf W_\pm$ contains a row $s$ with $R_N(s)\ge T_{N,\lambda_\pm}(s)-\alpha MN^{1/3}$. To compare $T_{N,\lambda_\pm}$ with $T_{N,\lambda}$, set $B:=\sup_{y(I')}|g''|<\infty$ (see Proposition~\ref{prop:geometry}). Since $T_{N,\lambda}(s)=Ng(y)+g'(y)(s-Ny)$, $|y_\pm-y|=2w/N$, and $|s-Ny_\pm|\le w$ on $\mathsf W_\pm$, Taylor's theorem gives
\begin{align*}
	\bigl|T_{N,\lambda_\pm}(s)-T_{N,\lambda}(s)\bigr|
	&\le N\bigl|g(y_\pm)-g(y)-g'(y)(y_\pm-y)\bigr|+\bigl|g'(y_\pm)-g'(y)\bigr|\,|s-Ny_\pm|\\
	&\le\tfrac12 B N(2w/N)^2+B(2w/N)w=4BA^2\alpha MN^{1/3}
\end{align*}
for all $s\in\mathsf W_\pm$. Shrinking $\alpha$ so that $(1+4BA^2)\alpha\le1/4$, each of these two rows lies above the line $\ell(s):=T_{N,\lambda}(s)-\frac14MN^{1/3}$.

Set $s_-:=\min\{s\in\mathsf W_-:R_N(s)\ge\ell(s)\}$ and $s_+:=\max\{s\in\mathsf W_+:R_N(s)\ge\ell(s)\}$. By Section~\ref{sec:rows} (note that $\mathsf W_\pm\subset\{2,\dots,N\}$), $(s_-,s_+)$ is a stopping domain, which by the preceding discussion is nonempty outside an event of probability at most $Ce^{-cM^{3/2}}$. By Proposition~\ref{prop:gibbs}, conditional on $\cF^{1,1}_{\mathrm{ext}}(s_-,s_+)$, the restriction of $R_N$ to $[s_-,s_+]$ is a single-path Gibbs bridge with lower wall $R_{N,2}$ and upper wall $+\infty$.

On the event $(s_-,s_+)\ne\varnothing$, $[s_-,s_+]$ covers the central window and has length $n:=s_+-s_-$ satisfying $2w\le n\le 6w$ (so $n\asymp\sqrt M\,N^{2/3}$). Set
\begin{equation*}
	a:=\bigl\lfloor T_{N,\lambda}(s_-)-\tfrac14MN^{1/3}\bigr\rfloor,\qquad
	d:=\lfloor vn\rfloor,\qquad
	b:=a+d.
\end{equation*}
Since $T_{N,\lambda}(s_+)=T_{N,\lambda}(s_-)+vn$, we have $a\le R_N(s_-)$ and $b\le T_{N,\lambda}(s_+)-\frac14MN^{1/3}\le R_N(s_+)$. Removing the lower wall $R_{N,2}$ and lowering the endpoints to $a$ and $b$ yields a free random walk bridge $z$ on $\{0,\dots,n\}$ from $a$ to $b$ that is stochastically below $(R_N(s_-+j))_{0\le j\le n}$ by Lemma~\ref{lm:monotone}. The line joining its endpoints satisfies
\begin{equation*}
	a+\frac{jd}{n}\ge T_{N,\lambda}(s_-+j)-\tfrac14MN^{1/3}-2,\qquad 0\le j\le n,
\end{equation*}
so $z(j)-T_{N,\lambda}(s_-+j)\le-MN^{1/3}$ implies $|z(j)-a-jd/n|>\frac12MN^{1/3}$ (once $M\ge8$). Because $vn\ge2vw\ge2$, the slope $d/n$ lies in $[\frac12\inf_I v,\sup_I v]$, a compact subset of $(0,\infty)$. Stochastic domination and Lemma~\ref{lm:bridges}(i) therefore bound the conditional probability that $\min_{s_-\le s\le s_+}(R_N(s)-T_{N,\lambda}(s))\le-MN^{1/3}$ by
\begin{equation*}
	C\exp\Bigl(-c\min\Bigl\{\frac{(MN^{1/3})^2}{n},\,MN^{1/3}\Bigr\}\Bigr)\le Ce^{-c'M^{3/2}},
\end{equation*}
since $n\asymp\sqrt M\,N^{2/3}$ and $MN^{1/3}\ge M^{3/2}/\sqrt D$ for $M\le DN^{2/3}$. Taking expectation over $(s_-,s_+)\ne\varnothing$ and adding $\prob((s_-,s_+)=\varnothing)\le Ce^{-cM^{3/2}}$ completes the proof.
\end{proof}

\subsection{The arctic curve and height bounds for the top path}\label{sec:arctic-thm}

Theorem~\ref{thm:tails} is now an immediate consequence of Propositions~\ref{prop:upper} and~\ref{prop:lower}, and from it we deduce the arctic curve theorem.

\begin{proof}[Proof of Theorem~\ref{thm:tails}]
Given a compact interval $I_0\Subset(0,y_*)$, set $I:=y^{-1}(I_0)\Subset J$ and choose $I'\Subset J$ containing $I$ in its interior. For any integer $s$ with $s/N\in I_0$, let $\lambda:=y^{-1}(s/N)\in I$, so that $Ny(\lambda)=s$ and $Nx(\lambda)=Ng(s/N)=T_{N,\lambda}(s)$. Since $1\le s\le N$, we have $\Rb(s-1)=R_N(s)$ and $T_{N,\lambda}(s-1)=Ng(s/N)-v(\lambda)<Ng(s/N)$, whence
\begin{equation*}
	R_N(s)-Ng(s/N)<\Rb(s-1)-T_{N,\lambda}(s-1)\le\max_{0\le r\le N}\bigl\{\Rb(r)-T_{N,\lambda}(r)\bigr\}.
\end{equation*}
Proposition~\ref{prop:upper}(i) immediately gives the sharp upper-tail bound for $0<M\le\varepsilon N^{2/3}$, while Proposition~\ref{prop:upper}(ii) (using that $\chi$ is bounded above on $I$) gives $\prob(R_N(s)-Ng(s/N)\ge MN^{1/3})\le Ce^{-cM^{3/2}}$ for all $M\ge0$. For the lower tail, $s=Ny(\lambda)$ belongs to the window in Proposition~\ref{prop:lower} for every $M\ge0$, which gives $\prob(R_N(s)-Ng(s/N)\le -MN^{1/3})\le Ce^{-cM^{3/2}}$. Combining the two bounds proves Theorem~\ref{thm:tails}.
\end{proof}

\begin{cor}\label{cor:arctic}
For every compact interval $I_0\Subset(0,y_*)$, there exist constants $C,c>0$ such that, for all $N\ge1$ and all $\varepsilon>0$,
\begin{equation*}
	\prob\Bigl(\max_{s\in\bbZ:\,s/N\in I_0}\bigl|R_N(s)/N-g(s/N)\bigr|>\varepsilon\Bigr)
	\le CNe^{-c\varepsilon^{3/2}N} .
\end{equation*}
In particular, $\sup_{u\in I_0}|R_N(Nu)/N-g(u)|\to0$ in probability.
\end{cor}

\begin{proof}
Setting $M=\varepsilon N^{2/3}$ in Theorem~\ref{thm:tails} and taking a union bound over all integer rows $s\in NI_0$ gives the displayed estimate. Choosing a compact interval $I_1\Subset(0,y_*)$ containing $I_0$ in its interior, for all sufficiently large $N$ both $\lfloor Nu\rfloor/N$ and $\lceil Nu\rceil/N$ lie in $I_1$ for every $u\in I_0$. Applying the exponential bound on $I_1$ together with linear interpolation of $R_N$ and uniform continuity of $g$ on $I_1$ yields $\sup_{u\in I_0}|R_N(Nu)/N-g(u)|\to0$ in probability.
\end{proof}

We conclude with two height estimates for the rescaled top path $Y^\lambda_{N,1}$ in~\eqref{eq:Y} that serve as inputs to Section~\ref{sec:tightness-bg}: one for the uniform one-point tightness relative to the parabola $-t^2$ and the other for the uniform boundedness on compact time intervals.

\begin{prop}\label{prop:onepoint}
For every $\varepsilon>0$, there exists $M_\varepsilon<\infty$ such that
\begin{equation*}
	\sup_{t\in\bbR}\limsup_{N\to\infty}\sup_{\lambda\in I}
	\prob\bigl(|Y^\lambda_{N,1}(t)+t^2|>M_\varepsilon\bigr)\le\varepsilon .
\end{equation*}
\end{prop}

\begin{proof}
Fix $t\in\bbR$ and set $z_N=Ny+\tau N^{2/3}t$. For all sufficiently large $N$ (depending on $t$), both $\lfloor z_N\rfloor/N$ and $\lceil z_N\rceil/N$ lie in $y(I')$ uniformly for $\lambda\in I$. Since $g'$ is bounded on $y(I')$, stepping from $z_N$ to either neighboring integer row shifts $Ng(\cdot/N)$ by $O(1)$. Combining~\eqref{eq:Y} with the parabolic expansion~\eqref{eq:parabola} and linear interpolation of $R_N$ between $\lfloor z_N\rfloor$ and $\lceil z_N\rceil$, we obtain
\begin{align*}
	\bigl|Y^\lambda_{N,1}(t)+t^2\bigr|
	&=\Bigl|\frac{R_N(z_N)-T_{N,\lambda}(z_N)}{\chi N^{1/3}}+t^2\Bigr|
	 =\Bigl|\frac{R_N(z_N)-Ng(z_N/N)}{\chi N^{1/3}}+O_{I,t}(N^{-1/3})\Bigr|\\
	&\le\frac{1}{\chi N^{1/3}}\max_{r\in\{\lfloor z_N\rfloor,\,\lceil z_N\rceil\}}\bigl|R_N(r)-Ng(r/N)\bigr|+O_{I,t}(N^{-1/3}).
\end{align*}
Fix $M>0$. Once $N$ is large enough (depending on $t$ and $M$), the $O_{I,t}(N^{-1/3})$ term is at most $M/2$. Applying Theorem~\ref{thm:tails} on $I_0=y(I')$ to both rows $\lfloor z_N\rfloor$ and $\lceil z_N\rceil$ at threshold $\frac12(\inf_I\chi)M$ then yields
\begin{equation*}
	\limsup_{N\to\infty}\sup_{\lambda\in I}\prob\bigl(|Y^\lambda_{N,1}(t)+t^2|>M\bigr)\le 2Ce^{-c'M^{3/2}},
\end{equation*}
where $C,c'>0$ depend only on $I'$ and not on $t$. Choosing $M_\varepsilon$ large enough that $2Ce^{-c'M_\varepsilon^{3/2}}\le\varepsilon$ completes the proof.
\end{proof}

\begin{rmk}\label{rmk:onepoint-lattice}
Note that since the proof of Proposition~\ref{prop:onepoint} bounds $|Y^\lambda_{N,1}(t)+t^2|$ via the two adjacent integer rows $\lfloor z_N\rfloor$ and $\lceil z_N\rceil$, the same estimate holds (with the same constant $M_\varepsilon$) when $Y^\lambda_{N,1}(t)$ is evaluated at either neighboring lattice time $t_N$ satisfying $Ny+\tau N^{2/3}t_N\in\{\lfloor z_N\rfloor,\lceil z_N\rceil\}$.
\end{rmk}

\begin{lm}\label{lm:top-compact}
For every deterministic sequence $\lambda_N\in I$ and every $T>0$,
\begin{equation*}
	\lim_{M\to\infty}\limsup_{N\to\infty}
	\prob\Bigl(\sup_{|t|\le T}|Y^{\lambda_N}_{N,1}(t)|>M\Bigr)=0 .
\end{equation*}
\end{lm}

\begin{proof}
Set $z_N(t)=Ny(\lambda_N)+\tau(\lambda_N)N^{2/3}t$. For all sufficiently large $N$, every integer row $s$ between $\lfloor z_N(-T)\rfloor$ and $\lceil z_N(T)\rceil$ lies in $\{1,\dots,N\}$. Since $R_N-T_{N,\lambda_N}$ is piecewise linear between consecutive integer rows, its extrema on $|t|\le T$ are controlled by its values at those integer rows. For the upper bound, at each integer row $s\in\{1,\dots,N\}$ we have $R_N(s)=\Rb(s-1)$ and $T_{N,\lambda_N}(s)>T_{N,\lambda_N}(s-1)$, so
\begin{equation*}
	\sup_{|t|\le T}Y^{\lambda_N}_{N,1}(t)\le\frac{1}{\chi(\lambda_N)N^{1/3}}\max_{0\le s\le N}\bigl\{\Rb(s)-T_{N,\lambda_N}(s)\bigr\},
\end{equation*}
and Proposition~\ref{prop:upper}(ii) gives $\prob(\sup_{|t|\le T}Y^{\lambda_N}_{N,1}(t)>M)\le Ce^{-cM^{3/2}}$.

For the lower bound, once $M$ is large enough that $A\sqrt{\alpha(\inf_I\chi)M}\ge(\sup_I\tau)T+1$, the window in Proposition~\ref{prop:lower} at parameter $(\inf_I\chi)M$ covers all integer rows between $\lfloor z_N(-T)\rfloor$ and $\lceil z_N(T)\rceil$. Since $\inf_{|t|\le T}Y^{\lambda_N}_{N,1}(t)<-M$ implies $R_N(s)-T_{N,\lambda_N}(s)<-(\inf_I\chi)MN^{1/3}$ at one of these rows, Proposition~\ref{prop:lower} gives
\begin{equation*}
	\prob\Bigl(\inf_{|t|\le T}Y^{\lambda_N}_{N,1}(t)<-M\Bigr)\le Ce^{-cM^{3/2}}.
\end{equation*}
Combining the two bounds, letting $N\to\infty$ and then $M\to\infty$, we complete the proof.
\end{proof}

\clearpage
\section{Tightness and subsequential limits}
\label{sec:tightness-bg}

In this section we prove that $(Y^{\lambda_N}_{N,j})_{j\ge1}$ is tight in $C(\bbR\times\bbZ_{>0})$ and identify every subsequential limit $Y=(Y_j)_{j\ge1}$ as a parabolic Airy line ensemble plus an independent random shift. Following the Gibbs resampling framework of Corwin and Hammond~\cite{corwin2013} and its extensions~\cite{dimitrovetal2021,dimitrovwu_tightness,serio2023}, we first establish Brownian scaling limits for $m$-curve discrete Gibbs bridges in Section~\ref{sec:brownian-bridges}. In Section~\ref{sec:tightness}, we use the one-point tightness of $Y^{\lambda_N}_{N,1}(t)+t^2$ and the downward curvature of $-t^2$ to keep any fixed number of curves bounded on compact intervals, and then compare the ensemble on an interior interval against wall-free bridges (by resampling on a larger interval) to obtain tightness and almost sure strict ordering. Finally, in Section~\ref{sec:shift}, we pass the discrete Gibbs property to the limit and apply the strong characterization theorem of Aggarwal and Huang~\cite{aggarwal2025} to identify every subsequential limit as a randomly shifted parabolic Airy line ensemble. Throughout this section, $I\Subset J$ denotes a fixed compact interval and all constants may depend on $(a,b,c)$ and $I$.

\subsection{Brownian limits of discrete bridges}\label{sec:brownian-bridges}

Given a sequence $(\lambda_n)_{n\ge1}$ in $I$, write $v_n:=v(\lambda_n)$ and $\nu_n:=\nu(\lambda_n)$. For any linearly interpolated discrete trajectory $x_j$ on $\{0,\dots,n\}$, define the rescaled process
\begin{equation}\label{eq:bridge-scale}
	X_{n,j}(t):=\frac{x_j(nt)-nv_nt}{\sqrt{\nu_n n}},\qquad 0\le t\le1,
\end{equation}
and rescale any lower or upper boundary walls by the same affine map.

\begin{lm}\label{lm:separated}
Suppose the rescaled endpoints under~\eqref{eq:bridge-scale} of an $m$-curve Gibbs bridge converge to vectors $u,u'\in\bbR^m$ and its rescaled walls converge uniformly on $[0,1]$ to continuous functions $f<g$ (taking $f\equiv-\infty$ or $g\equiv+\infty$ when a wall is absent) such that
\begin{equation*}
	g(0)>u_1>\cdots>u_m>f(0),\qquad g(1)>u'_1>\cdots>u'_m>f(1).
\end{equation*}
Then $X_n=(X_{n,1},\dots,X_{n,m})$ converges weakly in $C[0,1]^m$ to $m$ independent standard Brownian bridges $(B^{\mathrm{br}}_1,\dots,B^{\mathrm{br}}_m)$ from $u_j$ to $u'_j$ conditioned on the non-intersection event
\begin{equation*}
	\mathcal O:=\bigl\{g>B^{\mathrm{br}}_1>\cdots>B^{\mathrm{br}}_m>f\ \text{on }[0,1]\bigr\}.
\end{equation*}
\end{lm}

\begin{proof}
Let $(x_1,\dots,x_m)$ be $m$ independent free random walk bridges with the given endpoints, and let $f_n,g_n$ denote the discrete lower and upper walls, so that the $m$-curve Gibbs bridge law is obtained by reweighting their product law by the interaction weight $\Xi_n:=\Xi_{f_n,g_n}(x)$ in~\eqref{eq:Xi}. For each $1\le j\le m$, write $d_j:=x_j(n)-x_j(0)$ and $\theta_{n,j}:=v^{-1}(d_j/n)$. Convergence of the rescaled endpoints gives $d_j/n=v_n+O(n^{-1/2})$, so $\theta_{n,j}$ stays in a compact subset of $J$ and $\nu(\theta_{n,j})/\nu_n\to1$. Rewriting~\eqref{eq:bridge-scale} in terms of the centered bridge $\widetilde X_{n,j}$ of Lemma~\ref{lm:bridges}(ii) gives
\begin{equation*}
	X_{n,j}(t)=(1-t)X_{n,j}(0)+tX_{n,j}(1)+\sqrt{\frac{\nu(\theta_{n,j})}{\nu_n}}\,\widetilde X_{n,j}(t).
\end{equation*}
By Lemma~\ref{lm:bridges}(ii) and independence of the $m$ free bridges, $X_n$ converges weakly in $C[0,1]^m$ to $m$ independent standard Brownian bridges $(B^{\mathrm{br}}_1,\dots,B^{\mathrm{br}}_m)$ from $u_j$ to $u'_j$. By the Skorokhod representation theorem, we may couple them so that convergence holds uniformly on $[0,1]$ almost surely.

Write $B^{\mathrm{br}}:=(B^{\mathrm{br}}_1,\dots,B^{\mathrm{br}}_m)$. We will show that for every bounded continuous functional $F$ on $C[0,1]^m$,
\begin{equation*}
	\frac{\bbE\bigl[F(X_n)\Xi_n\bigr]}{\bbE[\Xi_n]}
	\longrightarrow\frac{\bbE\bigl[F(B^{\mathrm{br}})\bfone_{\mathcal O}\bigr]}{\prob(\mathcal O)}
	=\bbE\bigl[F(B^{\mathrm{br}})\mid\mathcal O\bigr].
\end{equation*}
Since $0\le\Xi_n\le1$, by dominated convergence it suffices to prove that $\Xi_n\to\bfone_{\mathcal O}$ almost surely and $\prob(\mathcal O)>0$.

Pathwise on $\mathcal O$, continuity on $[0,1]$ gives a strictly positive minimal gap between adjacent curves and walls. Under the coupling, uniform convergence, uniform continuity of $B^{\mathrm{br}}$, and $v_n/\sqrt{\nu_n n}\to0$ ensure that both the strict ordering and staggered constraints hold strictly for all large $n$, giving $\Xi_n=1$ eventually. Conversely, whenever two curves or a curve and a wall cross, uniform convergence gives $\Xi_n=0$ eventually. 

The only remaining possibility for $B^{\mathrm{br}}$ outside these two events is the boundary event where $g\ge B^{\mathrm{br}}_1\ge\cdots\ge B^{\mathrm{br}}_m\ge f$ on $[0,1]$ with equality at some interior point. Applying~\cite[Corollary~2.9]{corwin2013} to each bridge against the walls and to $(B^{\mathrm{br}}_j-B^{\mathrm{br}}_{j+1})/\sqrt2$ for adjacent curves shows that this event has probability zero, whence $\Xi_n\to\bfone_{\mathcal O}$ almost surely. Finally, since independent Brownian bridges assign positive probability to a small uniform neighborhood of $m$ strictly ordered continuous paths between $f$ and $g$, we have $\prob(\mathcal O)>0$, completing the proof.
\end{proof}

Next, we remove external walls and allow the endpoints of the $m$ bridges to coalesce. First we recall the standard construction of Dyson Brownian motion and its bridges (see e.g.~\cite[Section~2]{oconnellwarren2016}).

Let $\mathbb W_m:=\{x\in\bbR^m:x_1\ge\cdots\ge x_m\}$ be the closed Weyl chamber with interior $\mathbb W_m^\circ$, let $V_m(x):=\prod_{1\le i<j\le m}(x_j-x_i)$ be the Vandermonde determinant, and let $p_s(a,b):=(2\pi s)^{-1/2}e^{-(a-b)^2/(2s)}$ be the standard heat kernel. For $u\in\mathbb W_m$, let $X^u$ denote $m$-particle Dyson Brownian motion started from $u$, realized as the ordered eigenvalues of $\operatorname{diag}(u)+H$ for an $m\times m$ Hermitian Brownian motion $H$ (standard real Brownian motions on the diagonal and independent real and imaginary parts of variance $t/2$ off the diagonal). Equivalently, $X^u$ is the Doob $h$-transform by $|V_m|$ of standard $m$-dimensional Brownian motion killed upon exiting $\mathbb W_m^\circ$, with transition density
\begin{equation*}
	q_m(s,x,y):=\frac{\det\bigl[p_s(x_i,y_j)\bigr]_{i,j=1}^m}{V_m(x)V_m(y)},
	\qquad \text{for }x,y\in\mathbb W_m^\circ,
\end{equation*}
with respect to $V_m(y)^2\,\rd y$.

By~\cite[Lemma~2.1]{oconnellwarren2016}, for every $s>0$ the density $q_m(s,x,y)$ extends continuously to a uniformly bounded, strictly positive function on $\mathbb W_m\times\mathbb W_m$. In particular, $X^u$ can be started from any $u\in\mathbb W_m$ and almost surely stays in $\mathbb W_m^\circ$ for all $t>0$. For any $u,u'\in\mathbb W_m$, the \emph{Dyson Brownian bridge} from $u$ to $u'$ on $[0,1]$ is the continuous process in $\mathbb W_m$ whose law on $[0,t]$ ($t\in(0,1)$) has Radon--Nikodym derivative
\begin{equation}\label{eq:dbb-rn}
	\frac{q_m(1-t,X^u(t),u')}{q_m(1,u,u')}
\end{equation}
relative to $X^u$ (it is well-defined since $q_m(1,u,u')>0$). Whenever $u,u'\in\mathbb W_m^\circ$, the factors of $V_m$ cancel in the finite-dimensional densities, recovering $m$ wall-free non-intersecting Brownian bridges.

\begin{lm}\label{lm:free}
If the rescaled endpoints under~\eqref{eq:bridge-scale} of a wall-free $m$-curve Gibbs bridge converge to weakly ordered vectors $u,u'\in\mathbb W_m$, then $X_n$ converges weakly in $C[0,1]^m$ to the Dyson Brownian bridge from $u$ to $u'$. Moreover, its curves are strictly ordered throughout $(0,1)$ almost surely.
\end{lm}

\begin{proof}
We first check that the Dyson Brownian bridge from $u$ to $u'$ depends weakly continuously on $(u,u')\in\mathbb W_m\times\mathbb W_m$ and stays strictly ordered on $(0,1)$. Coupling all $X^u$ through the same Hermitian Brownian motion $H$, Weyl's inequality gives
\begin{equation*}
	\sup_{t\ge0}\bigl\|X^u(t)-X^w(t)\bigr\|_\infty\le\|u-w\|_\infty,
\end{equation*}
so $X^u$ depends continuously on $u$.

Fix $t\in(0,1)$. Because $q_m(1-t,\cdot,\cdot)$ is uniformly bounded and continuous on $\mathbb W_m\times\mathbb W_m$ while $q_m(1,\cdot,\cdot)$ is continuous and strictly positive, the Radon--Nikodym derivative~\eqref{eq:dbb-rn} is bounded uniformly on neighborhoods of $(u,u')$ and converges pathwise under this coupling. Bounded convergence therefore gives weak continuity in $(u,u')$ on every $[0,t]$, and absolute continuity transfers almost sure strict ordering on $(0,t]$ (hence on $(0,1)$) from $X^u$ to the bridge. By symmetry of $q_m$, time reversal swaps $u$ and $u'$, yielding weak continuity on every $[t,1]$ as well. Combining two overlapping intervals gives tightness on $C[0,1]^m$, while the restrictions to $[0,t]$ determine the limit uniquely, establishing weak continuity on $[0,1]$.

For the discrete bridge $X_n$, fix $\varepsilon>0$ and sample two $m$-curve Gibbs bridges $X_n^{+,\varepsilon}$ and $X_n^{-,\varepsilon}$ by shifting both endpoints of curve $j$ upward by $(m+1-j)\lceil\varepsilon\sqrt{\nu_n n}\rceil$ or downward by $j\lceil\varepsilon\sqrt{\nu_n n}\rceil$, respectively, so that adjacent limiting endpoints are separated by at least $\varepsilon$. By Lemma~\ref{lm:monotone}, we may couple them with $X_n$ coordinatewise:
\begin{equation*}
	X_n^{-,\varepsilon}\le X_n\le X_n^{+,\varepsilon}.
\end{equation*}

For each fixed $\varepsilon>0$, both $X_n^{-,\varepsilon}$ and $X_n^{+,\varepsilon}$ converge weakly by Lemma~\ref{lm:separated}, and any subsequential joint limit $(X^{-,\varepsilon},X^{+,\varepsilon})$ satisfies $X^{-,\varepsilon}\le X^{+,\varepsilon}$. As $\varepsilon\downarrow0$, both marginals converge to the Dyson Brownian bridge from $u$ to $u'$, so any subsequential limit $(X^-,X^+)$ of $(X^{-,\varepsilon},X^{+,\varepsilon})$ obeys $X^-\le X^+$ with identical marginals, forcing $X^-=X^+$ almost surely. Consequently, for every $b>0$,
\begin{equation*}
	\lim_{\varepsilon\downarrow0}\limsup_{n\to\infty}\prob\bigl(\|X_n-X_n^{-,\varepsilon}\|_\infty>b\bigr)=0,
\end{equation*}
which yields the claimed weak convergence.
\end{proof}

As a direct consequence of Lemma~\ref{lm:free}, consider a wall-free $k$-curve Gibbs bridge on $\{0,\dots,n\}$ ($n\ge k$) with unit-spaced endpoints $x_j(0)=a+k-j$ and $x_j(n)=b+k-j$ ($1\le j\le k$), and write $\ell$ for the line joining $(0,a)$ to $(n,b)$. Whenever $(b-a)/n$ stays in a fixed compact subset of $(0,\infty)$, setting $\lambda_n:=v^{-1}((b-a)/n)\in\Theta\Subset J$ (which leaves the Gibbs bridge law unchanged by Remark~\ref{rmk:tilt-bridge}), translating vertically by $-a$, and applying~\eqref{eq:bridge-scale} gives $(x_j(nt)-\ell(nt))/\sqrt{\nu(\lambda_n)n}$, whose endpoints $(k-j)/\sqrt{\nu(\lambda_n)n}$ tend to $0$. Lemma~\ref{lm:free} therefore yields convergence to the Dyson Brownian bridge from $0$ to $0$ along every such sequence. Since $\nu(\lambda_n)$ stays bounded above and away from zero, for every $\varepsilon>0$ there exists $D>0$ such that, uniformly for all sufficiently large $n$ and all such endpoints,
\begin{equation}\label{eq:stacked-bridge}
	\prob\Bigl(\max_{1\le j\le k}\max_{0\le s\le n}\bigl|x_j(s)-\ell(s)\bigr|\le D\sqrt n\Bigr)\ge 1-\varepsilon.
\end{equation}

\subsection{Height bounds and tightness}\label{sec:tightness}

\begin{figure}[tbp]
\centering
\begin{tikzpicture}[x=1cm,y=1cm]
  \begin{scope}
    \draw[->,black!50] (0.2,0) -- (6.3,0);
    \draw[black!22,densely dotted] (0.8,0) -- (0.8,3.88);
    \draw[black!22,densely dotted] (3.3,0) -- (3.3,3.25);
    \draw[black!22,densely dotted] (5.8,0) -- (5.8,1.32);
    \foreach \x/\lab in {0.8/$t_-$,3.3/$\bar t$,5.8/$t_+$} {
      \draw[black!55] (\x,0) -- (\x,-0.07) node[below,font=\scriptsize,black] {\lab};
    }

    \fill[ProvedFill!85] (0.8,3.82) -- (5.8,1.32) -- (5.8,0.84) -- (0.8,3.34) -- cycle;
    \draw[ProvedBlue!55,thin] (0.8,3.82) -- (5.8,1.32) (0.8,3.34) -- (5.8,0.84);

    \draw[PathGray,dashed,line width=0.9pt]
      plot[domain=0.45:6.05,samples=60,variable=\x] (\x,{3.85-0.105*(\x-0.7)^2});
    \node[PathGray,font=\scriptsize] at (5.38,2.24) {$-t^2$};

    \draw[ProvedBlue!75,densely dashed,line width=0.8pt] (0.8,3.58) -- (5.8,1.08);
    \node[ProvedBlue,font=\scriptsize] at (1.42,2.78) {$\ell$};

    \draw[<->,black!75,thin] (3.3,2.35) -- (3.3,3.12);
    \node[black!85,font=\scriptsize] at (4.92,3.34) {$\ge d^2/4-K-o(1)$};
    \draw[black!55,thin] (3.96,3.26) -- (3.36,2.80);
    \node[ProvedBlue!85!black,font=\scriptsize] at (4.05,1.42) {$\mathcal T$};
    \draw[ProvedBlue!70,thin] (4.16,1.50) -- (4.38,1.72);

    \draw[ProvedBlue,line width=1.05pt]
      plot[smooth] coordinates {(0.8,3.66) (1.6,3.28) (2.4,2.90) (3.3,2.46) (4.2,2.00) (5.0,1.60) (5.8,1.16)};
    \draw[TealBlue,line width=0.95pt]
      plot[smooth] coordinates {(0.8,3.58) (1.6,3.12) (2.4,2.68) (3.3,2.22) (4.2,1.78) (5.0,1.42) (5.8,1.08)};
    \fill[ProvedBlue] (0.8,3.58) circle (0.045) (5.8,1.08) circle (0.045);

    \draw[ProbeOrange,dashed,line width=0.8pt] (0.4,0.62) -- (6.05,0.62)
      node[right,font=\scriptsize] {$-M$};
    \draw[ProbeOrange,line width=0.95pt]
      plot[smooth] coordinates {(0.45,0.42) (1.2,0.30) (2.1,0.48) (3.0,0.26) (4.0,0.44) (4.9,0.24) (5.95,0.40)};
    \node[ProbeOrange,font=\scriptsize] at (2.15,0.16) {$Y_{N,m}$};

    \node[font=\footnotesize] at (3.3,-0.62) {(a) Curvature bound};
  \end{scope}

  \begin{scope}[xshift=7.55cm]
    \fill[ProvedFill!60] (2.3,0) rectangle (4.3,3.82);

    \draw[->,black!50] (0.15,0) -- (6.45,0);
    \foreach \x/\lab in {0.6/$-3L$,2.3/$-L$,4.3/$L$,6.0/$3L$} {
      \draw[black!22,densely dotted] (\x,0) -- (\x,3.82);
      \draw[black!55] (\x,0) -- (\x,-0.07) node[below,font=\scriptsize,black] {\lab};
    }

    \draw[PathGray,dashed,thin] (0.35,0.96) -- (6.25,0.96)
      node[right,font=\scriptsize,black!70] {$-M\sqrt{\nu L}$};
    \draw[ProbeOrange,dashed,line width=0.75pt] (0.35,1.94) -- (6.25,1.94)
      node[right,font=\scriptsize] {$+M\sqrt{\nu L}$};
    \draw[ProvedBlue!70,densely dashed,line width=0.75pt] (2.3,2.30) -- (4.3,2.30);
    \node[ProvedBlue!85!black] at (3.3,2.48) {\scriptsize $+(M+1)\sqrt{\nu L}$};

    \draw[ProbeOrange,line width=1.0pt]
      plot[smooth] coordinates {(0.35,1.44) (0.98,1.72) (1.58,1.26) (2.02,1.76) (2.30,1.52)};
    \draw[ProbeOrange!75,densely dashed,line width=0.9pt]
      plot[smooth] coordinates {(2.30,1.52) (2.80,1.74) (3.32,1.38) (3.85,1.76) (4.30,1.46)};
    \draw[ProbeOrange,line width=1.0pt]
      plot[smooth] coordinates {(4.30,1.46) (4.80,1.68) (5.35,1.32) (5.80,1.74) (6.20,1.48)};
    \node[ProbeOrange,font=\scriptsize] at (3.32,1.16) {$f(u)-vu$};

    \draw[ProvedBlue,line width=1.05pt]
      plot[smooth] coordinates {(0.6,0.80) (1.35,1.95) (2.3,3.26) (3.3,3.62) (4.3,3.24) (5.25,1.92) (6.0,0.80)};
    \draw[TealBlue,line width=0.95pt]
      plot[smooth] coordinates {(0.6,0.60) (1.40,1.50) (2.3,2.80) (3.3,3.12) (4.3,2.78) (5.20,1.48) (6.0,0.60)};

    \fill[ProvedBlue] (0.6,0.80) circle (0.04) (6.0,0.80) circle (0.04)
                      (2.3,3.26) circle (0.045) (4.3,3.24) circle (0.045);
    \fill[TealBlue]   (0.6,0.60) circle (0.04) (6.0,0.60) circle (0.04)
                      (2.3,2.80) circle (0.045) (4.3,2.78) circle (0.045);

    \node[ProvedBlue,font=\scriptsize] at (3.3,3.92) {$\mathbf Q$};
    \node[font=\scriptsize,ProvedBlue!85!black] at (1.82,3.34) {$x(-L)$};
    \node[font=\scriptsize,ProvedBlue!85!black] at (4.74,3.32) {$x(L)$};

    \node[font=\footnotesize] at (3.3,-0.62) {(b) Collar comparison};
  \end{scope}
\end{tikzpicture}
\caption{(a) At the midpoint, the chord through the observed endpoints
	lies below the parabola by at least $d^2/4-K-o(1)$ on $H$.
	(b) Under $\mathbf Q$, the bottom centered curve stays above
	$(M+1)\sqrt{\nu L}$ throughout $[-L,L]$ with probability at least $\kappa$.}
\label{fig:sec72}
\end{figure}
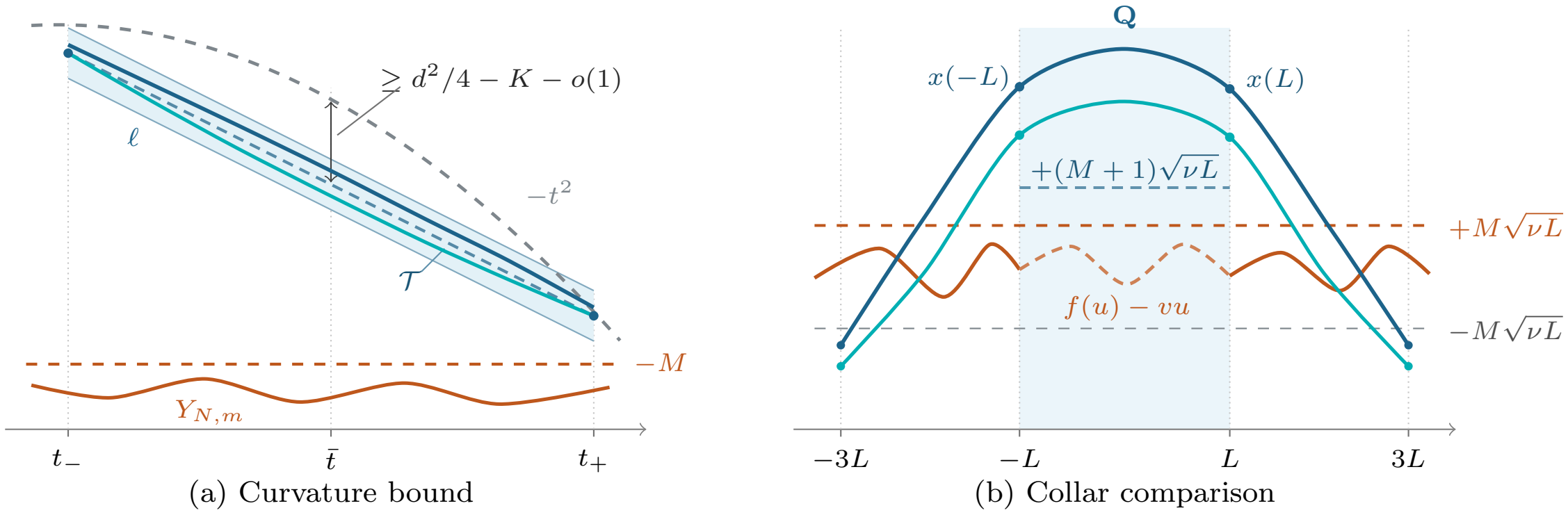

We now bound any fixed number of curves on compact time intervals. As in Proposition~\ref{prop:lower}, to bound a fixed curve $m\ge2$ from below we first locate a row on each side of $[-T,T]$ where curve $m$ is not too low, and then resample the top $m$ curves between those rows. On an interval of length $d$, the parabola $-t^2$ lies $d^2/4$ above the line segment joining its endpoints at the midpoint, whereas a wall-free comparison bridge fluctuates only by $O(\sqrt d)$ around that line by~\eqref{eq:stacked-bridge}. If curve $m$ stayed far below the parabola across the entire interval, resampling curves $1,\dots,m-1$ would pull the top curve deep below $-t^2$ at the midpoint (see Figure~\ref{fig:sec72}(a)), contradicting the tightness of $Y_{N,1}$. Using this idea, we prove the following proposition.

\begin{prop}\label{prop:height-bounds}
For every deterministic sequence $\lambda_N\in I$, every $m\ge1$, and every $T>0$,
\begin{equation}\label{eq:compact}
	\lim_{M\to\infty}\limsup_{N\to\infty}
	\prob\Bigl(\max_{1\le j\le m}\sup_{|t|\le T}|Y^{\lambda_N}_{N,j}(t)|>M\Bigr)=0.
\end{equation}
\end{prop}

\begin{proof}
Write $Y_{N,j}=Y^{\lambda_N}_{N,j}$, $y=y(\lambda_N)$, $v=v(\lambda_N)$, $\chi=\chi(\lambda_N)$, and $\tau=\tau(\lambda_N)$. Because $Y_{N,j}\le Y_{N,1}$, Lemma~\ref{lm:top-compact} bounds all $m$ curves from above, so it suffices to bound $\inf_{|t|\le T}Y_{N,m}(t)$ from below for each fixed $m\ge2$. Fix $\varepsilon>0$ and set $K:=M_{\varepsilon/2}$ from Proposition~\ref{prop:onepoint}.

For any fixed $d>0$, set $t_-:=T+1$, $t_+:=t_-+d$, and $\bar t:=(t_-+t_+)/2$. Let $r_\pm$ and $\bar r$ be the integer rows closest to $Ny+\tau N^{2/3}t_\pm$ and $Ny+\tau N^{2/3}\bar t$, with rescaled times
\begin{equation*}
	t_{\pm,N}:=\frac{r_\pm-Ny}{\tau N^{2/3}},\qquad
	\bar t_N:=\frac{\bar r-Ny}{\tau N^{2/3}}.
\end{equation*}
For all sufficiently large $N$, we have $m+1\le r_-<r_+\le N$.

Whenever $|Y_{N,1}(t_{\pm,N})+t_\pm^2|\le K$, the line segment joining $(r_-,R_{N,1}(r_-))$ to $(r_+,R_{N,1}(r_+))$ in lattice coordinates has slope $v+O_{T,d,K}(N^{-1/3})$, which for large $N$ stays in a compact neighborhood of $v(I)$. Since $r_+-r_-=d\tau N^{2/3}+O(1)$ and $\sqrt{\tau}/\chi$ is bounded on $I$, \eqref{eq:stacked-bridge} (with $k=m-1$ and $\varepsilon=1/4$) gives a constant $D>0$, independent of $d$, such that the wall-free $(m-1)$-curve Gibbs bridge law $\mathbf F$ on $\{r_-,\dots,r_+\}$ with endpoints $R_{N,1}(r_\pm)+m-1-j$ ($1\le j\le m-1$) stays within $D\sqrt d$ of that line in rescaled coordinates with probability at least $3/4$ for all large $N$.

Now choose $d>0$ large enough that $d^2/4>2K+D\sqrt d+1$, set $M:=t_+^2+K+D\sqrt d+1$, and define the $\cF^{1,m-1}_{\mathrm{ext}}(r_-,r_+)$-measurable events
\begin{equation*}
	H:=\bigl\{|Y_{N,1}(t_{\pm,N})+t_\pm^2|\le K\bigr\},\qquad
	G:=\Bigl\{\max_{r_-\le s\le r_+}Y_{N,m}\Bigl(\frac{s-Ny}{\tau N^{2/3}}\Bigr)<-M\Bigr\},
\end{equation*}
so that $\prob(H^c)\le 2\varepsilon$ for large $N$ by Proposition~\ref{prop:onepoint} and Remark~\ref{rmk:onepoint-lattice}. On $H$, the line $\ell$ joining $(t_{-,N},Y_{N,1}(t_{-,N}))$ to $(t_{+,N},Y_{N,1}(t_{+,N}))$ in rescaled coordinates satisfies
\begin{equation*}
	\ell(\bar t_N)=\frac{Y_{N,1}(t_{-,N})+Y_{N,1}(t_{+,N})}{2}+o(1)\le-\bar t^2-\frac{d^2}{4}+K+o(1),\qquad
	\min_{t\in[t_{-,N},t_{+,N}]}\ell(t)\ge-t_+^2-K,
\end{equation*}
since $(t_-^2+t_+^2)/2=\bar t^2+d^2/4$. Let $\mathcal T$ be the event that curves $1,\dots,m-1$ stay within distance $D\sqrt d$ of $\ell$ across all rows in $[r_-,r_+]$. By our choices of $d$ and $M$, every configuration in $H\cap\mathcal T$ satisfies, for large $N$,
\begin{equation*}
	Y_{N,1}(\bar t_N)<-\bar t^2-K
	\qquad\text{and}\qquad
	Y_{N,m-1}\Bigl(\frac{s-Ny}{\tau N^{2/3}}\Bigr)\ge-M+1\quad \text{for all } r_-\le s\le r_+.
\end{equation*}

Condition on $\cF^{1,m-1}_{\mathrm{ext}}(r_-,r_+)$. At $s\in\{r_-,r_+\}$, lifting curve $j$ to $R_{N,1}(s)+m-1-j$ for $1\le j\le m-1$ while keeping the lower wall $R_{N,m}$ yields a bridge law $\widetilde{\mathbf P}$ stochastically above the true conditional law (by Proposition~\ref{prop:gibbs} and Lemma~\ref{lm:monotone}). Removing the lower wall $R_{N,m}$ from $\widetilde{\mathbf P}$ recovers the wall-free bridge law $\mathbf F$ defined above, which satisfies $\mathbf F(\mathcal T)\ge3/4$ on $H$.

On $G\cap H$, every configuration in $\mathcal T$ satisfies $R_{N,m-1}(s)>R_{N,m}(s)$ and $R_{N,m-1}(s-1)>R_{N,m}(s)$ for all $r_-<s\le r_+$ (since $\chi N^{1/3}>v$ for large $N$), so the lower-wall factor in~\eqref{eq:Xi} equals $1$ on $\mathcal T$ and lies in $[0,1]$ everywhere; hence $\widetilde{\mathbf P}(\mathcal T)\ge\mathbf F(\mathcal T)\ge3/4$. Since $H\cap\mathcal T\subset\{Y_{N,1}(\bar t_N)<-\bar t^2-K\}$ and the latter event is decreasing, stochastic domination gives, on $G\cap H$,
\begin{equation*}
	\prob\bigl(Y_{N,1}(\bar t_N)<-\bar t^2-K\bigm|\cF^{1,m-1}_{\mathrm{ext}}(r_-,r_+)\bigr)
	\ge\widetilde{\mathbf P}\bigl(Y_{N,1}(\bar t_N)<-\bar t^2-K\bigr)
	\ge\widetilde{\mathbf P}(\mathcal T)
	\ge\tfrac34.
\end{equation*}
Integrating over $G\cap H$ yields
\begin{equation*}
	\tfrac34\,\prob(G\cap H)\le\prob\bigl(Y_{N,1}(\bar t_N)<-\bar t^2-K\bigr)\le\varepsilon
\end{equation*}
for large $N$ (again by Proposition~\ref{prop:onepoint} and Remark~\ref{rmk:onepoint-lattice}). Combined with $\prob(H^c)\le2\varepsilon$, this yields $\prob(G)=O(\varepsilon)$ for large $N$. Repeating the argument on $[-t_+,-t_-]$ shows that, outside an event of probability $O(\varepsilon)$, both windows corresponding to $[-t_+,-t_-]$ and $[t_-,t_+]$ contain a row where $R_{N,m}(s)\ge T_{N,\lambda_N}(s)-M\chi N^{1/3}$.

Define $s_-$ as the smallest row in the left window and $s_+$ as the largest row in the right window satisfying $R_{N,m}(s)\ge T_{N,\lambda_N}(s)-M\chi N^{1/3}$. By Section~\ref{sec:rows}, $(s_-,s_+)$ is a stopping domain for $\cF^{1,m}_{\mathrm{ext}}$ that is nonempty outside a probability $O(\varepsilon)$ event and encloses all integer rows for $[-T,T]$ whenever it is nonempty. By Proposition~\ref{prop:gibbs}, we may resample the top $m$ curves on $[s_-,s_+]$.

On $(s_-,s_+)\ne\varnothing$, we lower the endpoints of curves $1,\dots,m$ at $s\in\{s_-,s_+\}$ to
\begin{equation*}
	\bigl\lfloor T_{N,\lambda_N}(s)-M\chi N^{1/3}\bigr\rfloor+m-j\qquad \text{for }1\le j\le m,
\end{equation*}
which lies below $R_{N,j}(s)\ge R_{N,m}(s)+m-j$, and remove the lower wall $R_{N,m+1}$. By Lemma~\ref{lm:monotone}, the resulting wall-free $m$-curve bridge lies stochastically below the true conditional law.

The endpoints of the resulting bridge sit at rescaled height $-M+O(N^{-1/3})$ and its length obeys $s_+-s_-\asymp N^{2/3}$, so a second application of~\eqref{eq:stacked-bridge} (with $k=m$) gives $M'>M$ such that this lower bridge stays above $-M'$ throughout $[s_-,s_+]$ with probability at least $1-\varepsilon$ for large $N$, uniformly in $s_\pm$. Stochastic domination transfers this bound to $Y_{N,m}$ on $[-T,T]$; taking expectation over $(s_-,s_+)\ne\varnothing$ and adding $\prob((s_-,s_+)=\varnothing)=O(\varepsilon)$ establishes~\eqref{eq:compact}.
\end{proof}

To compare the Gibbs bridge on an interior interval $[-L,L]$ against a wall-free bridge, we resample on the larger interval $[-3L,3L]$ so that the paths have uniformly positive probability of staying strictly above the lower wall throughout $[-L,L]$ regardless of how close the boundary data sit to the wall (see Figure~\ref{fig:sec72}(b)).

\begin{lm}\label{lm:collar}
Fix $\lambda\in I$ with $v=v(\lambda)$ and $\nu=\nu(\lambda)$, and let $\mathbf P$ be the law of an $m$-curve Gibbs bridge $x=(x_1,\dots,x_m)$ on $\{-3L,\dots,3L\}$ with lower wall $f$ and no upper wall. Assume that for some $M>0$,
\begin{equation*}
	x_m(\pm 3L)\ge\pm 3vL-M\sqrt{\nu L},\qquad f(u)\le vu+M\sqrt{\nu L}\quad \text{for all }|u|\le 3L.
\end{equation*}
For each admissible endpoint pair $e=(u^-,u^+)\in\bbZ^m\times\bbZ^m$, let $\mathbf F_e$ be the wall-free $m$-curve Gibbs bridge law on $[-L,L]$ with endpoints $u^\pm$ at $\pm L$, and set $e_x:=(x(-L),x(L))$. Then there exists $C=C(I,m,M)<\infty$ such that, for all sufficiently large $L$, every event $E$ depending only on the paths on $[-L,L]$, and every nonempty set $K$ of admissible endpoint pairs,
\begin{equation*}
	\mathbf P(E,\,e_x\in K)\le C\sup_{e\in K}\mathbf F_e(E).
\end{equation*}
\end{lm}

\begin{proof}
Let $\mathbf P^\circ$ be the $m$-curve Gibbs bridge law obtained by replacing $f(u)$ with $-\infty$ for $-L<u\le L$, which removes from~\eqref{eq:Xi} the middle lower-wall factor
\begin{equation*}
	W:=\prod_{u=-L+1}^L\bfone\bigl\{x_m(u)>f(u)\bigr\}\,\iota\bigl(x_m(u-1)-f(u)\bigr).
\end{equation*}
Conditionally on the paths on $[-3L,-L]\cup[L,3L]$, the middle block under $\mathbf P^\circ$ has law $\mathbf F_{e_x}$. Since $\mathbf P$ has density $W/\mathbf E^\circ[W]$ relative to $\mathbf P^\circ$ and $0\le W\le1$, the tower property gives
\begin{equation*}
	\mathbf P(E,\,e_x\in K)
	=\frac{\mathbf E^\circ\bigl[W\bfone_{\{E,\,e_x\in K\}}\bigr]}{\mathbf E^\circ[W]}
	\le\frac{\mathbf E^\circ\bigl[\mathbf F_{e_x}(E)\bfone_{\{e_x\in K\}}\bigr]}{\mathbf E^\circ[W]}
	\le\frac{\sup_{e\in K}\mathbf F_e(E)}{\mathbf E^\circ[W]}.
\end{equation*}
It therefore suffices to show that $\mathbf E^\circ[W]\ge\kappa$ for a constant $\kappa=\kappa(I,m,M)>0$ and all sufficiently large $L$.

Remove the remaining lower walls and lower the endpoints of curve $j$ at $\pm3L$ to $\lfloor\pm3vL-(M+j)\sqrt{\nu L}\rfloor$. Since $x_j(\pm3L)\ge x_m(\pm3L)\ge\pm3vL-M\sqrt{\nu L}$, the resulting wall-free bridge law $\mathbf Q$ is stochastically below $\mathbf P^\circ$ by Lemma~\ref{lm:monotone}. Reindexing by $s=u+3L\in\{0,\dots,6L\}$ and translating vertically by $+\lfloor 3vL\rfloor$, the rescaling~\eqref{eq:bridge-scale} of length $6L$ gives
\begin{equation*}
	\frac{x_j(u)-vu}{\sqrt{6\nu L}}+O(L^{-1/2})
	\qquad\text{at }t=\frac{u+3L}{6L},
\end{equation*}
with both endpoints of curve $j$ converging to $-(M+j)/\sqrt6$.

By Lemma~\ref{lm:separated}, these rescaled bridges converge weakly along every sequence in $I$ to $m$ non-intersecting standard Brownian bridges on $[0,1]$ whose law does not depend on $\lambda$. For these limiting bridges, the event that the bottom curve stays strictly above $(M+1)/\sqrt6$ on $[1/3,2/3]$ has positive probability. By weak convergence and compactness of $I$, there exists $\kappa=\kappa(I,m,M)>0$ such that
\begin{equation*}
	\mathbf Q\Bigl(x_m(u)>vu+(M+1)\sqrt{\nu L}\ \text{for all }|u|\le L\Bigr)\ge\kappa
\end{equation*}
for all sufficiently large $L$. Since this event is increasing, the same lower bound holds under $\mathbf P^\circ$. On this event, for large $L$ we have $x_m(u)>f(u)$ and $x_m(u-1)>f(u)$ for all $-L<u\le L$, so $W=1$ and hence $\mathbf E^\circ[W]\ge\kappa$.
\end{proof}
We are now ready to prove the tightness of $(Y^{\lambda_N}_{N,j})_{j\ge1}$.
\begin{prop}\label{prop:tightness}
For every deterministic sequence $\lambda_N\in I$, the sequence of ensembles $Y^{\lambda_N}_N=(Y^{\lambda_N}_{N,j})_{j\ge1}$ is tight in $C(\bbR\times\bbZ_{>0})$. Furthermore, every subsequential limit $Y=(Y_j)_{j\ge1}$ almost surely satisfies $Y_1(t)>Y_2(t)>\cdots$ for all $t\in\bbR$.
\end{prop}

\begin{proof}
Write $Y_{N,j}=Y^{\lambda_N}_{N,j}$, $v=v(\lambda_N)$, $\nu=\nu(\lambda_N)$, $\chi=\chi(\lambda_N)$, and $\tau=\tau(\lambda_N)$. Fix a block $[-T,T]\times\{1,\dots,m\}$ and $\varepsilon>0$. Let $s_0$ be the integer row nearest $Ny(\lambda_N)$ and let $L$ be the integer nearest $2T\tau N^{2/3}$. Resampling the top $m$ curves on $\{s_0-3L,\dots,s_0+3L\}$ with lower wall $R_{N,m+1}$, reindex the rows by $u=s-s_0\in\{-3L,\dots,3L\}$ and shift vertically by $-\lfloor T_{N,\lambda_N}(s_0)\rfloor$. The shifted paths
\begin{equation*}
	x_j(u):=R_{N,j}(s_0+u)-\bigl\lfloor T_{N,\lambda_N}(s_0)\bigr\rfloor
\end{equation*}
have the same Gibbs bridge law and satisfy $x_j(u)-vu=\chi N^{1/3}Y_{N,j}(t)+O(1)$ at the rescaled time $t$ of row $s_0+u$, with $[-3L,3L]$ corresponding to $[-6T,6T]$ and $[-L,L]$ to $[-2T,2T]$ up to $o(1)$.

Since $\sqrt{\nu L}/(\chi N^{1/3})\to\sqrt{4T}$ by~\eqref{eq:scale-balance}, by Proposition~\ref{prop:height-bounds} there exists $M>0$ such that, outside an event of probability at most $\varepsilon$ for all large $N$, all $m+1$ shifted paths obey $|x_j(u)-vu|\le M\sqrt{\nu L}$ for all $|u|\le 3L$. Let $K_M$ be the set of admissible endpoint pairs $e=(u^-,u^+)$ satisfying $|u^\pm_j\mp vL|\le M\sqrt{\nu L}$ for all $1\le j\le m$, and let $A$ be the event that $x_m(\pm3L)\ge\pm3vL-M\sqrt{\nu L}$ and $x_{m+1}(u)\le vu+M\sqrt{\nu L}$ for all $|u|\le 3L$. Then $A$ is measurable with respect to $\cF_{\mathrm{ext}}:=\cF^{1,m}_{\mathrm{ext}}(s_0-3L,s_0+3L)$, and the all-curves bound implies $A\cap\{e_x\in K_M\}$, whose complement thus has probability at most $\varepsilon$. For any middle-block event $E$, applying Lemma~\ref{lm:collar} conditionally on $\cF_{\mathrm{ext}}$ yields, with $C_M:=C(I,m,M)$ and all large $N$,
\begin{equation*}
	\prob(E)\le\varepsilon+\bbE\bigl[\bfone_A\,\prob(E,\,e_x\in K_M\mid\cF_{\mathrm{ext}})\bigr]\le\varepsilon+C_M\sup_{e\in K_M}\mathbf F_e(E).
\end{equation*}

View each wall-free bridge $\mathbf F_e$ in the rescaled coordinates of $(Y_{N,1},\dots,Y_{N,m})$ on $[-T,T]$, and define the open subset
\begin{equation*}
	\mathcal U:=\bigl\{(f_1,\dots,f_m)\in C[-T,T]^m:f_1>\cdots>f_m\ \text{on }[-T,T]\bigr\}.
\end{equation*}
Being open in $C[-T,T]^m$, $\mathcal U$ is Polish, and every $\mathbf F_e|_{[-T,T]}$ is supported on $\mathcal U$ for large $N$.

For any sequence with $N\to\infty$ and $e\in K_M$, the rescaled endpoints stay bounded and hence converge along a subsequence. By Lemma~\ref{lm:free} and $\nu\tau/\chi^2=2$ in~\eqref{eq:scale-balance}, $\mathbf F_e$ converges weakly to a Dyson Brownian bridge law of diffusivity $2$ on $[-2T,2T]$, which is almost surely strictly ordered on $[-T,T]\subset(-2T,2T)$, hence supported on $\mathcal U$.

Thus the family $\{\mathbf F_e|_{[-T,T]}:e\in K_M\}$ for large $N$ is relatively compact in the space of probability measures on $\mathcal U$. By Prokhorov's theorem, there exists a compact set $\mathcal K\subset\mathcal U$ with $\sup_{e\in K_M}\mathbf F_e(\mathcal K^c)\le\varepsilon/C_M$ for all large $N$. Taking $E=\mathcal K^c$ in the comparison bound above gives
\begin{equation*}
	\prob\bigl((Y_{N,1},\dots,Y_{N,m})|_{[-T,T]}\notin\mathcal K\bigr)\le 2\varepsilon
\end{equation*}
for all large $N$. Since $\mathcal K$ is compact in $C[-T,T]^m$, letting $\varepsilon\downarrow0$ gives tightness on $[-T,T]$, while the portmanteau theorem and $\mathcal K\subset\mathcal U$ imply that every subsequential limit $Y$ satisfies $(Y_1,\dots,Y_m)|_{[-T,T]}\in\mathcal U$ almost surely. Letting $T\to\infty$ and $m\to\infty$ extends both tightness and strict ordering to all of $\bbR\times\bbZ_{>0}$. 
\end{proof}

\subsection{The Brownian Gibbs property and identification up to a shift}\label{sec:shift}

Recall the following specialization of the strong characterization theorem of Aggarwal and Huang~\cite[Corollary~2.11(2)]{aggarwal2025}, taken with curvature $2^{-1/2}$ and zero slope. 

\begin{thm}[Aggarwal--Huang]\label{thm:AH}
Let $\mathcal L=(\mathcal L_j)_{j\ge1}$ be an ensemble of strictly ordered continuous curves on $\bbR$ having the Brownian Gibbs property with diffusion coefficient $1$, and suppose that the collection of one-point marginals $\{\mathcal L_1(t)+t^2/\sqrt2:t\in\bbR\}$ is tight. Then $\mathcal L$ has the distribution of $\bigl((\cA_j(t)-t^2)/\sqrt2+C'\bigr)_{j\ge1}$ for some finite random variable $C'$ independent of the Airy line ensemble $\cA$.
\end{thm}

\begin{prop}\label{prop:shift}
Every subsequential limit $Y=(Y_j)_{j\ge1}$ in Proposition~\ref{prop:tightness} has the Brownian Gibbs property with diffusion coefficient $2$, and has the distribution of $(\cA_j(t)-t^2+C)_{j\ge1}$ for a finite random variable $C$ independent of $\cA$.
\end{prop}

\begin{proof}
Write $Y_N:=Y^{\lambda_N}_N$ and evaluate $y,\nu,\chi,\tau$ at $\lambda_N$. We first verify the Brownian Gibbs property for its subsequential limits on a fixed block $[a,b]\times\{r,\dots,m\}$. Pass to a convergent subsequence and apply the Skorokhod representation theorem so that $Y_N\to Y$ almost surely in $C(\bbR\times\bbZ_{>0})$. Set
\begin{equation*}
	a_N:=\bigl\lceil Ny+a\tau N^{2/3}\bigr\rceil,\qquad
	b_N:=\bigl\lfloor Ny+b\tau N^{2/3}\bigr\rfloor,
\end{equation*}
so that the discrete open interval $(a_N,b_N)$ maps into $(a,b)$ in rescaled time. Almost surely, the rescaled endpoints at $a_N$ and $b_N$ and the exterior curves $Y_{N,r-1}$ and $Y_{N,m+1}$ on $[a,b]$ (with $Y_0\equiv+\infty$ if $r=1$) converge to the boundary data of $Y$, which are strictly ordered by Proposition~\ref{prop:tightness}.

Lemma~\ref{lm:separated} therefore applies to the conditional Gibbs bridge on $[a_N,b_N]\times\{r,\dots,m\}$, and the relation $\nu\tau/\chi^2=2$ in~\eqref{eq:scale-balance} identifies its weak limit as $m-r+1$ independent Brownian bridges of diffusion coefficient $2$ on $[a,b]$ conditioned to stay strictly ordered between $Y_{r-1}$ and $Y_{m+1}$.

Testing the discrete Gibbs identity of Proposition~\ref{prop:gibbs} against $F(Y_N)G(Y_N)$ for any bounded continuous functional $F$ on $C([a,b]\times\{r,\dots,m\})$ and any bounded continuous cylinder function $G$ depending only on the exterior outside $(a,b)\times\{r,\dots,m\}$, and passing to the limit by bounded convergence, we obtain the corresponding conditional expectation identity for $Y$. Extending from cylinder functions to the full exterior $\sigma$-field via the monotone class theorem establishes the Brownian Gibbs property with diffusion coefficient $2$.

Now set $\mathcal L:=Y/\sqrt2$, which is almost surely strictly ordered (by Proposition~\ref{prop:tightness}) and has the Brownian Gibbs property with diffusion coefficient $1$. By Proposition~\ref{prop:onepoint} and the portmanteau theorem, $\{\mathcal L_1(t)+t^2/\sqrt2:t\in\bbR\}$ is tight. Applying Theorem~\ref{thm:AH} to $\mathcal L$ with $C:=\sqrt2\,C'$ completes the proof.
\end{proof}

\clearpage
\section{Proof of Theorem~\texorpdfstring{\ref{thm:main}}{\getrefnumber{thm:main}}}
\label{sec:airy}

With tightness (Proposition~\ref{prop:tightness}) and identification up to an independent vertical shift $C$ (Proposition~\ref{prop:shift}) established, it remains to show that $C=0$ and extend the south-east limit to the remaining three corners. In Section~\ref{sec:removal}, we take the scaling limit of the centered probe identity~\eqref{eq:centered-probe} and match it with Rains's exponential moment identity to force $C=0$. Section~\ref{sec:symmetries} then uses symmetries to conclude the proofs of Theorem~\ref{thm:main} and Corollary~\ref{cor:TW}.

\subsection{The limiting probe and removal of the shift}\label{sec:removal}

To determine the random shift $C$, let $B$ be a two-sided standard Brownian motion with $B(0)=0$. For $r>0$ and $f\in\Cloc$, define
\begin{equation}\label{eq:functional}
	\cF_r(f):=e^{-r^3/3}\,\bbE_B\exp\Bigl(r\sup_{t\in\bbR}
	\bigl\{f(t)+\sqrt2\,B(t)-2r\,t_-\bigr\}\Bigr),
	\qquad t_-:=\max\{-t,0\},
\end{equation}
taking values in $[0,\infty]$, with $B$ chosen independently of $f$ whenever $f$ is random. Notice that $\cF_r(f+u)=e^{ru}\cF_r(f)$ for every constant $u\in\bbR$.

On the Airy side, Corwin, Liu, and Wang~\cite[Corollary~2.12(c)]{corwin2015} identify the law of the supremum
\begin{equation*}
	X_r:=\sup_{t\in\bbR}\bigl\{\cA_1(t)-t^2+\sqrt2\,B(t)-2r\,t_-\bigr\}
\end{equation*}
as the Baik--Rains distribution $H(\,\cdot\,;w_+,w_-)$ with parameters $(w_+,w_-)=(r/2,0)$, where the drift is $4w_+t$ on the negative half-line and $-4w_-t$ on the positive half-line~\cite{baik2000}. Rains's exponential moment identity~\cite[Lemma~5.3]{rains2000} then gives $\bbE[e^{rX_r}]=\exp(\frac83(w_+^3+w_-^3))=e^{r^3/3}$, which cancels the prefactor in~\eqref{eq:functional} and yields
\begin{equation}\label{eq:rains}
	\bbE\bigl[\cF_r(\cA_1-t^2)\bigr]=1,\qquad r>0.
\end{equation}
Next, we prove the matching identity for every subsequential limit $Y_1$.

\begin{lm}\label{lm:unit-mean}
Every subsequential limit $Y_1$ of $Y^{\lambda_N}_{N,1}$ satisfies $\bbE[\cF_r(Y_1)]=1$ for every $r>0$.
\end{lm}

\begin{proof}
Fix $r>0$ and pass to a subsequence along which $Y^{\lambda_N}_{N,1}\Longrightarrow Y_1$ in $\Cloc$. By~\eqref{eq:functional}, we need to show that $\bbE\exp\bigl(r\sup_{t\in\bbR}\{Y_1(t)+\sqrt2\,B(t)-2r\,t_-\}\bigr)=e^{r^3/3}$. Throughout the proof we evaluate $x,y,v,\nu,\chi,\tau$ at $\lambda_N$, set
\begin{equation*}
	k:=\frac{r}{\chi N^{1/3}},\qquad n:=\lfloor Ny\rfloor,\qquad
	t_s:=\frac{s-Ny}{\tau N^{2/3}}\quad \text{for }0\le s\le N,
\end{equation*}
and recall $X_s,W_s,S_{N,\lambda_N}=\max_{0\le s\le N}(X_s-W_s)$ and the tilted joint law $\widetilde\prob:=\widetilde\prob_{\lambda_N,k}$ (with expectation $\widetilde\bbE$) from Section~\ref{sec:witness}. Under $\widetilde\prob$, only the first $n$ walk increments are tilted to $\pi_{\lambda_N+k}$ while the rest keep law $\pi_{\lambda_N}$, so in $\frac{1}{\chi}S_{N,\lambda_N}=\max_{0\le s\le N}(\frac{X_s}{\chi}-\frac{W_s}{\chi})$, the path term $X_s/\chi$ tracks $Y_1$ while the walk term $-W_s/\chi$ acquires a one-sided drift on $s\le n$ and converges to $\sqrt2\,B-2r\,t_-$. Since $kN^{1/3}S_{N,\lambda_N}=\frac{r}{\chi}S_{N,\lambda_N}$, identity~\eqref{eq:centered-probe} reads
\begin{equation*}
	\widetilde\bbE\bigl[e^{\frac{r}{\chi}S_{N,\lambda_N}}\bigr]
	=\exp\Bigl(N\Upsilon_{\lambda_N}(k)+(Ny-n)\bigl(\psi(\lambda_N,k)+kv\bigr)\Bigr)\,e^{-N\Psi(\lambda_N,k)}\bbE\bigl[e^{-kD_0}\bigr].
\end{equation*}

Since $k\to0$ uniformly on $I$, combining Lemma~\ref{lm:compare}(i) with Theorem~\ref{thm:mean}(ii) implies
\[
	e^{-N\Psi(\lambda_N,k)}\bbE[e^{-kD_0}]\to1\qquad\text{as }N\to\infty.
\]
In the exponential prefactor, $N\Upsilon_{\lambda_N}(k)=\frac13N\chi^3k^3+O(Nk^4)=r^3/3+O(N^{-1/3})$ by~\eqref{eq:cubic}, while $(Ny-n)(\psi(\lambda_N,k)+kv)=O(k^2)=O(N^{-2/3})$ by~\eqref{eq:psi-bounds}. Hence $\widetilde\bbE[e^{\frac{r}{\chi}S_{N,\lambda_N}}]\to e^{r^3/3}$ as $N\to \infty$, and it remains to identify $\lim_{N\to\infty}\widetilde\bbE[e^{\frac{r}{\chi}S_{N,\lambda_N}}]$ with $\bbE\exp\bigl(r\sup_{t\in\bbR}\{Y_1(t)+\sqrt2\,B(t)-2r\,t_-\}\bigr)$.

We first fix an integer $T\ge1$ and find the weak limit of the maximum over $|t_s|\le T$. For $0\le s<N$ (which holds for all $|t_s|\le T$ once $N$ is large), using $\Rb(s)=R_N(s+1)$ and $T_{N,\lambda_N}(s)=T_{N,\lambda_N}(s+1)-v$ in~\eqref{eq:Y} and~\eqref{eq:centered-vars} gives
\begin{equation*}
	\frac{X_s}{\chi}
	=Y^{\lambda_N}_{N,1}\Bigl(t_s+\frac{1}{\tau N^{2/3}}\Bigr)+\frac{v}{\chi N^{1/3}}
	=Y^{\lambda_N}_{N,1}\bigl(t_s+O(N^{-2/3})\bigr)+O(N^{-1/3}).
\end{equation*}
For the walk term, define $\mathcal W_N$ at the mesh points $t_s$ by $\mathcal W_N(t_s):=-W_s/\chi$ for $0\le s\le N$ and extend by linear interpolation (and by constants outside $[t_0,t_N]$). Since $\omega_{n+1},\dots,\omega_N$ have mean $v$, we have $\widetilde\bbE[\mathcal W_N(t_s)]=0$ for $s\ge n$. For $s\le n$, $\Sigma_s-\Sigma_n=-\sum_{j=s+1}^n\omega_j$ has steps of mean $v(\lambda_N+k)=v-\nu k+O(k^2)$, so using $\nu\tau/\chi^2=2$ from~\eqref{eq:scale-balance} gives
\begin{equation*}
	\widetilde\bbE\bigl[\mathcal W_N(t_s)\bigr]
	=-\frac{(n-s)\bigl(v-v(\lambda_N+k)\bigr)}{\chi N^{1/3}}
	=-2r(-t_s)+O\bigl(N^{-1/3}(1+|t_s|)\bigr).
\end{equation*}

Since $t_n=O(N^{-2/3})$, $\widetilde\bbE[\mathcal W_N(t)]\to-2r\,t_-$ uniformly on compact intervals. On either side of $n$, the centered increments are independent with variance $\nu+O(k)$ and uniformly bounded fourth moments. As $(\nu+O(k))\tau/\chi^2\to2$ by~\eqref{eq:scale-balance}, Donsker's invariance principle on both half-lines gives $\mathcal W_N-\widetilde\bbE\mathcal W_N\Longrightarrow\sqrt2\,B$ in $\Cloc$, and hence $\mathcal W_N\Longrightarrow\sqrt2\,B-2r\,t_-$.

By independence of $R_N$ and the walk under $\widetilde\prob$, $(Y^{\lambda_N}_{N,1},\mathcal W_N)\Longrightarrow(Y_1,\sqrt2\,B-2r\,t_-)$ in $\Cloc^2$ with $B$ independent of $Y_1$. Tightness in $\Cloc^2$ implies that replacing $\max_{|t_s|\le T}(X_s-W_s)/\chi$ by $\sup_{|t|\le T}(Y^{\lambda_N}_{N,1}(t)+\mathcal W_N(t))$ gives an error tending to $0$ in probability, so the continuous mapping theorem yields
\begin{equation}\label{eq:local-max}
	\max_{|t_s|\le T}\frac{X_s-W_s}{\chi}
	\Longrightarrow\sup_{|t|\le T}\bigl\{Y_1(t)+\sqrt2\,B(t)-2r\,t_-\bigr\}.
\end{equation}

To get the convergence of the expectation $\widetilde\bbE[e^{\frac{r}{\chi}S_{N,\lambda_N}}]$ from the weak convergence~\eqref{eq:local-max}, we need uniform integrability of the truncated exponentials and decay of the tail $|t_s|\ge T$. Both follow from the second-moment tail bound
\begin{equation}\label{eq:ui-tail}
	\limsup_{N\to\infty}\widetilde\bbE\Bigl[\max_{|t_s|\ge T} e^{\frac{2r}{\chi}(X_s-W_s)}\Bigr]
	\le C_r e^{-c_0 T^2},\qquad T\in\bbZ_{\ge0}.
\end{equation}
To prove~\eqref{eq:ui-tail}, partition $\{0,\dots,N\}$ into unit time blocks $B_m:=\{0\le s\le N:m\le|t_s|<m+1\}$ for integers $m\ge0$. Since $\{|t_s|\ge T\}=\bigcup_{m\ge T}B_m$, independence of $R_N$ and the walk under $\widetilde\prob$ gives
\begin{equation*}
	\widetilde\bbE\Bigl[\max_{|t_s|\ge T} e^{\frac{2r}{\chi}(X_s-W_s)}\Bigr]
	\le\sum_{\substack{m\ge T\\ B_m\ne\varnothing}}\bbE\Bigl[\max_{s\in B_m} e^{\frac{2r}{\chi}X_s}\Bigr]\,\widetilde\bbE\Bigl[\max_{s\in B_m} e^{-\frac{2r}{\chi}W_s}\Bigr].
\end{equation*}

On $B_m$, we have $(s-Ny)^2/N^{4/3}=\tau^2 t_s^2\ge\tau^2 m^2$, so $X_s\le\max_{0\le j\le N}\bigl(X_j+\varkappa(j-Ny)^2/N^{4/3}\bigr)-\varkappa\tau^2 m^2$ with $\varkappa>0$ from Lemma~\ref{lm:envelope}. Integrating the super-exponential tail of Lemma~\ref{lm:envelope} (using that $2r/\chi$ stays bounded on $I$) gives $c_1:=\inf_I(2r\varkappa\tau^2/\chi)>0$ such that
\begin{equation*}
	\bbE\Bigl[\max_{s\in B_m} e^{\frac{2r}{\chi}X_s}\Bigr]
	\le e^{-c_1 m^2}\,\bbE\Bigl[\exp\Bigl(\frac{2r}{\chi}\max_{0\le j\le N}\Bigl\{X_j+\varkappa\frac{(j-Ny)^2}{N^{4/3}}\Bigr\}\Bigr)\Bigr]
	\le C_1 e^{-c_1 m^2}.
\end{equation*}

For the walk factor, write $\widetilde\Sigma_s:=\Sigma_s-\Sigma_n-\widetilde\bbE(\Sigma_s-\Sigma_n)$, so that $W_s=\widetilde\bbE W_s+\widetilde\Sigma_s/N^{1/3}$. Since $v$ is strictly decreasing on $J$ and $k>0$, we have $\widetilde\bbE W_s\ge0$ for all $s$, whence $-\frac{2r}{\chi}W_s\le-\frac{2r}{\chi N^{1/3}}\widetilde\Sigma_s=-2k\widetilde\Sigma_s$. On $B_m$, $|n-Ny|\le1$ gives $|s-n|\le(m+1)\tau N^{2/3}+1$. Applying Doob's $L^2$ maximal inequality to the two nonnegative submartingales $e^{-k\widetilde\Sigma_{n\pm j}}$ (over $0\le j\le(m+1)\tau N^{2/3}+1$, truncated at $0$ and $N$) together with the single-step bound $\widetilde\bbE[e^{\pm2k(\omega_j-\widetilde\bbE\omega_j)}]\le e^{Ck^2}$ from~\eqref{eq:tilt} and~\eqref{eq:psi-bounds} yields
\begin{equation*}
	\widetilde\bbE\Bigl[\max_{s\in B_m} e^{-\frac{2r}{\chi}W_s}\Bigr]
	\le 8\exp\Bigl(Ck^2\bigl((m+1)\tau N^{2/3}+1\bigr)\Bigr)
	\le C_2 e^{C_2' m},
\end{equation*}
since $k^2N^{2/3}=r^2/\chi^2$ is bounded on $I$. Multiplying the two bounds and summing over $m\ge T$ gives $\sum_{m\ge T}C_1C_2e^{C_2'm-c_1m^2}\le C_r e^{-c_0T^2}$ with $c_0:=c_1/2$, proving~\eqref{eq:ui-tail}.

Fix an integer $T\ge1$. Taking $T=0$ in~\eqref{eq:ui-tail} gives $\limsup_{N\to\infty}\widetilde\bbE[e^{\frac{2r}{\chi}S_{N,\lambda_N}}]\le C_r$, so the truncated exponentials $\exp\bigl(\frac{r}{\chi}\max_{|t_s|\le T}(X_s-W_s)\bigr)\le e^{\frac{r}{\chi}S_{N,\lambda_N}}$ have uniformly bounded second moments for large $N$, hence are uniformly integrable. Combining~\eqref{eq:local-max} with continuity of $z\mapsto e^{rz}$ and uniform integrability yields
\begin{equation*}
	\lim_{N\to\infty}\widetilde\bbE\exp\Bigl(\frac{r}{\chi}\max_{|t_s|\le T}(X_s-W_s)\Bigr)
	=\bbE\exp\Bigl(r\sup_{|t|\le T}\bigl\{Y_1(t)+\sqrt2\,B(t)-2r\,t_-\bigr\}\Bigr).
\end{equation*}
Moreover, by Cauchy--Schwarz, for large $N$,
\begin{equation*}
	0\le\widetilde\bbE\bigl[e^{\frac{r}{\chi}S_{N,\lambda_N}}\bigr]
	-\widetilde\bbE\exp\Bigl(\frac{r}{\chi}\max_{|t_s|\le T}(X_s-W_s)\Bigr)
	\le\widetilde\bbE\Bigl[\max_{|t_s|\ge T} e^{\frac{r}{\chi}(X_s-W_s)}\Bigr]
	\le\Bigl(\widetilde\bbE\Bigl[\max_{|t_s|\ge T} e^{\frac{2r}{\chi}(X_s-W_s)}\Bigr]\Bigr)^{1/2}.
\end{equation*}
Letting $N\to\infty$, using~\eqref{eq:ui-tail} and $\widetilde\bbE[e^{\frac{r}{\chi}S_{N,\lambda_N}}]\to e^{r^3/3}$, we get
\begin{equation*}
	0\le e^{r^3/3}-\bbE\exp\Bigl(r\sup_{|t|\le T}\bigl\{Y_1(t)+\sqrt2\,B(t)-2r\,t_-\bigr\}\Bigr)
	\le\sqrt{C_r}\,e^{-\frac12 c_0 T^2}.
\end{equation*}
Letting $T\to\infty$, by monotone convergence we obtain $\bbE[\cF_r(Y_1)]=1$.
\end{proof}

Combining Proposition~\ref{prop:shift}, \eqref{eq:rains}, and Lemma~\ref{lm:unit-mean} now removes the shift at the south-east corner. Since $Y$ has the distribution of $(\cA_j(t)-t^2+C)_{j\ge1}$ with $C$ independent of $\cA$, shift covariance of $\cF_r$ gives
\begin{equation*}
	1=\bbE\bigl[\cF_r(Y_1)\bigr]=\bbE\bigl[e^{rC}\bigr]\,\bbE\bigl[\cF_r(\cA_1-t^2)\bigr]=\bbE\bigl[e^{rC}\bigr],\qquad r>0.
\end{equation*}
Evaluating at $r=1$ and $r=2$ gives $\bbE[(e^C-1)^2]=\bbE[e^{2C}]-2\bbE[e^C]+1=0$, forcing $C=0$ almost surely. Together with the tightness of Proposition~\ref{prop:tightness}, this establishes Theorem~\ref{thm:main} along the south-east arctic arc.

\subsection{Symmetries and completion of the proofs}\label{sec:symmetries}

To transfer our south-east corner results to the remaining three corners, we reflect the grid across a vertical or horizontal axis and complement the occupation numbers of all edges perpendicular to each reflection axis. Specifically, for each corner $\mathfrak c\in\{\mathrm{SE},\mathrm{SW},\mathrm{NE},\mathrm{NW}\}$, consider the reflection $\mathcal R_{\mathfrak c}$ and transformed weights $(a_{\mathfrak c},b_{\mathfrak c},c)$ listed below:
\begin{equation}\label{eq:corner-maps}
	\begin{array}{@{}lll@{}}
	\toprule
	\text{corner }\mathfrak c & \text{reflection }\mathcal R_{\mathfrak c}(X,Y) & \text{new weights }(a_{\mathfrak c},b_{\mathfrak c},c)\\
	\midrule
	\mathrm{SE} & (X,Y) & (a,b,c)\\
	\mathrm{SW} & (N+1-X,Y) & (b,a,c)\\
	\mathrm{NE} & (X,N+1-Y) & (b,a,c)\\
	\mathrm{NW} & (N+1-X,N+1-Y) & (a,b,c)\\
	\bottomrule
	\end{array}
\end{equation}

\begin{lm}\label{lm:reflections}
For each corner $\mathfrak c\in\{\mathrm{SE},\mathrm{SW},\mathrm{NE},\mathrm{NW}\}$, applying the reflection $\mathcal R_{\mathfrak c}$ in~\eqref{eq:corner-maps} while complementing the occupation numbers of all edges perpendicular to each reflection axis preserves DWBC and maps $\prob_N^{a,b,c}$ to $\prob_N^{a_{\mathfrak c},b_{\mathfrak c},c}$.
\end{lm}

\begin{proof}
Reflecting across the vertical axis exchanges the west and east edges at every vertex and complements horizontal edge occupations, mapping each local vertex state $(w,s,e,n)$ to $(1-e,s,1-w,n)$. This involution swaps the weight-$a$ states $\{0000,1111\}$ with the weight-$b$ states $\{1010,0101\}$ while preserving the turn states $\{1001,0110\}$. Similarly, reflecting across the horizontal axis sends $(w,s,e,n)$ to $(w,1-n,e,1-s)$ with the exact same exchange of $a$- and $b$-weight classes. Both involutions preserve the domain-wall boundary occupations and interchange $a$ and $b$, while their composition (rotation by $\pi$) preserves all three weights.
\end{proof}

\begin{proof}[Proof of Theorem~\ref{thm:main} and Corollary~\ref{cor:TW}]
The south-east case of Theorem~\ref{thm:main} was proved in Section~\ref{sec:removal}. Because the weight condition~\eqref{eq:weights} is symmetric under interchanging $a$ and $b$, Lemma~\ref{lm:reflections} immediately transfers both Theorem~\ref{thm:main} and Theorem~\ref{thm:ldp} to the remaining three corners by applying the south-east results to the reflected configuration with the weights $(a_{\mathfrak c},b_{\mathfrak c},c)$ in~\eqref{eq:corner-maps}. Finally, specializing Theorem~\ref{thm:main} to $j=1$, $t=0$, and $\lambda_N=y^{-1}(s_N/N)$ yields the GUE Tracy--Widom fluctuation limit of Corollary~\ref{cor:TW}, while the uniform law of large numbers is Corollary~\ref{cor:arctic}.
\end{proof}

\medskip
\noindent\textbf{AI use disclosure.}
The preparation of this paper was substantially assisted by AI tools. We initially started from the goal of rigorously implementing the double tangent method of Colomo and Sportiello~\cite{colomosportiello2016} for the arctic curve theorem. Discussions with GPT6 Astra then led us to the rejection-threshold approach, which together with Gibbs resampling and Aggarwal--Huang~\cite{aggarwal2025} also yields the parabolic Airy line ensemble limit. AI tools then worked out most technical details and produced an initial draft. We then checked the entire argument line by line, rewrote the manuscript (using Gemini 4 Neon to polish the exposition and produce the figures), and take full responsibility for the final paper. A companion Lean~4 formalization (Mathlib~v4.24.0) at \url{https://github.com/YCL95/six-vertex-airy-lean} unconditionally verifies Theorems~\ref{thm:main}, \ref{thm:tails}, and~\ref{thm:ldp} and Corollaries~\ref{cor:TW} and~\ref{cor:arctic} throughout~\eqref{eq:weights} and at all four corners. It also contains a Lean formalization of the standard results cited by the current manuscript, including the Izergin--Korepin determinant, existence and uniqueness of the stationary Airy line ensemble, Rains's identity~\eqref{eq:rains}, and Theorem~2.9 and Corollary~2.11 of~\cite{aggarwal2025} (thus also Theorem~\ref{thm:AH} of the current manuscript)---with no unproved external theorems and only Lean's standard axioms (\texttt{propext}, \texttt{Classical.choice}, \texttt{Quot.sound}).

\end{document}